\documentclass[11pt]{article}
\usepackage[T1]{fontenc}
\usepackage{amsmath,amscd,amssymb,amsthm,mathtools,mathrsfs}
\usepackage{geometry,fancyhdr,booktabs,array,microtype}
\usepackage[dvipsnames]{xcolor}
\usepackage{hyperref}
\normalfont\upshape

\definecolor{ink}{RGB}{24,65,87}

\hypersetup{colorlinks=true,linkcolor=ink,citecolor=ink,urlcolor=ink,
 pdftitle={On the singular block center of the small quantum group in type A and diagonal coinvariants},
 pdfauthor={Nicolas Hemelsoet, Anna Lachowska, You Qi}}

\newtheorem{thm}{Theorem}[section]
\newtheorem{lem}[thm]{Lemma}
\newtheorem{prop}[thm]{Proposition}
\newtheorem{cor}[thm]{Corollary}
\newtheorem{conj}[thm]{Conjecture}
\theoremstyle{definition}

\newtheorem{ex}[thm]{Example}
\numberwithin{equation}{section}

\newcommand{\C}{\mathbb C}
\newcommand{\Z}{\mathbb Z}
\newcommand{\A}{\X_{\ell}}
\newcommand{\SL}{\mathrm{SL}}
\newcommand{\GL}{\mathrm{GL}}
\newcommand{\ul}{\mathsf{u}}
\newcommand{\zl}{\mathsf{z}}
\newcommand{\g}{\mathfrak g}
\newcommand{\h}{\mathfrak h}
\newcommand{\s}{\mathfrak{sl}}
\newcommand{\fb}{\mathfrak b}
\newcommand{\fp}{\mathfrak p}
\newcommand{\fq}{\mathfrak q}
\newcommand{\fn}{\mathfrak n}
\newcommand{\fgm}{\mathfrak m}
\newcommand{\W}{\mathfrak S}
\newcommand{\X}{\mathbb{X}}
\newcommand{\Y}{\mathbb{Y}}
\newcommand{\DC}{\mathsf{DC}}
\newcommand{\DHarm}{\mathsf{DH}}
\newcommand{\DF}{\mathsf{DF}}
\newcommand{\HH}{\mathrm{HH}}
\newcommand{\Sym}{\operatorname{Sym}}
\newcommand{\End}{\operatorname{End}}
\newcommand{\Hom}{\operatorname{Hom}}
\newcommand{\RHom}{\mathrm R\!\operatorname{Hom}}
\newcommand{\RG}{\mathrm R\Gamma}
\newcommand{\Perf}{\operatorname{Perf}}
\newcommand{\Coh}{\operatorname{Coh}}
\newcommand{\Spec}{\operatorname{Spec}}
\newcommand{\Map}{\operatorname{Map}}
\newcommand{\Tot}{\operatorname{Tot}}
\newcommand{\ad}{\operatorname{ad}}
\newcommand{\otL}{\mathbin{\otimes^{\mathrm L}}}
\newcommand{\cB}{\mathcal{B}}
\newcommand{\Ntilde}{\widetilde{\mathcal N}}
\newcommand{\gtilde}{\widetilde{\g}}
\newcommand{\Lo}{\mathcal L}
\newcommand{\Xiso}{\mathcal{X}}
\newcommand{\Xn}{\Xiso^{\mathrm{norm}}}
\newcommand{\cF}{\mathcal{F}}
\newcommand{\Kos}{\mathrm K}
\newcommand{\mH}{\mathrm H}
\newcommand{\Tr}{\operatorname{tr}}
\newcommand{\bG}{\mathbf{G}_m}
\newcommand{\ux}{\mathbf{x}}
\newcommand{\uy}{\mathbf{y}}
\newcommand{\re}{\mathrm{red}}
\newcommand{\OO}{\mathcal O}
\newcommand{\cE}{\mathcal E}
\newcommand{\cK}{\mathcal K}
\newcommand{\cM}{\mathcal M}
\newcommand{\cQ}{\mathcal Q}
\newcommand{\cV}{\mathcal V}
\newcommand{\opp}{\mathrm{op}}
\newcommand{\id}{\mathrm{id}}
\newcommand{\rs}{\mathrm{rs}}
\newcommand{\Com}{\mathcal C}
\newcommand{\db}{\mathrm{D}^{\mathrm b}}
\newcommand{\modf}{\mathrm{mod}_{\mathrm{fg}}}

\title{On the singular block center of 
  \texorpdfstring{$\ul_q(\s_m)$}{the small quantum group in type A}\\ and diagonal coinvariants }
\author{Nicolas Hemelsoet, Anna Lachowska and You Qi}
\date{December 21, 2026}

\begin{document}
\maketitle\thispagestyle{empty}
\begingroup
\renewcommand{\thefootnote}{}\makeatletter\let\@footnotetext\H@@footnotetext\renewcommand{\@makefntext}[1]{\noindent#1}\makeatother
\footnotetext{2020 \textit{Mathematics Subject Classification.} Primary 17B37; Secondary 05E10, 16E40.}%
\endgroup

\begin{abstract}
For each block of the small quantum group $\ul_q(\s_m)$, we identify
its $\SL_m$-invariant center as an algebra with the diagonal harmonics
fixed by the corresponding Young subgroup. 
We describe the product by differential operators and compute the
Todd correction 
for the Hochschild
cup product on the cotangent bundle of a partial flag variety.
The invariant block dimensions sum to $\frac{1}{(m+1)\ell}\binom{(m+1)\ell}{m}$,
proving the invariant assertion of Conjecture~A of Bezrukavnikov,
Boixeda Alvarez, Shan and Vasserot in type A.

We characterize triviality of the action on a whole block center by
normality of the corresponding Young subgroup quotient of the reduced
isospectral commuting variety. We prove triviality when a Levi block
has size at least $m-3$ and show that the singular and principal
conjectures are equivalent over all ranks in type A. Parabolic transfer also proves integrality and normality of the
commuting scheme of any complex reductive Lie algebra.
\end{abstract}

\setcounter{tocdepth}{1}
\hypersetup{bookmarksdepth=2}
\begingroup
\small
\tableofcontents
\endgroup
\clearpage

\section{Introduction}\label{sec:intro}
Let $G=\SL_m(\C)$, $m\ge 2$, with lower triangular Borel $B$, diagonal torus $T_0$,
weight lattice $\X=X^*(T_0)$, root lattice $\Y\subseteq\X$ and Weyl group $W=\W_m$.
Write $\g=\s_m$, $\fb=\operatorname{Lie}B$, $\fn$ for its nilradical and
$\h=\operatorname{Lie}T_0$. We use the same symbols $\varepsilon_i$ for
the diagonal characters of $\mathbf G:=\GL_m$ and their restrictions to $T_0$.
As in \cite[\S0.1]{BM}, the positive roots $\Phi^+$ are the weights of
$\g/\fb$, with simple roots $\alpha_i=\varepsilon_i-\varepsilon_{i+1}$.
We use the small quantum group $\ul_q(\s_m)$ in the odd-order convention of
\cite{BL}, with $K_i^\ell=1$. We compare toral conventions in
Section~\ref{sec:bbasv}. Throughout, we take $q\in\C^\times$ with
\begin{equation}\label{eq:assumption-on-ell}
    \operatorname{ord}(q)=\ell,\qquad \ell>m,\qquad \ell\ \text{odd},\qquad (\ell,m)=1.
\end{equation}
Let $\rho$ be the half sum of the positive roots. The $\ell$-extended
affine Weyl group $W_{\ell,\mathrm{ex}}=W\ltimes\ell\X$ acts on $\X$ by
\[
 (w,\ell\nu)\cdot\lambda=w(\lambda+\rho)-\rho+\ell\nu .
\]
Put $\A=\X/\ell\X$ and write $\overline{\lambda}$ for the class of
$\lambda$ in $\A$. Reduction modulo $\ell\X$ induces the dot action
\[
w\cdot\overline{\lambda}=\overline{w(\lambda+\rho)-\rho}.
\]
By the linkage principle for the small quantum group
\cite[\S\S18.20--18.21]{AJS}, we have bijections
\begin{equation}\label{eq:parameter}
 \{\text{blocks of }\ul_q(\s_m)\}
 \longleftrightarrow \X/(W_{\ell,\mathrm{ex}},\cdot)
 \xrightarrow{\ \cong\ }\A/(W,\cdot),
 \qquad [\lambda]\longmapsto\Omega_\lambda .
\end{equation}
Here $[\lambda]=W_{\ell,\mathrm{ex}}\cdot\lambda$ and
$\Omega_\lambda=W\cdot\overline{\lambda}$. Indeed, reduction on weights has fibers the $\ell\X$-cosets, and
the remaining action on the quotient is precisely the dot action of $W$.

Denote by $\ul_{[\lambda]}$ the block of $\ul_q(\g)$ containing the simple module of highest
weight $\lambda$ modulo $\ell\X$. For an algebra $\Lambda$ write $\zl(\Lambda)$ for
its center. Put $\zl_{[\lambda]}=\zl(\ul_{[\lambda]})$. For the principal
block, we abbreviate $\ul_0=\ul_{[0]}$ and $\zl_0=\zl(\ul_0)=\zl_{[0]}$.

\paragraph{The $G$-action on the center.}
Let $U_q(\g)$ be Lusztig's divided-power quantum group and
$\operatorname{Fr}_q:U_q(\g)\to U(\g)$ the quantum Frobenius map.
We recall the construction of Lachowska and Qi
\cite[\S3, Lemmas~3.1--3.2 and Thm.~3.3]{LQderived}.
Their hypotheses hold by \eqref{eq:assumption-on-ell}, since the
Coxeter number and the Cartan determinant of type $A_{m-1}$ both equal $m$.
The Hopf adjoint action
\[
  (\ad a)(z)=\sum_{(a)}a_{(1)}zS(a_{(2)}),
  \qquad a\in U_q(\g),\quad z\in\zl(\ul_q(\g)),
\]
preserves the center of the small quantum group. Here $S$ is the
antipode and we use Sweedler notation for the coproduct.
For $a\in\ul_q(\g)$, centrality gives $(\ad a)(z)=\varepsilon(a)z$,
where $\varepsilon$ is the counit. The action therefore factors
through $\operatorname{Fr}_q$. Explicitly, the Chevalley generators
$e_i,f_i$ of $\g$ act by commutators with the divided powers of the
quantum generators $\mathsf{E}_i,\mathsf{F}_i$,
\[
 e_i\cdot z=[\mathsf{E}_i^{(\ell)},z],\qquad
 f_i\cdot z=[\mathsf{F}_i^{(\ell)},z].
\]
These derivations integrate to a rational action of the simply
connected group $G=\SL_m(\C)$ by algebra automorphisms of the
finite-dimensional center. Since $G$ is connected, it fixes each
primitive central idempotent and hence preserves every block center
$\zl_{[\lambda]}$. Write $V^G$ for the fixed subspace of a $G$-module $V$.

\paragraph{The stabilizer of a shifted weight.}
Passing to a wall replaces the full flag variety $\cB=G/B$ by a partial
flag variety $\cB_P=G/P$. The corresponding subgroup of the Weyl group is
\[
 W_\lambda=\{w\in W\mid w\cdot\overline{\lambda}=\overline{\lambda}\}
          =\operatorname{Stab}_W(\overline{\lambda+\rho}),
\]
where the last stabilizer uses the ordinary action. The block is regular
if $W_\lambda=1$ and singular otherwise. If
$\overline{\mu}=w\cdot\overline{\lambda}$, then
$W_{\mu}=wW_\lambda w^{-1}$. We write $\C[\Omega_\lambda]$ for
the permutation representation on $\Omega_\lambda\cong W/W_\lambda$.
For instance, $-\rho\equiv(\ell-1)\rho\bmod\ell\X$ labels the Steinberg
block. Its finite dot orbit is $\Omega_{-\rho}=\{\overline{-\rho}\}$.

Let $W$ permute the pairs $(x_i,y_i)$ simultaneously in
$D=\C[\ux,\uy]$, where $\ux=(x_1,\ldots,x_m)$ and $\uy=(y_1,\ldots,y_m)$.
Write $D^W_+$ for the invariants with zero constant term and $(D^W_+)$
for the ideal they generate in $D$. Set
\[
 \DC_m=D/(D^W_+), \qquad
 \DHarm_m=\{f\in D\mid u(\partial_{\ux},\partial_{\uy})f=0
                  \text{ for every }u\in D^W_+\}.
\]
The diagonal harmonics $\DHarm_m$ are dual to the diagonal
coinvariants $\DC_m$ in each bidegree under the $W$-invariant
apolar pairing $\langle u,f\rangle=(u(\partial_{\ux},\partial_{\uy})f)(0)$.

\paragraph{The main result.}
Choose the representative $\lambda$ of Section~\ref{sec:ajs} and
the standard parabolic $P\supseteq B$ with $W_P=W_\lambda$.
Write $I_1,\ldots,I_r$ for the consecutive index blocks of its
standard Levi $L$ and $m_k=|I_k|$.
Write
\begin{equation}
 \Delta=\prod_{i<j}(x_i-x_j),\qquad
 \Delta_L=\prod_{k=1}^r\prod_{\substack{i<j\\i,j\in I_k}}(x_i-x_j),
\end{equation}
\begin{equation}\label{eq:partial-Vand}
\Delta_P=\Delta_L(\partial_{\ux})\Delta.
\end{equation}
The two alternating signs cancel, so $\Delta_P$ is $W_P$-invariant.
Its degree is $N_P=\dim \cB_P$. Define the polarization operators
$E_r$ for $1\le r<m$ and the commutative algebra $\mathcal A_P$ by
\begin{equation}\label{eq:comm-opers}
 E_r=\sum_{i=1}^m y_i\partial_{x_i}^{\,r},\qquad
 \mathcal A_P=\C[\partial_{\ux}]^{W_P}[E_1,\ldots,E_{m-1}].
\end{equation}
In \eqref{eq:comm-opers}, a homogeneous $W_P$-invariant
constant-coefficient differential operator in $\ux$ of order $d$
has degree $(d,0)$, and $E_r$ has bidegree $(r,1)$.

Let $\bG$ act on $\Ntilde_P=T^*\cB_P$ by fiber dilation
$t\cdot(x,\xi)=(x,t^{-2}\xi)$, and set
\[
 \zl_P=\bigoplus_{a,b}\zl_P^{a,b},\qquad
 \zl_P^{a,b}=\mH^{a-b}\bigl(\Ntilde_P,
     \textstyle\bigwedge^{a+b}T_{\Ntilde_P}\bigr)_{-2a},
\]
where the subscript denotes fiber weight. Thus the sheaf cohomological
degree $i$ and the polyvector degree $j$ correspond to the bidegree
$(a,b)=((i+j)/2,(j-i)/2)$.
The natural action of $\mathbf G$ on $\Ntilde_P$ preserves this
bigrading and factors through $\mathrm{PGL}_m$. In particular,
$\zl_P^{\mathbf G}=\zl_P^G$.

There are two multiplications on $\zl_P$ that play different roles
in our description of the quantum center.  The first is the exterior product
$\wedge$ induced by the cup product in sheaf cohomology and
exterior multiplication of polyvector fields. On the other hand,
the additive Hochschild--Kostant--Rosenberg (HKR) isomorphism
\[
 \bigoplus_{k\geq 0}\HH^k(\Ntilde_P)_{-k}
 \xrightarrow{\cong}\zl_P
\]
transports the Hochschild cup product to a multiplication $\star_P$
on $\zl_P$. Part~{\rm(i)} below matches
the ordinary quantum group multiplication $\cdot$ restricted to $G$-invariant central elements with $\star_P$.

For the full flag variety, $\wedge$ and $\star_B$ coincide.
For $B\subsetneq P\subsetneq G$, the Todd correction
\cite{Hem} already changes the square of the Poisson bivector
(Proposition~\ref{prop:toddpoisson}). Our main result gives an explicit description of both
products on the space of $W_P$-invariant diagonal harmonics.

\begin{thm}\label{thm:main}
\begin{enumerate}
\item[(i)] There is an isomorphism of commutative algebras
\[
 \Phi_P\colon(\zl_{[\lambda]}^G,\cdot)
 \xrightarrow{\sim}(\zl_P^G,\star_P).
\]

\item[(ii)] Every $W_P$-invariant diagonal harmonic is of the form
$\psi\Delta_P$ for some $\psi\in\mathcal A_P$.
The operator product
\[
 (\psi\Delta_P)\circ_P(\phi\Delta_P)
       =(\psi\phi)\Delta_P
\]
defines a commutative algebra with unit $\Delta_P$.
There are isomorphisms of bigraded commutative algebras
\[
 F_P\colon(\zl_P^G,\wedge)
 \xrightarrow{\sim}(\DHarm_m^{W_P},\circ_P),\qquad
 H_P\colon\mathcal A_P/\operatorname{Ann}_{\mathcal A_P}(\Delta_P)
 \xrightarrow{\sim}(\DHarm_m^{W_P},\circ_P),
\]
where $H_P([\psi])=\psi\Delta_P$ and a harmonic of polynomial
bidegree $(N_P-a,b)$ is assigned bidegree $(a,b)$.

\item[(iii)] Under the identification $F_P$ in {\rm(ii)}, the
Hochschild cup product is given by
\[
 f\star_P g
 =\mathscr D_P^{-1}
   \bigl((\mathscr D_P f)\circ_P(\mathscr D_P g)\bigr),
\]
where
\[
 \mathscr D_P=
 \prod_{k=1}^r\prod_{\substack{i<j\\i,j\in I_k}}
 \frac{(\partial_{y_i}-\partial_{y_j})/2}
 {\sinh\bigl((\partial_{y_i}-\partial_{y_j})/2\bigr)}.
\]
The differential operator $\mathscr D_P$ corresponds under $F_P$
to contraction by the inverse square root of the Todd class of
$T_{\Ntilde_P}$.
\end{enumerate}

Consequently, there is a vector space isomorphism
\[
 \zl_{[\lambda]}^G
 \cong\Hom_W(\C[\Omega_\lambda],\DHarm_m),
\]
and the invariant block dimension is
\begin{equation}\label{eq:dimension}
 \dim\zl_{[\lambda]}^G
     =\frac{1}{m+1}\prod_{k=1}^r\binom{m+1}{m_k}.
\end{equation}
\end{thm}

Thus, under the vector space identification
\[
 \zl_{[\lambda]}^G
 \xrightarrow{\ \Phi_P\ }\zl_P^G
 \xrightarrow{\ F_P\ }\DHarm_m^{W_P},
\]
the multiplication of central elements is given by the
Todd-corrected operator product in {\rm(iii)}.
The choice involved in $\Phi_P$ is discussed in
Proposition~\ref{prop:qconj}.

For a regular block, $\Delta_P=\Delta$ and $\mathscr D_P=1$.
We therefore recover the operator product of \cite[(1.4)]{HLQ}
and the invariant dimension $(m+1)^{m-1}$.
For the Steinberg block, $\Delta_P$ is a nonzero constant and
the invariant center is one-dimensional.

\paragraph{Consequences for affine Springer fibers.}
Summing \eqref{eq:dimension} over all blocks determines the image of
the embedding of Bezrukavnikov, Boixeda Alvarez, Shan and Vasserot.
In the notation of \cite{BBASV} we have
$\check G=\SL_m$, $\check T=T_0$, $\check\Lambda=\X$ and $\zeta=q$.
Thus their $\check G$ is our $G$ and their $G$ is our Langlands dual
$G^\vee=\mathrm{PGL}_m$, whose diagonal torus has cocharacter lattice
$\X$.

Let $t$ be the loop parameter, $\mathrm{Gr}$ the affine Grassmannian of $G^\vee$ and
$\mathrm{Gr}^q$ its fixed locus under loop rotation by $q$.
For $s$ regular in the diagonal Cartan of $\operatorname{Lie}(G^\vee)$,
put $\gamma_\ell=s t^\ell$. The affine Spaltenstein variety
${}^0\mathrm{Gr}^q_{\gamma_\ell}$ consists of the points of
$\mathrm{Gr}^q$ for which $\gamma_\ell$ lies in the Lie algebra of the
pro-unipotent radical of the stabilizer in $G^\vee(\C((t)))$
\cite[\S1.1 and Lemma~2.6]{BBASV}. Write
\[
 \mathscr H_\ell=\mH^\bullet({}^0\mathrm{Gr}^q_{\gamma_\ell},\C).
\]
We use the left action of $W_{\ell,\mathrm{ex}}$ on ordinary cohomology
given by lattice translations and Weyl group monodromy.

\begin{cor}\label{cor:bbasv}
The embedding of \cite[Cor.~4.15]{BBASV} is an algebra isomorphism
\[
 \mathbf a:\mathscr H_\ell^{W_{\ell,\mathrm{ex}}}
        \xrightarrow{\ \cong\ }\zl(\ul_q(\s_m))^G
        =\bigoplus_{[\lambda]}\zl_{[\lambda]}^G
\]
that restricts to an isomorphism on each block. Consequently,
\[
 \dim\zl(\ul_q(\s_m))^G=\sum_{[\lambda]}\dim\DC_m^{W_\lambda}
   =\frac{1}{(m+1)\ell}\binom{(m+1)\ell}{m}.
\]
\end{cor}

This proves the $G$-invariant assertion of \cite[Conj.~A]{BBASV}
in type A. Compare also
\cite[Conj.~1.3]{HKL}.
Section~\ref{sec:bbasv} compares the source dimension
\cite[Thm.~C]{BBASV} with the sum of \eqref{eq:dimension}.

\paragraph{A triviality conjecture.}
Let $\Com$ be the reduced variety of commuting pairs in $\g$. Simultaneous
triangularization defines the joint spectrum morphism to $\h^2/W$.
Use the subscript $\re$ for reduction and the superscript $\mathrm{norm}$ for normalization.
Let $R=\C[\g^2]$ and let $R_+$ be the ideal of the zero pair. Set
\begin{equation}\label{eq:X}
 \Xiso_m=(\Com\times_{\h^2/W}\h^2)_{\re},\qquad
 A=\C[\Xn_m],\qquad
 \DF_m=A/R_+A .
\end{equation}
Write $A_{\re}=\C[\Xiso_m]\subset A$ for the coordinate ring before
normalization. The actions of $G$ on the matrices
and $W$ on the ordered joint eigenvalues commute and lift to the normalization.

\begin{thm}\label{thm:whole}
There is an isomorphism of rational $G$-modules
\[
  \zl_{[\lambda]}\cong(\DF_m^{W_\lambda})^*.
\]
The following conditions are equivalent.
\begin{enumerate}
\item[(i)] The action of $G$ on $\zl_{[\lambda]}$ is trivial.
\item[(ii)] $\dim\zl_{[\lambda]}$ equals the right-hand side of \eqref{eq:dimension}.
\item[(iii)] The affine quotient $\Xiso_m/W_\lambda$ is normal.
\end{enumerate}
\end{thm}

For the principal block, Theorem~\ref{thm:whole} recovers
\cite[Thm.~4.1 and Cor.~5.2]{HLQ}.
The normalization defect $A/A_{\re}$ and its fiber at zero have the
same irreducible $W$-constituents, disregarding multiplicities
(Proposition~\ref{prop:defect}). Normalization adds no adjoint
covariants, so the adjoint representation does not appear in any block center
(Corollary~\ref{cor:adjoint}).

By \cite[Thm.~1.1, Thm.~4.1 and Cor.~5.2]{HLQ}, the remaining
question in the diagonal coinvariant conjecture of Lachowska and Qi
\cite[Conj.~4.9]{LQone} is whether $\zl_0=\zl_0^G$ for every
$m\ge2$ under \eqref{eq:assumption-on-ell}. We call this assertion
the \emph{principal-block conjecture} and propose its analogue for
singular blocks.

\begin{conj}\label{conj:sing}
For every singular block in type A the action of $G$ on $\zl_{[\lambda]}$
is trivial.
\end{conj}

Under \eqref{eq:assumption-on-ell}, we consider the dimension formula
of Lachowska and Qi \cite[Conj.~3.14]{LQ},
\[
\dim\zl(\ul_q(\s_m))
=\frac{1}{(m+1)\ell}\binom{(m+1)\ell}{m}.
\]
Conjecture~\ref{conj:sing} in all ranks would imply this formula
by  Corollary~\ref{cor:bbasv}.

\paragraph{Known cases and dependence on the principal block.}
When $\Xiso_m/W_\lambda$ is normal, the entire block center is
$G$-invariant by Theorem~\ref{thm:whole}. Thus $F_P\Phi_P$ identifies
its multiplication with $\star_P$ on $\DHarm_m^{W_\lambda}$, and
$\mathscr D_P F_P\Phi_P$ gives the operator presentation with
$\circ_P$. By Corollary~\ref{cor:mono}, triviality for a
stabilizer implies triviality for every larger stabilizer up to
conjugacy. In particular, a computation for the principal block suffices
for every block at the same $m$.
\begin{center}
\small
\begin{tabular}{@{}lll@{}}
\toprule
Size $m$ & Levi types covered & Basis for the assertion\\
\midrule
All $m\ge2$ & $\max m_k\ge m-3$ & Theorem~\ref{thm:large}\\
$2\le m\le4$ & All & Same theorem, cf.\ \cite{LQone,LQderived}\\
$5$ & All & Principal block computation \cite[Thm.~4.5]{HV}\\
$6,7,8$ & All & Flag induction and rank certificates \cite{Atlas}\\
\bottomrule
\end{tabular}
\end{center}
The first row covers all singular blocks for $m=5$.
Appendix~\ref{sec:certificates} explains the computer-assisted cases.
The uniform bound, the invariant-center formula and the normality
criterion in Theorem~\ref{thm:whole} are independent of these computations.

At fixed $m$ it suffices to test the smallest singular stabilizer
$\langle(12)\rangle$. Conversely, normality for this subgroup in size
$m+1$ implies normality of $\Xiso_m$ by Proposition~\ref{prop:lower}.
Thus Conjecture~\ref{conj:sing} in all sizes is equivalent to the
principal-block conjecture in all sizes.

\paragraph{Parabolic transfer and the commuting scheme.}
Let $G$ now be any connected complex reductive group with Lie algebra
$\g$, and let $P$ be a parabolic subgroup with Levi Weyl group $W_P$.
For a Cartan subalgebra $\h$ and the reduced commuting variety
$\Com\subseteq\g^2$, set
$\Xiso=(\Com\times_{\Com/\!/G}\h^2)_{\re}$, using the map induced by
$\h^2\hookrightarrow\Com$, and let $\Xn$ be its normalization.
For a general $G$, we drop the subscript $m$ in \eqref{eq:X}.
On the incidence variety of pairs in a common parabolic of type $P$,
with the parabolic recorded, let $\mathscr K_P$ be the Koszul dg algebra
of the Lie bracket with values in the parabolic Lie algebra. Write
$\Kos_P$ for its derived global sections as in \eqref{eq:KQflag}.
Theorem~\ref{thm:transfer} gives
\[
 \mH^{>0}(\Kos_P)=0,\qquad
 \mH^0(\Kos_P)\cong\C[\Xn]^{W_P}.
\]
Thus, degree zero cohomology gives the coordinate ring of $\Xn/W_P$.
Negative cohomology can occur, as the calculation in
\eqref{eq:sheet} shows.
Forgetting a refinement induces pullback, and the transfer in the
opposite direction realizes summation over cosets on degree zero
(Corollary~\ref{cor:nested}). Taking $P=G$ removes the flag and gives
the following description of the bracket ideal.

\begin{thm}\label{thm:comm}
Let $\g$ be a complex reductive Lie algebra with Weyl group $W$.
Pullback along the projection
to $\g^2$ induces an isomorphism
\[
 \C[\g^2]\big/\bigl(\xi([X,Y])\mid \xi\in\g^*\bigr)
       \xrightarrow{\ \cong\ }\C[\Xn]^W .
\]
In particular, the bracket ideal is prime, and the commuting scheme
is normal.
\end{thm}

Richardson \cite[Thm.~A]{Ric} proved irreducibility of the underlying
variety. The scheme question asks in particular whether the bracket
equations already generate its vanishing ideal. For results on
normality and Cohen--Macaulayness see Charbonnel
\cite[Thm.~1.1]{Cha} and, for $\mathfrak{gl}_n$, Sheshmani,
Xia and Yuan \cite[Main Theorem]{SXY}.
Sempliner and Yang \cite[Thm.~1.2]{SY} treat both the group and
Lie algebra commuting schemes in characteristic zero and a range
of positive characteristics, using categorical Langlands methods.

Sections~\ref{sec:transfer} and \ref{sec:comm} give a proof
independent of these normality results and of quantum localization.
It uses Ginzburg's full-flag calculation and the geometry of the
regular semisimple cover \cite[Thm.~4.5.2, Cor.~4.5.3,
Lemma~2.1.3 and Cor.~6.2.3]{Gin}, together with proper duality.
The key point is to normalize a trace on pairs for which
\emph{either} member is regular semisimple. This recovers the complex
Lie algebra case of \cite[Thm.~1.2]{SY}. For Cohen--Macaulayness
we use one further input from Ginzburg
(Corollary~\ref{cor:commCM} below). The argument here concerns
only Lie algebras over $\C$.

\paragraph{From blocks to double loops.}
Return to $G=\SL_m$. For a space $\Sigma$, write $\Map(\Sigma,Z)$ for the derived
mapping stack from its constant homotopy type. Put $LZ=\Map(S^1,Z)$
and $L^2Z=\Map(T^2,Z)$, where $T^2=S^1\times S^1$. Choose $P$ as in Section~\ref{sec:ajs} and set
\[
 \gtilde_P=G\times^P\fp,\qquad
 \Lo_P=\gtilde_P\times^{\mathrm R}_{\g}\{0\},
 \qquad \fp=\operatorname{Lie}(P).
\]

\paragraph{Organization.}
Section~\ref{sec:double-loops} uses singular localization
(Appendix~\ref{app:loc}) to express the dual block center as
degree-zero functions on the double loop space of a partial flag variety.
The Lie bracket then brings commuting pairs into the calculation.

Section~\ref{sec:parabolic-transfer} shows that forgetting a flag
refinement in degree zero amounts to taking Young subgroup invariants.
Forgetting the entire flag gives normality of the commuting scheme.
In type~A the fiber at zero yields the dimension formulas of
Theorem~\ref{thm:main} and Corollary~\ref{cor:bbasv}.

Section~\ref{sec:products} realizes the operator product on harmonics
by exterior multiplication and by loop composition.
Section~\ref{sec:qproduct} compares the two $G$-actions on the center
and computes the Todd correction. Section~\ref{sec:whole} relates
triviality of the action to normality, proves the large Levi case and
compares the principal and singular conjectures across ranks.
Appendix~\ref{sec:certificates} describes the computational checks.

\paragraph{Acknowledgements.}
We thank Roman Bezrukavnikov and Pablo Boixeda Alvarez for many helpful
conversations. Our approach to small quantum groups grew out of the
work of Bezrukavnikov and his collaborators in positive characteristic.
In particular, Sections~\ref{sec:flat}--\ref{sec:return} of Appendix~\ref{app:loc}
explain how the modular comparison yields the specialization at the
zero character in characteristic zero.

Y.~Q. is partially supported by the Simons Foundation and the National Science Foundation (DMS-2401376). A.~L. is grateful for the support from Faculté des Sciences de Base at
École
Polytechnique Fédérale de Lausanne.

In preparing this manuscript, we used ChatGPT (Astra 6.3) to assist in extending the principal block results of \cite{HLQ} to the singular block cases, as well as to revise the exposition, audit the manuscript, search the literature, and verify references. Several technical details, such as the arguments for singular localization (Theorem~\ref{thm:loc}) and parabolic transfer (Theorem~\ref{thm:transfer}), were drafted by Astra 6.3 and proofread by the authors.
 
\clearpage
\paragraph{Glossary of notation.}
\begin{center}
\small\renewcommand{\arraystretch}{0.97}
\newcommand{\notationrow}[2]{$#1$ & #2\\}
\begin{tabular*}{\linewidth}{@{\extracolsep{\fill}}ll@{}}
\toprule
Symbols & Meaning\\
\midrule
\notationrow{\X,\ \Y}{Weight and root lattices, with $[\X:\Y]=m$}
\notationrow{\A,\ [\lambda],\ \Omega_\lambda}{Weight residues, extended affine and finite dot orbits}
\notationrow{W_\lambda,\ W_P}{Shifted stabilizer and Levi Weyl group}
\notationrow{\zl_{[\lambda]},\ \zl_P}{Quantum block center and geometric center}
\notationrow{\cB_P,\ \gtilde_P}{Flag variety and partial Grothendieck resolution}
\notationrow{\Lo_P,\ \Ntilde_P}{Derived zero fiber and cotangent bundle}
\notationrow{\cB,\ \gtilde,\ \Lo,\ \Ntilde}{The preceding four objects for $P=B$}
\notationrow{B_P}{Opposite endomorphism algebra in Theorem~\ref{thm:loc}}
\notationrow{R,\ \Kos_G}{Coordinate ring of pairs and ambient bracket complex}
\notationrow{\DF_m}{Normalized fiber algebra}
\notationrow{D,\ \DC_m,\ \DHarm_m}{Polynomial ring, diagonal coinvariants and harmonics}
\notationrow{\Delta_L,\ \Delta_P}{Levi and partial Vandermonde polynomials}
\notationrow{\mathcal A_P}{Operator algebra associated with $\Delta_P$}
\midrule
\notationrow{V^{r,s}}{Component of bidegree $(r,s)$ in a bigraded space $V$}
\notationrow{N_P}{Dimension of $\cB_P$}
\notationrow{\mathscr E}{Exterior algebra $\Sym(\Omega_{\cB_P}[1])$}
\notationrow{\mathrm{Tr}_Q^P,\ \Tr}{Transfer for $P\subseteq Q$ and matrix trace}
\notationrow{\mathscr C^{r,s}}{Double-loop functions of bidegree $(r,s)$ on $\cB_P$}
\notationrow{\mathscr F^j_{2b}}{Pushforward of $j$-forms of weight $2b$ on $T^*\cB_P$}
\notationrow{\mathscr U,\ C_Z}{Functions on $LZ$ over $Z$ and $\HH^0(\Perf(Z))$}
\notationrow{E_r,\ V_r}{Polarization on harmonics and its transpose on coinvariants}
\notationrow{\Phi_P,\ Q_P}{Maps from $\zl_{[\lambda]}^G$ to $(\zl_P^G,\star_P)$ and $(\DHarm_m^{W_P},\circ_P)$}
\notationrow{F_P}{Identification of $\wedge$ with $\circ_P$ on invariants}
\notationrow{H_P}{Evaluation of operator classes at $\Delta_P$}
\notationrow{\circ_P,\ \star_P}{Operator product and Hochschild cup product}
\notationrow{\Theta_P,\ \mathscr T_P,\ \mathscr D_P}{Todd correction class, contraction and harmonic operator}
\notationrow{\tau,\ v(\gamma)}{Poisson bivector and vertical lift of a Hodge class}
\midrule
\notationrow{V^*,\ \mathcal E^*}{Linear dual of $V$ and dual bundle of $\mathcal E$}
\notationrow{G^\vee,\ \alpha^\vee}{Langlands dual group of $G$ and coroot of $\alpha$}
\notationrow{\mathbb L_Z}{Cotangent complex of $Z$}
\notationrow{\mathrm B F,\ \bG}{Classifying stack of $F$ and multiplicative group}
\notationrow{\Perf}{dg category of perfect complexes}
\notationrow{\HH^\bullet,\ \HH_\bullet}{Hochschild cohomology and homology}
\bottomrule
\end{tabular*}
\end{center}
\begin{center}
\begin{minipage}{\linewidth}
Bold capitals denote the corresponding general linear objects.\par\smallskip
\small
\begin{tabular*}{\linewidth}{@{\extracolsep{\fill}}lll@{}}
\toprule
$G=\SL_m$ & $\mathbf G=\GL_m$ & Meaning\\
\midrule
$\g=\s_m$ & $\mathfrak{gl}_m$ & Lie algebras\\
$B$ & $\mathbf B$ & Lower triangular Borel subgroups\\
$P,\ Q$ & $\mathbf P,\ \mathbf Q$ & Parabolic subgroups stabilizing the same flags\\
$\mathscr K_Q$ & $\mathscr K_{\mathbf Q}$ & Koszul sheaves for the bracket section\\
$\Kos_Q$ & $\Kos_{\mathbf Q}$ & Derived global sections of the Koszul sheaves\\
$\Xiso_m$ & $\mathbf X_m$ & Reduced isospectral commuting varieties\\
$A_{\re},\ A$ & $\mathbf A_{\re},\ \mathbf A$ & Coordinate rings and their normalizations\\
\bottomrule
\end{tabular*}
\end{minipage}
\end{center}
Right multiplication by a lift of the longest element identifies
$G/B$ with the flag variety for the upper Borel in \cite[\S1]{HLQ},
reversing the diagonal labels.

\section{From block centers to double loops}\label{sec:double-loops}
This section computes the dual of a block center. Localization takes
a block of the small quantum group to a derived fiber, which is itself a loop space.
A Serre pairing then replaces Hochschild cohomology in degree zero
by the dual of Hochschild homology in degree zero. This introduces
the second loop and motivates the double loop space.

\subsection{The parabolic attached to a block}\label{sec:ajs}
Use the coordinate models
\[
 \X\cong\Z^m/\Z(1,\ldots,1),\qquad
 \Y\cong\{(a_1,\ldots,a_m)\in\Z^m\mid \textstyle\sum_i a_i=0\}.
\]
The quotient map restricts to the inclusion $\Y\hookrightarrow\X$.
Summing the coordinates modulo $m$ induces $\X/\Y\cong\Z/m\Z$.
Translation by $\overline{\rho}$ carries the dot action in
\eqref{eq:parameter} to the ordinary permutation action. Thus we may
work with $\overline{\lambda+\rho}$, represented
by an $m$-tuple of residues modulo $\ell$, considered up to
simultaneous translation. If a permutation preserves the tuple up to
translation by $a$, summing entries gives $ma=0$. Hence $a=0$ by \eqref{eq:assumption-on-ell}.
Choose the lifts in a fixed set of $\ell$ consecutive integers and order them
weakly decreasingly. Subtracting $\rho$ gives a representative, again
denoted by $\lambda$, with
\begin{equation}\label{eq:facet}
 0\le \langle\lambda+\rho,\alpha_i^\vee\rangle,\qquad
 \langle\lambda+\rho,\theta^\vee\rangle<\ell ,
\end{equation}
where $\theta$ is the highest root. Put
$J=\{i\mid 1\le i<m,\ \langle\lambda+\rho,\alpha_i^\vee\rangle=0\}$
and $W_J=\langle s_i\mid i\in J\rangle$, where $s_i$ is the reflection
in $\alpha_i$. For the standard parabolic $P=P_J$ we then have
\[
 W_\lambda=W_J=W_P
    =\W_{m_1}\times\cdots\times\W_{m_r},
\]
where $m_1,\dots,m_r$ are the lengths of the equal-coordinate strings.
The tangent
space $\g/\fp$ consists of the off-diagonal blocks above the block
diagonal, so $N_P=\sum_{k<l}m_k m_l$. Since the chosen lifts lie in an interval of length less than $\ell$,
the stabilizer of $\lambda$ under the finite dot action is also $W_J$.
Thus reduction induces a bijection $W\cdot\lambda\to\Omega_\lambda$.

\subsection{A localization theorem}
We use the following form of singular localization for $\Lo_P$.
Appendix~\ref{app:loc} proves it and records the bounded coherent
version separately.

\begin{thm}[Singular localization]\label{thm:loc}
There is a dg Morita equivalence
\begin{equation}\label{eq:localization}
 \Perf(\ul_{[\lambda]})\xrightarrow{\sim}\Perf(\Lo_P)
\end{equation}
whose induced algebra isomorphism
$\zl_{[\lambda]}\xrightarrow{\cong}\HH^0(\Perf(\Lo_P))$
is $T_0$-equivariant. The category $\Perf(\Lo_P)$ admits a
$G$-linearized generator $E$ whose derived endomorphism algebra
is concentrated in degree zero. Put $B_P=\End_{\Lo_P}(E)^{\opp}$.
\end{thm}

Since restriction to $T_0$ determines the character of a rational
$G$-module, complete reducibility gives
\[
 \zl_{[\lambda]}\cong\HH^0(\Perf(\Lo_P))\qquad\text{as $G$-modules}.
\]
This suffices for the dual center calculation. For multiplication,
we retain the actual $T_0$-equivariant algebra map induced by
\eqref{eq:localization}. Proposition~\ref{prop:qconj} adjusts it to
intertwine the full $G$-actions.

\subsection{The derived zero fiber as a loop space}\label{sec:derivedfiber}
We work over $\C$ and place $V[1]$ in degree $-1$ for a vector bundle $V$.

\begin{lem}\label{lem:excess}
Let $0\to E\to V\to F\to0$ be an exact sequence of vector bundles
on a smooth variety $Z$. Using the same letters for their total spaces,
we have canonical equivalences
\[
 E\times_V^{\mathrm R}Z\simeq Z\times_F^{\mathrm R}Z
 \simeq\Spec_Z\Sym_{\OO_Z}(F^*[1]).
\]
\end{lem}
\begin{proof}
The bundle surjection $V\to F$ is smooth, so its inverse image of
the zero section is $E\simeq V\times_F^{\mathrm R}Z$. Pulling back
along the zero section of $V$ gives the first equivalence by
associativity. The Koszul resolution of the zero section of $F$
has zero differential after restriction to that section, giving
the second equivalence.
\end{proof}

The infinitesimal action on $\cB_P$ has kernel the stabilizer Lie
algebra at each flag. With $\fp_{\cB_P}=G\times^P\fp$ it gives
\begin{equation}\label{eq:bundle}
 0\longrightarrow\fp_{\cB_P}\longrightarrow\g\otimes\OO_{\cB_P}
                 \longrightarrow T_{\cB_P}\longrightarrow0 .
\end{equation}
The total space of the kernel is $\gtilde_P$.
Since $\g\times\cB_P\to\g$ is flat, taking the fiber over
zero amounts to intersecting with the zero section of the trivial
bundle. Lemma~\ref{lem:excess} gives
\[
 \Lo_P=\gtilde_P\times^{\mathrm R}_{\g}\{0\}
 \simeq\gtilde_P\times^{\mathrm R}_{\g\times\cB_P}\cB_P
 \simeq\cB_P\times^{\mathrm R}_{T_{\cB_P}}\cB_P .
\]
Both maps in the last fiber product are the zero section. The
classical fiber is $\cB_P$, and its derived structure records the
relations among the equations cutting it out. Writing
$\Omega_{\cB_P}$ for the cotangent bundle, we obtain
\begin{equation}\label{eq:odd}
 \Lo_P\simeq\Spec_{\cB_P}\Sym_{\OO_{\cB_P}}(\Omega_{\cB_P}[1])
       =T_{\cB_P}[-1]\simeq L\cB_P,
 \qquad L\cB_P=\Map(S^1,\cB_P).
\end{equation}

To see this on functions, we dualize \eqref{eq:bundle} and obtain
\[
 0\longrightarrow\Omega_{\cB_P}
 \longrightarrow\g^*\otimes\OO_{\cB_P}
 \xrightarrow{\rho_P}\fp_{\cB_P}^*
 \longrightarrow0 .
\]
Let $p_P:\gtilde_P\to\cB_P$ be the bundle projection. Pull back the
Koszul resolution of the origin in $\g$ to $\gtilde_P$ and push it
forward along the affine map $p_P$. The resulting sheaf of commutative
dg $\OO_{\cB_P}$-algebras on $\cB_P$ is
\[
 \mathscr K_{P,0}
 =\Sym_{\OO_{\cB_P}}(\fp_{\cB_P}^*)\otimes_{\C}
          \bigwedge\nolimits^\bullet\g^*,
 \qquad d(\xi)=\rho_P(1\otimes\xi)\quad(\xi\in\g^*).
\]
Its degree-zero part is $(p_P)_*\OO_{\gtilde_P}$, on which $d$ vanishes.
The exterior generators have degree $-1$. The subbundle
$\ker\rho_P=\Omega_{\cB_P}$ consists of cycles. Its inclusion defines a canonical map of dg algebras
\[
 \mathscr E\coloneqq\Sym(\Omega_{\cB_P}[1])
       =\bigoplus_{j=0}^{N_P}\Omega_{\cB_P}^j[j]
       \longrightarrow\mathscr K_{P,0},
\]
where $\mathscr E$ has zero differential. Locally, choose a splitting of
$\rho_P$. This writes $\mathscr K_{P,0}$ as the tensor product of $\mathscr E$ with the Koszul
resolution of the zero section in $\fp_{\cB_P}$. This proves that the
map is a quasi-isomorphism. Only the verification uses a splitting.
For the distinction between this derived fiber and the self-Ext algebra of the zero section, see \cite[\S2]{LQerr}. The last equivalence in \eqref{eq:odd} is the loop-space form of the
Hochschild--Kostant--Rosenberg theorem \cite[Prop.~4.4]{BN}.

Thus the Hochschild chains of the perfect category in
Theorem~\ref{thm:loc} lead to functions on $L\Lo_P\simeq L^2\cB_P$.
We next explain why their degree-zero homology is dual to the center.

\subsection{The dual of the center}

\begin{lem}\label{lem:pairing}
The category $\Perf(\Lo_P)$ has a $G$-invariant Serre pairing of
degree zero. In particular, $B_P$ is a symmetric algebra
with $G$-invariant trace, and
\[
\zl(B_P)\cong\HH_0(B_P)^*
\]
equivariantly for $G$.
\end{lem}
\begin{proof}
With $\mathscr E$ as in Section~\ref{sec:derivedfiber}, $\Lo_P\simeq\Spec_{\cB_P}\mathscr E$ by \eqref{eq:odd}. Multiplication and
projection onto $\omega_{\cB_P}[N_P]$ pair complementary exterior degrees
perfectly. Thus $\mathscr E\cong
\mathcal H\mathrm{om}_{\cB_P}(\mathscr E,\omega_{\cB_P}[N_P])$ as graded bimodules, with
the Koszul signs. Finite duality over $\cB_P$ and Serre duality on $\cB_P$
identify the dualizing bimodule of $\Perf(\Lo_P)$ with its diagonal.
The trace is $G$-invariant by naturality. This is the proper
$0$-Calabi--Yau pairing, for which smoothness of $\Lo_P$ is unnecessary.

Apply the pairing to the generator $E$ of Theorem~\ref{thm:loc}.
The endomorphism trace followed by the preceding
trace therefore gives a nondegenerate cyclic pairing on the ordinary
algebra $B_P$. In particular $B_P\cong B_P^*$ as bimodules.
The claim follows from
\[
 \zl(B_P)\cong\Hom_{B_P\otimes B_P^{\opp}}(B_P,B_P^*)
          \cong(B_P/[B_P,B_P])^* .\qedhere
\]
\end{proof}

\begin{prop}\label{prop:trace}
There is an isomorphism of $G$-modules
\[
 \zl_{[\lambda]}^*\ \cong\
 \mH^0\RG\bigl(\Map(T^2,\cB_P),\OO\bigr).
\]
\end{prop}
\begin{proof}
By Theorem~\ref{thm:loc} and Lemma~\ref{lem:pairing} the left side is
$\HH_0(B_P)$. The generator is linearized, so Morita invariance
identifies this $G$-module with $\HH_0(\Perf(\Lo_P))$. Hochschild
chains are functions on $L\Lo_P$ by the diagonal formula \cite{BFN,BN}.
Indeed $\Lo_P$ is quasi-compact with an affine diagonal and has a perfect
generator. Now $L\Lo_P\simeq L(L\cB_P)\simeq\Map(T^2,\cB_P)$.
\end{proof}

\subsection{The bracket model}\label{sec:bracket}
For $B\subseteq Q\subseteq G$ parabolic write $\fq=\operatorname{Lie}Q$ and
\[
 \cB_Q=G/Q,\qquad \fq_{\cB_Q}=G\times^Q\fq,\qquad
 \cV_Q=\Tot_{\cB_Q}(\fq_{\cB_Q}\oplus\fq_{\cB_Q}).
\]
Thus $\cV_B$ is the space $\cV$ of \cite[\S3]{HLQ}. On $\cV_Q$ we keep the
notation $\fq_{\cB_Q}$ for the pullback. Let
$\mathscr K_Q$ be the sheaf of Koszul dg algebras of the section $[X,Y]$ of $\fq_{\cB_Q}$
and put
\begin{equation}\label{eq:KQflag}
 \Kos_Q=\RG(\cV_Q,\mathscr K_Q).
\end{equation}
The exterior generators of $\mathscr K_Q$ have
cohomological degree $-1$ and bidegree $(1,1)$. Matrix coordinates
have bidegrees $(1,0)$ and $(0,1)$. For $Q=G$ this gives the algebra
\[
 \Kos_G=(R\otimes\textstyle\bigwedge^\bullet\g^*,\iota_{[X,Y]}).
\]
Forgetting the flag makes every $\Kos_Q$ an algebra over $\Kos_G$.
We use the same convention for $\mathbf G$, with
$\cV_{\mathbf Q}$, $\mathscr K_{\mathbf Q}$ and $\Kos_{\mathbf Q}$
defined using the Lie algebra of $\mathbf Q$.
Here $\Kos_B$ denotes the full-flag Lie bracket complex.
In \cite[\S4, p.~15]{HLQ} the same symbol denotes the group
commutator complex on $B^2$.

\begin{lem}\label{lem:bracket}
There is a $G$-equivariant equivalence of derived algebras, natural
under forgetting steps of a flag,
\[
       \RG(\Map(T^2,\cB_Q),\OO)\cong \Kos_Q\otL_{\Kos_G}\C .
\]
We augment at the zero pair. For $Q=B$ this computes functions
on $\cF_0$ of \cite[\S\S3--4]{HLQ}.
\end{lem}

\begin{proof}
\emph{Framings.}
For $F=\mathbf G$ or $\mathbf Q$ let $\mathscr R(F)$ be the derived fiber over $1$ of the
commutator $F^2\to F$. The torus has two generators and one
commutator relation, so $\mathscr R(F)$ parametrizes local systems
with a frame at the base point and $\Map(T^2,\mathrm B F)\simeq[\mathscr R(F)/F]$.
Mapping into $\cB_Q\simeq\mathrm B\mathbf Q\times_{\mathrm B\mathbf G}\mathrm{pt}$
preserves this fiber product. Pulling the quotient presentation back
to the framed atlas of $\mathbf G$ and using the standard frame on
the trivial system gives the derived Cartesian square
\[
 \begin{CD}
 \Map(T^2,\cB_Q) @>>> \mathbf G\times^{\mathbf Q}\mathscr R(\mathbf Q)\\
 @VVV @VVV\\
 \mathrm{pt} @>{(1,1)}>> \mathscr R(\mathbf G).
 \end{CD}
\]
The bottom arrow includes the constant null-homotopy. Changing the
ambient frame gives the action on $\cB_Q$ and simultaneous conjugation
on the right, with the corresponding change of flag.

\emph{The chart.}
Put $g_1=1+X$ and $g_2=1+Y$ for $X,Y\in\mathfrak{gl}_m$.
The chart is defined by the nonvanishing of
$\delta_{\det}=\det(1+X)\det(1+Y)$. On this open set we have
\[
             g_1g_2g_1^{-1}g_2^{-1}-1=[X,Y]g_1^{-1}g_2^{-1}.
\]
Right multiplication by $g_1^{-1}g_2^{-1}$ is an invertible change of
equations on the ambient algebra. It restricts to the block
triangular algebra of any preserved flag, so the identifications of
Koszul complexes commute with forgetting that flag. Both the chart
and this change of equations are conjugation-equivariant.

The framed base is affine. Computing functions on
the square by the projection formula gives
\begin{equation}\label{eq:chartbase}
 \Kos_{\mathbf Q}[\delta_{\det}^{-1}]\otL_{\Kos_{\mathbf G}[\delta_{\det}^{-1}]}\C
       \cong \Kos_{\mathbf Q}\otL_{\Kos_{\mathbf G}}\C .
\end{equation}
For the left side one may compute on the finite affine \v Cech cover
coming from the flag variety. All intersections are affine, so the
finite totalization commutes with derived base change.
For the equivalence, $\C$ is already a $\Kos_{\mathbf G}[\delta_{\det}^{-1}]$-module
because $\delta_{\det}$ evaluates to $1$. The identification follows by
associativity of derived tensor product and is natural for augmented
maps preserving this localization.

\emph{The scalar summands.}
Splitting off the scalar matrix in both Lie algebras gives
\[
 \Kos_{\mathbf G}\cong \Kos_G\otimes E_{\rm sc},\qquad
 \Kos_{\mathbf Q}\cong \Kos_Q\otimes E_{\rm sc},\qquad
 E_{\rm sc}=\C[u,v]\otimes\bigwedge(\chi).
\]
Here $u=\Tr(X)/m$, $v=\Tr(Y)/m$. The exterior generator
$\chi$ has degree $-1$ and zero differential since every
commutator is traceless. The map on $E_{\rm sc}$ is the identity.
Its contribution to the relative tensor product is exactly
$E_{\rm sc}\otL_{E_{\rm sc}}\C\cong \C$. This proves the assertion,
including equivariance under $\SL_m$.
\end{proof}

\section{Parabolic transfer and invariant block dimensions}\label{sec:parabolic-transfer}
For the principal block, \cite[Thm.~4.1]{HLQ} identifies
$\zl_0^*$ with $\DF_m$ as $G$-modules. We prove directly that
the dual of the center of a block with stabilizer $W_P$ is $\DF_m^{W_P}$.
The key step is to extend Ginzburg's full-flag calculation to partial
flags for the bracket. Fix a partial flag preserved
by a commuting pair $(X,Y)$ with either $X$ or $Y$ regular semisimple.
The full flags that refine it and are preserved by both $X$ and $Y$
form a torsor for the Levi Weyl group $W_P$. This suggests that passing to partial flags amounts
to taking $W_P$-invariants. We establish this in degree zero by
constructing a transfer on the Koszul complexes before specializing
at the zero pair. The case $P=G$ gives Theorem~\ref{thm:comm}.
In type A, specialization yields the $G$-module description in
Theorem~\ref{thm:whole} and the invariant dimensions in
Theorem~\ref{thm:main} and Corollary~\ref{cor:bbasv}.

\subsection{Forgetting refinements}\label{sec:transfer}

The transfer uses only the Lie bracket. Here $G$ is any connected
complex reductive group. Fix a maximal torus $T_0$, a Borel $B$ and
a parabolic $P$ with $T_0\subseteq B\subseteq P$. Write $W$ and $W_P$ for the
Weyl groups of $G$ and the standard Levi of $P$. As before,
$\h=\operatorname{Lie}T_0$ and $\fn$ is the nilradical of $\fb$.
For $Q=B,P,G$ use the bracket complexes of Section~\ref{sec:bracket}
over $R=\C[\g^2]$. Their definition works for any such $G$.
As in the introduction, $A=\C[\Xn]$, where the quotient defining
$\Xiso$ is $\Com/\!/G=\Spec\C[\Com]^G$.
This gives the same reduced fiber product
as \cite[Def.~2.1.4]{Gin}. Indeed, taking $G$-invariants is exact over
$\C$, and the nilpotents of the commuting scheme vanish on $\h^2$.
In type A this agrees with \eqref{eq:X}.
Indeed, simultaneous triangularization and degeneration to the diagonal
give injectivity of restriction of invariant functions, and traces
of monomials restrict to the polarized power sums, generating
$\C[\h^2]^W$.
We use Ginzburg's full-flag calculation with bracket target the
nilradical \cite[Thm.~4.5.2 and Cor.~4.5.3]{Gin} and his results on
the regular locus and density \cite[Lemma~2.1.3 and Cor.~6.2.3]{Gin}.

We call a complex \emph{connective} if it has no strictly positive cohomology.
Although $\mathscr K_P$ is concentrated in nonpositive degrees,
connectivity of $\Kos_P=R\Gamma(\cV_P,\mathscr K_P)$ does not follow
from this alone. Indeed, for $P\ne G$ the incidence variety
$\cV_P$ contains the positive-dimensional projective zero section
$\cB_P$ as a closed subvariety and hence is not affine.
The following result holds before taking the fiber
at the zero pair.
For example, in type A, refining a partial flag for a commuting pair
with $X$ regular semisimple orders the eigenlines within each Levi
block.

\begin{thm}[Parabolic transfer]\label{thm:transfer}
For every connected complex reductive $G$, the complex $\Kos_P$ is
connective and pullback $j:\Kos_P\to \Kos_B$ identifies $\mH^0(\Kos_P)$
with $A^{W_P}$ as bigraded $G$-algebras over $R$. There is a bidegree-zero
$\Kos_P$-linear map $\mathrm{Tr}_P^B:\Kos_B\to \Kos_P$ satisfying
\[
 \mathrm{Tr}_P^B j=|W_P|\,\id,\qquad
 \mH^0(j\mathrm{Tr}_P^B)=\sum_{w\in W_P}w .
\]
\end{thm}

\begin{proof}
Over the regular semisimple locus, forgetting a refinement gives a
finite \'etale cover. We seek a transfer on the complexes whose
degree-zero map sums over this cover. Proper duality supplies a map
in the required direction but initially allows a different weight on
each sheet. We show that these weights are units. Working where
\emph{either} member of the pair is regular semisimple lets us extend
the units across a codimension-two subset of the Cartan square.
They then reduce to a single nonzero constant.

\smallskip\noindent\textbf{Step 1. The full flag.}
The bracket on $\fb$ lands in its nilradical $\fn$. With this smaller
target the Koszul algebra has derived global sections concentrated
in degree zero, equal to $A$ as a bigraded $G$-algebra over
$\C[\g^2\times\h^2]$ by \cite[Thm.~4.5.2 and Cor.~4.5.3]{Gin}.
The two Cartan coordinates here are the projections modulo $\fn$.
There is an exact sequence of homogeneous bundles on $\cB$
\[
 0\longrightarrow\h^*\otimes\OO\longrightarrow\fb_{\cB}^*
       \longrightarrow\fn_{\cB}^*\longrightarrow0 .
\]
The first term gives closed exterior generators in $\mathscr K_B$, since
$[\fb,\fb]\subseteq\fn$. Powers of the ideal they generate are therefore
subcomplexes. The $k$-th graded piece is the smaller Koszul algebra
tensored with $\bigwedge^k\h^*[k]$. The filtration is finite. For $k\ge1$ the graded
pieces have derived global sections concentrated in degree $-k$,
so the ideal has no cohomology in degrees $\ge0$. The long exact
sequence of the quotient now gives
\begin{equation}\label{eq:borel}
   \mH^{>0}(\Kos_B)=0,\qquad \mH^0(\Kos_B)\cong A .
\end{equation}
This is the full-bracket calculation in the proof of
\cite[Cor.~3.2]{HLQ}. It requires no splitting of the sequence of bundles.

\smallskip\noindent\textbf{Step 2. The dual of pullback.}
The incidence condition defining a refinement is closed in the
relative flag variety, so $\cV_B\to \cV_P$ is proper. The maps
$\cV_Q\to\g^2$ are also proper. Put $d=\dim\g$ and $e_Q=\dim\fq$.
The tangent sequence of $\cB_Q$ and the two vertical bundles give
\[
 \dim \cV_Q=d+e_Q,\qquad
 \omega_{\cV_Q}\cong\det(\g^*)\otimes\det(\fq_{\cB_Q}^*).
\]
Exterior multiplication in $\mathscr K_Q$ followed by projection to
$\det(\fq_{\cB_Q}^*)[e_Q]$ induces an isomorphism of $\mathscr K_Q$-modules
\[
 \mathrm R\mathcal H\mathrm{om}_{\cV_Q}
    (\mathscr K_Q,\omega_{\cV_Q}[d+e_Q])
      \cong\mathscr K_Q\otimes\det(\g^*)[d].
\]
Indeed multiplication pairs complementary exterior degrees perfectly
and the Koszul differential is a derivation. The top exterior generator
and the vertical volume form both have weight $(e_Q,e_Q)$.
Consequently the remaining line, with its grading, is independent of
$Q$. With $\mathbb D_R(-)=\RHom_R(-,\omega_{\g^2}[2d])$, proper
duality \cite[Tag~0AU3, part~(2)]{Stacks} gives
\begin{equation}\label{eq:duality}
 \mathbb D_R(\Kos_Q)\cong \Kos_Q\otimes\det(\g^*)[d].
\end{equation}
All maps are $G$-equivariant. The module structure on the dual is
precomposition with multiplication, so the above pairing and the
projection formula make \eqref{eq:duality} $\Kos_Q$-linear.

Apply $\mathbb D_R$ to $j$ and cancel the common line and shift to
obtain a $\Kos_P$-linear map $\widetilde{t}:\Kos_B\to\Kos_P$
of bidegree zero. The composite $\widetilde{t}j$ is multiplication by
$\widetilde{t}(1)$ in the derived category
of $\Kos_P$-modules. This class belongs to
$\bigl(\mH^0(\Kos_P)\bigr)^{0,0}\cong\mH^0(\cB_P,\OO)\cong\C$, since all matrix
coordinates and all exterior generators have positive total weight.
This alone does not determine the weights of $\widetilde{t}$ on
the individual sheets.

\smallskip\noindent\textbf{Step 3. The complexes on each sheet.}
Set
\[
 O=(\g^{\rs}\times\g)\cup(\g\times\g^{\rs}),\qquad
 \mathscr S=\Com\cap O .
\]
Here $\g^{\rs}$ is the regular semisimple locus. Write $\mathscr S_Q$ for the
incidence variety of pairs in $\mathscr S$ with a parabolic of type $Q$
containing both elements in its Lie algebra. On the first open, $\mathscr S$
is the vector bundle of centralizers $\h_X=\ker\ad X$ over $\g^{\rs}$.
The choices of a Borel containing $X$ form the Weyl cover
$G/T_0\times\h^{\rs}\to\g^{\rs}$, $(gT_0,h)\mapsto\operatorname{Ad}_g h$.
It is finite \'etale. Indeed the incidence projection is proper with
finite fibers, and its differential on the flag directions is
$-\ad X$ modulo the Borel, which is invertible. The parabolic choices
are obtained by taking the quotient by the Levi Weyl group. The same description with $Y$ holds on the
second open. Thus $\mathscr S_B\to \mathscr S_P$ is a finite \'etale $W_P$-torsor.

On $O$ we work with the sheaves associated to the $R$-complexes
$\Kos_Q$ and their cohomology sheaves. On the first open make an \'etale
base change in $X$ splitting the Weyl cover. For each resulting flag sheet write $\fq_X$ for the corresponding
parabolic Lie algebra bundle. Since $X$ is regular semisimple,
\[
 \fq_X=\h_X\oplus\fq'_X,\qquad
 \fq'_X=\operatorname{im}(\ad X|_{\fq_X}).
\]
On this sheet the remaining variable is $Y=Y_0+Y'$ in this direct
sum. The bracket is $(0,(\ad X)Y')$. The second summand is an
invertible linear transformation of the fiber coordinates $Y'$, so
its Koszul complex resolves the zero section $Y'=0$. Restricting to
$Y'=0$ and projecting the exterior generators to $\h_X^*$ gives a
quasi-isomorphism of the sheet algebra with
\begin{equation}\label{eq:sheet}
        \displaystyle\bigoplus_{k\ge0}\bigwedge^k_{\OO_{\mathscr S}}\h_X^*[k]
\end{equation}
with zero differential, viewed on the ambient open by pushforward.
The centralizer bundle here is pulled back to $\mathscr S$. The splittings by kernel and image respect
$\fb_X\subseteq\fp_X$, so the restriction of $j$ to any refinement
is the identity in \eqref{eq:sheet}. The same argument on the second
open uses $-\ad Y$. For $Q=G$ these equations cut out the smooth
centralizer bundle scheme-theoretically on each open. Thus the
commuting scheme is smooth on $O$. For every $Q$, restriction of
functions to the zero locus identifies the degree-zero cohomology
sheaf of $\Kos_Q$ on $O$ with the pushforward of $\OO_{\mathscr S_Q}$.
This description agrees on the overlap.

\smallskip\noindent\textbf{Step 4. A single weight for the trace.}
See Example~\ref{ex:traceSLtwo} for the two sheets in type $A_1$.
We check how \eqref{eq:duality} behaves under these splittings.
The $\Kos_Q$ are perfect over $R$ by properness and regularity of $R$.
Locally, a bounded finite free complex $F$ representing $\Kos_Q$
has dual $F^*\otimes_R\omega_{\g^2}[2d]$. Dualizing each finite
free term commutes with restriction and \'etale base change.
After base change, the orthogonal idempotents of the disjoint sheets
act on the dual by precomposition with the same idempotents.
Linearity of \eqref{eq:duality} identifies each summand with its
\emph{own} dual. Suppressing the common line and shift, write
$\phi_{Q,i}$ for this identification from a summand to its dual.
For a sheet $i$ of $P$ and a refinement $j$ we obtain
\[
 \widetilde{t}_{ij}=\phi_{P,i}^{-1}\,\mathbb D_R(j_{ji})\,\phi_{B,j}.
\]
The middle arrow is an isomorphism by Step~3. Components between
unrelated sheets vanish. On degree zero $\widetilde{t}_{ij}$ is linear
over the base sheet, hence multiplication by a unit there.

Equivalently, for $\varphi:\mathscr S_B\to \mathscr S_P$ there is a unique
$u\in\Gamma(\mathscr S_B,\OO_{\mathscr S_B}^{\times})$ such that on $O$
\[
             \mH^0(\widetilde{t})(f)=\operatorname{Tr}_{\varphi}(uf).
\]
Indeed the trace pairing of a finite \'etale algebra is perfect,
as is clear after splitting when it is the ordinary dot product.
The components just computed are the entries of $u$. Uniqueness
glues them on both opens and implies that $u$ is $G$-invariant.

Evaluate $u$ on the standard Borel and the Cartan pairs in
\[
 U_{\h}=(\h^{\rs}\times\h)\cup(\h\times\h^{\rs}) .
\]
The complement in $\h^2$ is a finite union of products of two root
hyperplanes. It has codimension at least two, so both the function
and its inverse extend to the normal affine space $\h^2$. Its only
units are constants. Every point of $\mathscr S_B$ is $G$-conjugate to a
point of this section, since the centralizer of either regular
semisimple member is a Cartan in the chosen Borel and contains the
other member. Thus $u=c_{\rm tr}$ for a single $c_{\rm tr}\in\C^\times$.
We use both opens because, for nonproportional roots $\alpha,\beta$,
the ratio $\alpha(X)/\beta(X)$ is a nonconstant unit on
$\h^{\rs}\times\h$ alone.

\smallskip\noindent\textbf{Step 5. Descent of the projector.}
Set $\mathrm{Tr}_P^B=c_{\rm tr}^{-1}\widetilde{t}$. Its value on $1$ is $|W_P|$ on
$O$, hence globally by Step~2. Thus $\Kos_P$ is a retract of $\Kos_B$ and
is connective by \eqref{eq:borel}.

Over $\g^{\rs}\times\g$ the two Cartan projections identify the
full-flag cover of $\mathscr S$ with the restriction of $\Xn$.
Indeed the pairs in $\mathscr S$ there are semisimple with common
centralizer a Cartan. By \cite[Lemma~2.1.3(ii)]{Gin} the isospectral
cover here is a smooth $W$-torsor, and the projections send the
$|W|$ Borels to distinct lifts distinguished by the first Cartan
coordinate. Step~1 respects these projections. Consequently
$\mH^0(j\mathrm{Tr}_P^B)$ is the sum of the $W_P$-actions after inverting
the discriminant of $X$. The ring $A$ is a domain by
\cite[Lemma~2.1.3(i) and Cor.~6.2.3]{Gin}, so this equality holds
on $A$. Dividing by $|W_P|$ gives the Reynolds projector, whose
image is $A^{W_P}$. Pullback respects products.
\end{proof}

\begin{ex}[The trace for $\s_2$]\label{ex:traceSLtwo}
Take $G=\SL_2$ and $P=G$. Write
\[
 X=\begin{pmatrix}a&b\\d&-a\end{pmatrix},
 \qquad \delta_X=a^2+bd .
\]
On $\delta_X\ne0$ a commuting $Y$ has the form $\nu X$. A full flag
chooses one eigenline of $X$, with eigenvalue $z$. The rings of the
base and its double cover on this open are
\[
 S=\C[a,b,d,\delta_X^{-1},\nu],\qquad S[z]/(z^2-\delta_X).
\]
The function $z$ extends as a Cartan coordinate on the full-flag
space. Its image under $\mH^0(\widetilde{t})$ is $G$-invariant of
bidegree $(1,0)$, hence a $G$-invariant linear form in $X$ and
therefore zero. Write
$\mH^0(\widetilde{t})(1)=2c_{\rm tr}$ with $c_{\rm tr}\in\C$ by Step~2.
For $f,g\in S$ we obtain
\[
 \mH^0(\widetilde{t})(f+zg)=2c_{\rm tr} f,\qquad
 u=c_{\rm tr},\qquad \mH^0(\mathrm{Tr}_G^B)(f+zg)=2f .
\]
Indeed the trace pairing in the basis $1,z$ has matrix
$\operatorname{diag}(2,2\delta_X)$, so the first formula gives the
second. At $(X,Y)=(\operatorname{diag}(1,-1),0)$ the two idempotents
$(1\pm z)/2$ both map to $c_{\rm tr}$, which is nonzero since the dual
of each sheet map is invertible. Normalizing the full-flag duality
to give weight one to the $+1$ eigenline therefore makes $u=1$ on
both sheets. In the split model \eqref{eq:sheet}, pullback is
diagonal, so module linearity gives $(F_+,F_-)\mapsto F_++F_-$
for the normalized transfer in every degree. The same computation
with $Y$ covers the other open.

In this example the bracket identifies $\bigwedge^2\s_2$ with $\s_2$,
so the commuting scheme is also the determinantal variety of
$3\times2$ matrices of rank at most one.
\end{ex}

\begin{cor}\label{cor:nested}
Let $B\subseteq P\subseteq Q\subseteq G$ and let
$j_P^Q:\Kos_Q\to\Kos_P$ be pullback. There is a bidegree-zero
$\Kos_Q$-linear transfer $\mathrm{Tr}_Q^P:\Kos_P\to\Kos_Q$ with
\[
 \mathrm{Tr}_Q^P j_P^Q=[W_Q:W_P]\,\id,\qquad
 \mH^0(\mathrm{Tr}_Q^P)(f)=\sum_{wW_P\in W_Q/W_P}wf
 \quad(f\in A^{W_P}).
\]
\end{cor}
\begin{proof}
Write $j_B^P$ for pullback to full flags. Set
$\mathrm{Tr}_Q^P=|W_P|^{-1}\mathrm{Tr}_Q^B j_B^P$. The first identity follows from
$j_B^P j_P^Q=j_B^Q$ and Theorem~\ref{thm:transfer}. On degree zero,
pulling the result back to full flags gives
$|W_P|^{-1}\sum_{w\in W_Q}wf$. Each coset contributes $|W_P|$
equal terms since $f$ is $W_P$-fixed. Pullback is injective in
degree zero, proving the formula.
\end{proof}

\subsection{The commuting scheme}\label{sec:comm}

\begin{proof}[Proof of Theorem~\ref{thm:comm}]
Take $P=G$, so that $\cV_G=\g^2$. The image of the degree $-1$
differential of $\Kos_G$ is precisely the ideal generated by
the components of $[X,Y]$. Thus Theorem~\ref{thm:transfer} gives
\[
 R/\bigl(\xi([X,Y])\mid \xi\in\g^*\bigr)
 \cong \mH^0(\Kos_G)\cong A^W
\]
without passing to the radical. Since $A$ is a normal domain, so is
$A^W$. Indeed an element of $\operatorname{Frac}(A^W)$ integral over
$A^W$ belongs to $A$ by normality and is fixed by $W$.
\end{proof}

\begin{cor}\label{cor:commCM}
The commuting scheme of a complex reductive Lie algebra is
Cohen--Macaulay.
\end{cor}
\begin{proof}
By Theorem~\ref{thm:comm} the commuting scheme is its own
normalization. Ginzburg proves that this normalization is
Cohen--Macaulay \cite[Cor.~1.3.5]{Gin}.
\end{proof}

\subsection{Specialization at the zero pair in type A}
We return to $G=\SL_m(\C)$ and $P=P_J$, so $W_P=W_\lambda$.
For $W_\lambda\ne W$, the quotient $\Xiso_m/W_\lambda$ retains
partial spectral data. Its normality does not follow from
Theorem~\ref{thm:comm}.

\begin{cor}\label{cor:loops}
There is an isomorphism of $G$-algebras
\[
              \mH^0\RG(\Map(T^2,\cB_P),\OO)\cong\DF_m^{W_P} .
\]
\end{cor}
\begin{proof}
Degree zero of a derived tensor product of connective algebras is
the ordinary tensor product of their degree-zero algebras. Using
Lemma~\ref{lem:bracket} and Theorem~\ref{thm:transfer} gives
\[
 \mH^0(\Kos_P\otL_{\Kos_G}\C)
   \cong A^{W_P}\otimes_{\mH^0(\Kos_G)}\C
   \cong A^{W_P}/R_+A^{W_P}
   \cong(A/R_+A)^{W_P} .
\]
The matrix coordinates generate the augmentation ideal, giving the
middle isomorphism. They are $W_P$-fixed, so averaging gives the last
isomorphism.
\end{proof}

\begin{proof}[Proof of the $G$-module isomorphism in Theorem~\ref{thm:whole}]
By Proposition~\ref{prop:trace} the dual of $\zl_{[\lambda]}$
is the space of degree-zero double-loop functions. Corollary~\ref{cor:loops}
identifies the latter with $\DF_m^{W_P}=\DF_m^{W_\lambda}$ as a $G$-module.
Dualizing gives the assertion.
\end{proof}

\subsection{The Cartan coordinates of the zero fiber}

In \cite[Cor.~3.2]{HLQ} we proved that the Cartan-coordinate map
is surjective. A dimension count then gave injectivity in the proof
of \cite[Thm.~1.1]{HLQ}. Here we prove both assertions directly by
determining which invariant functions lie in the ideal generated by
the matrix entries.

\begin{prop}\label{prop:cartan}
Pullback along the ordered joint spectrum induces a $W$-equivariant
isomorphism of bigraded algebras
\begin{equation}\label{eq:cartan}
              \DC_m\xrightarrow{\ \cong\ }\DF_m^G .
\end{equation}
\end{prop}

\begin{proof}
Put $R_{\h}=\C[\h^2]\cong D/(\sum_i x_i,\sum_i y_i)$ and let
$\sigma:\Xn_m\to\h^2$ be the ordered spectrum.
The map sending $(\ux,\uy)$ to the pair of diagonal matrices with ordered
spectrum $(\ux,\uy)$ lifts to a section $\delta$ of $\sigma$. Indeed, it
lifts uniquely on the open set where the $x_i$ are distinct, since
$\Xiso_m$ is smooth there \cite[Lemma~2.1.3 and Definition~2.1.4]{Gin}.
Pullback along this lift maps $A$ to $\operatorname{Frac}(R_{\h})$.
Its values are integral over $R_{\h}$ by finiteness of normalization.
Since $R_{\h}$ is a polynomial ring and hence normal, these values
belong to $R_{\h}$. This extends $\delta$ to all of $\h^2$. Every point over this open set is conjugate to a
point of the section, and the open set is dense. Consequently
$\sigma^*:R_{\h}\to A^G$ is an isomorphism with inverse $\delta^*$,
as in \cite[\S6.7]{Gin}.

By exactness of $G$-invariants, the kernel of the resulting surjection
$R_{\h}\to\DF_m^G$ is $I_{\rm diag}=\delta^*((R_+A)^G)$. It contains the polarized
power sums
\[
 p_{a,b}=\sum_i x_i^a y_i^b=\delta^*\Tr(X^aY^b),
 \qquad a+b>0.
\]
They generate the positive-degree invariant ideal in $R_{\h}$. Indeed,
products of power sums expand as sums over index tuples. Subtracting
the terms with repeated indices, by induction on the number of
distinct indices, gives every monomial orbit sum up to a nonzero
integer factor. This argument in $D$ passes to $R_{\h}$ by averaging.

For the reverse inclusion, the trace pairing identifies multiplication
by the matrix entries with the surjection
\[
 A\otimes(\g\oplus\g)\longrightarrow R_+A,\qquad
 (F,F')\longmapsto\Tr(XF)+\Tr(YF').
\]
Taking invariants, we may take $F,F'$ to be $G$-equivariant regular
maps $\Xn_m\to\g$. The torus $T_0$ fixes the section, so
$F\circ\delta$ is diagonal, with entries $f_i\in R_{\h}$. When
$(x_i,y_i)=(x_j,y_j)$ the subgroup $\SL_2$ acting on these two
coordinates fixes the point of $\Xiso_m$ below $\delta(\ux,\uy)$.
Being connected, it fixes every point of the finite normalization
fiber. Equivariance of $F$ therefore implies
\[
                 f_i-f_j\in(x_i-x_j,y_i-y_j)\subset R_{\h} ,
\]
since this linear ideal is radical.

These congruences allow simultaneous polynomial interpolation.
In $R_{\h}[z,w]$ put $I_i=(z-x_i,w-y_i)$. The elements $f_i$ modulo
$I_i$ agree in each quotient by $I_i+I_j$. The $2m$ elements
$z-x_i,w-y_i$ form an independent linear coordinate system, since
their respective averages recover $z,w$. Thus each $I_i$ is generated
by a pair of coordinate variables. For each monomial in these new
variables, take its coefficient from any quotient by $I_i$ in which
it survives, taking zero if there is none. Pairwise agreement makes
this well defined, and only finitely many coefficients are nonzero.
This gives $f(z,w)=\sum_{a,b} f_{a,b}z^aw^b$ with coefficients in
$R_{\h}$ such that $f(x_i,y_i)=f_i$ for every $i$. Hence
\[
 \delta^*\Tr(XF)
      =\sum_i x_i f_i=\sum_{a,b} f_{a,b}p_{a+1,b}.
\]
The same argument for $Y,F'$ gives $I_{\rm diag}=R_{\h}\,(R_{\h}^W)_+$. The two linear
relations defining $R_{\h}$ already belong to $D^W_+$, so the quotient
is $\DC_m$. Finally, $\sigma$ intertwines permutations of the ordered
pairs and both dilations, proving the equivariance and the grading.
\end{proof}

The interpolation argument also controls adjoint covariants under normalization.

\begin{cor}\label{cor:adjoint}
Normalization induces an isomorphism
\[
 (A_{\re}\otimes\g)^G\xrightarrow{\ \cong\ }(A\otimes\g)^G .
\]
Consequently $\Hom_G(\g,\zl_{[\lambda]})=0$ for every block.
\end{cor}
\begin{proof}
By the interpolation argument above, every $G$-equivariant map $F:\Xn_m\to\g$
agrees on the diagonal section with $\sum f_{a,b}X^aY^b$, where
the coefficients are pulled back from the ordered spectrum. Both
maps are equivariant, so they agree on the dense union of translates
of the section. Thus all entries of $F$ belong to $A_{\re}=\C[\Xiso_m]$.
Every copy of $\g$ in $A$ is obtained from such a map by the trace
pairing. Exactness of invariants lifts any $G$-map $\g\to\DF_m$
to $A$, but the image of $A_{\re}$ in $\DF_m$ is $G$-trivial.
Indeed, the matrix coordinates vanish in the zero fiber, leaving only
the Cartan coordinates, on which $G$ acts trivially. Hence
$\Hom_G(\g,\DF_m)=0$. The $G$-module isomorphism in Theorem~\ref{thm:whole}
and self-duality of $\g$ give the claim.
\end{proof}

\subsection{Invariant harmonics and block dimensions}
\begin{proof}[Proof of the vector space and dimension formulas in Theorem~\ref{thm:main}]
By reductivity, taking $G$-invariants commutes with duality on the
finite modules at hand. The actions of $G$ and $W_\lambda$ commute, so
\[
 \zl_{[\lambda]}^G\cong
       \bigl((\DF_m^G)^{W_\lambda}\bigr)^*
       \cong (\DC_m^{W_\lambda})^*\cong \DHarm_m^{W_\lambda} .
\]
The last isomorphism is apolar duality.
Evaluation at the basis vector $e_{\overline{\lambda}}$ identifies the Hom space in
Theorem~\ref{thm:main} with this invariant subspace. Its inverse sends
$v$ to the map $e_{w\cdot\overline{\lambda}}\mapsto wv$.

For the dimension put $n=m+1$. Forgetting the grading in
\cite[Prop.~3.13]{Hai} gives the character of $\DC_m$ as the sign
character times the permutation character on parking functions.
The same holds for its dual $\DHarm_m$. Pollak's circular parking
argument \cite[Prop.~2.6.1]{HaiPF} realizes the permutation set as
$(\Z/n)^m$ modulo diagonal translation.
Park $m$ cars
clockwise on $n$ circular spaces. The vacant space is independent
of the order of arrival. Indeed two adjacent arrivals either find
distinct first available spaces or fill the same two successive free
spaces in either order. Translating the vacancy to the last space
therefore selects a unique ordinary parking function in each orbit,
equivariantly under permutation of cars. Equivalently each orbit
contains a unique vector of sum zero since $(m,n)=1$, identifying this
permutation set with $\Y/n\Y$.
Taking $W_\lambda$-invariants therefore amounts to alternation in each block,
followed by common translation invariants. Before taking translation
invariants the resulting space is
$\bigotimes_k\bigwedge^{m_k}\C[\Z/n]$.
A basis up to signs is indexed by tuples of subsets of sizes $m_k$.
A translation stabilizing such a tuple has order dividing each $m_k$
and $n$, hence dividing both $m$ and $m+1$. Thus the action on the
indices is free. Each orbit contributes one invariant line, proving
\eqref{eq:dimension}.
\end{proof}

\subsection{Connections to the affine Springer fiber}\label{sec:bbasv}

\paragraph{Conventions and hypotheses.}
In type A, the standing assumptions of \cite[\S1.1]{BBASV} are that $\check G$
is connected, quasi-simple and simply connected, and that $\ell$ is
odd, greater than the Coxeter number $h$ and prime to the Cartan
determinant. For $\check G=\SL_m$ both $h$ and the determinant are $m$.
Thus \cite[Cor.~4.15 and Thm.~C]{BBASV} apply under
\eqref{eq:assumption-on-ell}. In particular $(h,\ell)=1$, so the dimension formula
already follows from \cite[(2.46)]{BBASV} in the published numbering.

In type A, the normalized form identifies the coweight lattice of
\cite[\S\S1.1--1.2]{BL} with $\X$ and the simple coroots with
the simple roots. With this full torus we take the specialization
$K_{\ell\nu}=1$ for every $\nu\in\X$, as in the simply connected
presentation of \cite[\S\S3.1 and 3.2.3]{BBASV}.
Since $[\X:\Y]=m$ is prime to $\ell$ by \eqref{eq:assumption-on-ell}, inclusion induces
\[
 \Y/\ell \Y\xrightarrow{\cong}\X/\ell\X .
\]
Thus each $K_\nu$ is a product of the $K_i=K_{\alpha_i}$, and the
inverse lattice isomorphism expresses it uniquely in the torus
generated by the $K_i$ with $K_i^\ell=1$ used in Section~\ref{sec:intro}.
The commutation relations with $\mathsf{E}_i,\mathsf{F}_i$ depend only on the pairings
modulo $\ell$. Thus the presentations give the same finite algebra. The
identification fixes the simple root generators, so the divided-power
commutators of Section~\ref{sec:intro} give the same action on its center.
The $\bullet$-orbits in \cite[\S2.1.3 and Rem.~4.3]{BBASV} are
precisely our $[\lambda]$.

\begin{proof}[Proof of Corollary~\ref{cor:bbasv}]
Since each block is $G$-stable, we may sum the invariant dimensions $\dim\DC_m^{W_\lambda}$
computed in \eqref{eq:dimension} using apolarity.

For each $j\in\Z/\ell\Z$ let $n_j$ be its multiplicity in a tuple
representing $\overline{\lambda+\rho}$. Passing to the $W$-orbit forgets the order
of the entries. By Section~\ref{sec:ajs}, the blocks thus correspond to
lists $(n_j)$ of sum $m$ modulo cyclic translation of the indices.
This action is free. Indeed, a translation by $d$ preserving the list
fixes $\sum_j jn_j$ modulo $\ell$, so $md=0$ and hence $d=0$ by \eqref{eq:assumption-on-ell}.

The nonzero $n_j$ are the Levi block sizes. Each block occurs $\ell$
times in the sum over lists. Setting $M=(m+1)\ell$, we obtain from
\eqref{eq:dimension}
\[
 \dim\zl(\ul_q(\s_m))^G
 =\frac1{\ell(m+1)}
   \sum_{\substack{\sum_j n_j=m\\n_j\ge0}}
       \prod_{j=0}^{\ell-1}\binom{m+1}{n_j}
 =\frac1M[x^m](1+x)^M
 =\frac1M\binom Mm .
\]
This is the rational $(M-m,m)$-Catalan number since
$\gcd(M-m,m)=\gcd(\ell,m)=1$.

On the cohomology side, with $r$ the rank and $e_1,\ldots,e_r$ the
exponents of $W$, \cite[Thm.~C, Thm.~2.12]{BBASV} gives
\[
 \dim\mH^\bullet({}^0\mathrm{Gr}^{\zeta}_{\gamma_\ell},\C)^{W_{\ell,\mathrm{ex}}}
  =\frac{1}{|W|}\prod_{i=1}^r\bigl((h+1)\ell-h+e_i\bigr).
\]
Here $\zeta=q$, $r=m-1$, $h=m$, $e_i=i$ and $|W|=m!$. Hence
\[
 \dim\mathscr H_\ell^{W_{\ell,\mathrm{ex}}}
 =\frac{1}{m!}\prod_{i=1}^{m-1}(M-m+i)
 =\frac1M\binom Mm .
\]
The algebra embedding of \cite[Cor.~4.15]{BBASV} is therefore
surjective. Write $\mathscr H_{\ell,[\lambda]}$ for the cohomology of
the union of components indexed by the shifted extended orbit
$[\lambda]$ in \cite[Lemma~2.6(a)]{BBASV}. By
\cite[Thm.~B(b) and Rem.~4.3]{BBASV}, $\mathbf a$ takes each
$\mathscr H_{\ell,[\lambda]}^{W_{\ell,\mathrm{ex}}}$ into
$\zl_{[\lambda]}^G$. The isomorphism of the direct sums is thus
an isomorphism on each summand.
\end{proof}

\paragraph{The parabolic contributions.}
Under the additional hypothesis $(\ell,m+1)=1$ of \cite[\S1]{HKL},
the first two authors and O.~Kivinen obtain the same Catalan number by
decomposing the cohomology into blocks \cite[Cor.~1.4 and Thm.~2.7]{HKL}.
After taking invariants for the left action, the formulas of
\cite[Prop.~2.3 and (3.1)--(3.2)]{HKL} select the sign component for the right
$W_\lambda$-action on $\DC_m\otimes\operatorname{sgn}_W$.
Since $\operatorname{sgn}_W$ restricts to $\operatorname{sgn}_{W_\lambda}$,
the resulting dimension is $\dim\DC_m^{W_\lambda}$. Our proof uses
Theorem~C of \cite{BBASV}, for which \eqref{eq:assumption-on-ell}
suffices.

For example, $m=4$ and $\ell=5$ satisfy \eqref{eq:assumption-on-ell}
but have $(\ell,m+1)=5$. The types $(1,1,1,1)$,
$(2,1,1)$, $(2,2)$, $(3,1)$ and $(4)$ occur in $1,6,2,4,1$ blocks,
respectively, by counting the lists above. Their contributions give
\[
 125+6\cdot50+2\cdot20+4\cdot10+1=506=\frac1{25}\binom{25}{4}.
\]

\paragraph{The torus comparison.}
On the block $[\lambda]$ the torus assertion of
\cite[Conj.~A and Conj.~4.2]{BBASV} asks whether the restriction
\[
 \mathbf a:\mathscr H_{\ell,[\lambda]}^{\ell\X}
       \hookrightarrow\zl_{[\lambda]}^{T_0}
\]
is an algebra isomorphism. By \cite[Thm.~A(b) and Rem.~4.3]{BBASV}
and Corollary~\ref{cor:bbasv},
\[
 \zl_{[\lambda]}^G
   =\mathbf a\bigl(\mathscr H_{\ell,[\lambda]}^{W_{\ell,\mathrm{ex}}}\bigr)
   \subseteq\mathbf a\bigl(\mathscr H_{\ell,[\lambda]}^{\ell\X}\bigr)
   \subseteq\zl_{[\lambda]}^{T_0}.
\]
The outer terms agree whenever $G$ acts trivially on the block center.
This proves the torus assertion in particular for the blocks of
Theorem~\ref{thm:large}. The argument leaves open the torus assertion
in general and the assertion about the center of the weight-graded
module category.

\section{Multiplication via the partial Vandermonde}\label{sec:products}

Section~\ref{sec:parabolic-transfer} determines the invariant block
center as a vector space. To recover multiplication we first show
that $\Delta_P$ generates $\DHarm_m^{W_P}$ under $\mathcal A_P$.
This gives the evaluation map $H_P$ and the product $\circ_P$.
We then recover the same operators from two geometric actions.
For exterior multiplication we transpose derivations in the second
loop variables. For the center of the derived fiber we use loop
composition. Lemma~\ref{lem:recognition} identifies both products
with $\circ_P$, giving $F_P$ in Theorem~\ref{thm:main}(ii) and the
isomorphism in Proposition~\ref{prop:qcyclic}.

Readers interested in the normality criterion can go directly from
Section~\ref{sec:parabolic-transfer} to Section~\ref{sec:whole}. Only the resulting
algebra descriptions there require the product calculations.
\subsection{A cyclic vector for invariant harmonics}
\begin{prop}\label{prop:cyclic}
Evaluation $H_P$ at $\Delta_P$ identifies
$\mathcal A_P/\operatorname{Ann}_{\mathcal A_P}(\Delta_P)$ with
$\DHarm_m^{W_P}$ as a bigraded algebra for the product and grading
of Theorem~\ref{thm:main}(ii).
\end{prop}
\begin{proof}
The polynomial $\Delta_P$ is harmonic since constant-coefficient
differentiation preserves harmonics. It is nonzero because
$(\Delta/\Delta_L)(\partial_{\ux})\Delta_P=
\Delta(\partial_{\ux})\Delta\ne0$.
By Haiman's operator theorem \cite[Thm.~4.2]{Hai}, every
$f\in\DHarm_m^{W_P}$ is $Q(\partial_{\ux},E)\Delta$ for a polynomial
$Q(t,u)$ in formal variables. Averaging the equality over $W_P$ gives
\[
 f=Q_{\rm alt}(\partial_{\ux},E)\Delta,\qquad
 Q_{\rm alt}(t,u)=\frac{1}{|W_P|}\sum_{w\in W_P}
      \operatorname{sgn}(w)\,Q(w^{-1}t,u).
\]
Indeed the $E_r$ are fixed and $\Delta$ transforms by the sign.
Each coefficient of $u^\nu$ vanishes on every reflecting hyperplane
of $W_P$. The distinct linear factors are relatively prime in pairs,
so $Q_{\rm alt}=\Delta_L(t)Q_0(t,u)$ with $Q_0$ invariant in $t$.
This divisibility takes place before imposing any operator relations.
It follows that $f=Q_0(\partial_{\ux},E)\Delta_P$. The converse inclusion
follows from invariance and Haiman's theorem. The operators commute,
so the annihilator is an ideal. Counting derivatives and $y$ factors
gives the asserted grading.
\end{proof}

\begin{ex}
For $m=3$ and $W_P=\W_{\{1,2\}}$, put $d=x_1-x_2$ and
$s=(x_1+x_2)/2-x_3$. The differential operator in
\eqref{eq:partial-Vand} gives
\[
 \Delta_P=2\partial_d\bigl(d(s^2-d^2/4)\bigr)
          =2s^2-\tfrac32d^2,\qquad
 \Delta/\Delta_L=s^2-\tfrac14d^2.
\]
On polynomials in $d,s$ the Laplacian $\sum_i\partial_{x_i}^2$
acts as $2\partial_d^2+\tfrac32\partial_s^2$. It kills $\Delta_P$
and sends $\Delta/\Delta_L$ to $2$. Thus the quotient used in the
nonvanishing argument above cannot itself serve as the harmonic
cyclic vector.
\end{ex}

We will use the following consequence of cyclicity for both products.
\begin{lem}\label{lem:recognition}
Put $H=\DHarm_m^{W_P}$. Suppose a commutative unital algebra $C$
of dimension $\dim H$ acts unitally on $H$ through $\rho$, with image
containing the operators in $\mathcal A_P$. Then
\[
        C\longrightarrow(H,\circ_P),\qquad u\longmapsto\rho(u)\Delta_P
\]
is an algebra isomorphism.
\end{lem}
\begin{proof}
Evaluation is onto by Proposition~\ref{prop:cyclic}, hence bijective.
Writing $f=\rho(u)\Delta_P$ and $g=\psi\Delta_P$, commutativity gives
$\rho(u)g=\psi f=f\circ_P g$. This proves multiplicativity.
\end{proof}

\subsection{The cotangent-bundle grading}\label{sec:cotgrade}
We retain the grading of Theorem~\ref{thm:main} and write
$\pi:\Ntilde_P\to\cB_P$ for the cotangent projection.
Fiber coordinates and their differentials have weight $2$, so only
even $i+j$ occur. The summand vanishes for $a<b$ by cohomological
degree and for $b<0$ because the corresponding form has weight $2b$.

\begin{prop}\label{prop:bigraded}
Using polynomial bidegrees on $\DF_m$ and $\DHarm_m$, there are isomorphisms
\[
 (\zl_P^{a,b})^*\cong(\DF_m^{W_P})^{N_P-a,b},
 \qquad
 (\zl_P^G)^{a,b}\cong(\DHarm_m^{W_P})^{N_P-a,b}.
\]
The first isomorphism is $G$-equivariant. In particular
$\zl_{[\lambda]}\cong\zl_P$ as $G$-modules.
\end{prop}

\begin{proof}
\emph{The two loop degrees.}
Let $\mathscr C=\bigoplus_{r,s}\mathscr C^{r,s}$ be the algebra of functions
on $L^2\cB_P$ over $\cB_P$ in the iterated HKR presentation. We regard
each $\mathscr C^{r,s}$ as a vector bundle on $\cB_P$. In local coordinates
$q_i$ the algebra is freely generated in the graded-commutative sense by
\[
 \eta_i=d_1q_i,\quad \theta_i=d_2q_i,\quad
 \sigma_i=d_1d_2q_i
 \qquad\text{of bidegrees }(1,0),\ (0,1),\ (1,1).
\]
Here $d_1,d_2$ are the two odd derivations with $d_1d_2=-d_2d_1$,
and the cochain differential is zero. A monomial with $u,h,v$ factors of
types $\eta,\theta,\sigma$, respectively, has $(r,s)=(u+v,h+v)$.
Thus $\mathscr C^{r,s}$ occurs in cohomological degree $-r-s$, with
$r+s=u+h+2v$ as also used in Lemma~\ref{lem:pieces} below. The $(k_1,k_2)$-fold
self-cover of the torus acts on this summand by $k_1^r k_2^s$.
Indeed the affine description in \cite[Prop.~4.4]{BN} uses the
square-zero extension by a shifted copy of the test algebra, on
which a cover of the circle multiplies the shifted summand by its
degree. Apply this twice.

\smallskip\noindent\emph{Coverings and the determinant chart.}
We compare this action to the polynomial grading on the
determinant chart of Lemma~\ref{lem:bracket}.
For positive integers $k_1,k_2$, the cover acts
on framed holonomies by $(g_1,g_2)\mapsto(g_1^{k_1},g_2^{k_2})$ and fixes the
framed trivial pair. The induced map on matrix coordinates is
\[
     X\longmapsto (1+X)^{k_1}-1,\qquad Y\longmapsto (1+Y)^{k_2}-1 .
\]
The pullback of $\delta_{\det}$ is
$\det(1+X)^{k_1}\det(1+Y)^{k_2}$, a unit on the same chart with augmentation
one. In particular the map is defined on the localized diagram.

For full flags the quotient lines give the identical substitutions
on ordered eigenvalues. The matrix and ordered spectral coordinates
generate $\mathbf A_{\re}$, the reduced isospectral coordinate ring.
The substitutions are dominant, as one sees on simultaneous diagonal
pairs and their conjugates, with both input and output first spectra
distinct. Thus they determine the map on $\mathbf A[\delta_{\det}^{-1}]$
by passage to fractions. Naturality of pullback to full flags and
Theorem~\ref{thm:transfer} determine the map for $P$ by restriction
to $W_P$-invariants.

To see precisely what happens on removing the open restriction, put
$I_{\rm mat}\subset\C[(\mathfrak{gl}_m)^2]$ equal to the ideal
generated by all entries of $X,Y$.
The connective calculation of Corollary~\ref{cor:loops} on the two
sides of \eqref{eq:chartbase} gives the canonical localization map
\[
 \frac{\mathbf A^{W_P}}{I_{\rm mat}\mathbf A^{W_P}}
 \ \xrightarrow{\ \cong\ }\
 \frac{\mathbf A^{W_P}[\delta_{\det}^{-1}]}
      {I_{\rm mat}\mathbf A^{W_P}[\delta_{\det}^{-1}]} .
\]
The two substitutions extend polynomially to all matrices and
preserve $I_{\rm mat}$. Their lifts to the normalization are
constructed below. Once lifted they commute with this map, since
they agree on the localized generators and hence on fractions.
Consequently the induced map on the left is the covering action.
Only the map on degree-zero functions is needed here.

\smallskip\noindent\emph{Interpolation on the finite fiber.}
Put $F_{k,t}(z)=((1+tz)^k-1)/t$ with $F_{k,0}(z)=kz$.
Use $F_{k_1,t}$ for $X$ and $F_{k_2,t}$ for $Y$. Applying the same polynomials to the
ordered eigenvalues gives a morphism on the reduced isospectral
variety over $\mathbb{A}^1_t$. Each specialization is dominant by the same
diagonal argument. Composing with normalization on the source gives
a dominant map from a normal variety, so it lifts uniquely to the
normalization on the target. Uniqueness also holds after each
specialization by dominance, and gives $G\times W$-equivariance.
Every polynomial has zero constant term in $z$, so this family
preserves the full matrix ideal.

The polynomials need not preserve trace zero. We take the quotient
by the \emph{full} matrix ideal first. Indeed splitting off the two
traces gives $\mathbf A\cong A[u,v]$, since normalization commutes with
adjoining polynomial variables. Under this splitting the ideal is
$(R_+,u,v)A[u,v]$. Since $W_P$ fixes the scalar coordinates,
\[
 \mathbf A^{W_P}/I_{\rm mat}\mathbf A^{W_P}
 \cong A^{W_P}[u,v]/(R_+,u,v)A^{W_P}[u,v]
 \cong \DF_m^{W_P}.
\]
Both scalar coordinates vanish on this fiber for every parameter. At $t=0$
the operator is ordinary dilation by $(k_1,k_2)$.

On each finite-dimensional $G$-multiplicity space of this fixed
fiber the matrix entries, hence the coefficients of its characteristic
polynomial, are polynomial in $t$. For $t\ne0$ the operator is conjugate
to the one at $1$ by simultaneous dilation, so these coefficients are
constant on a dense open and therefore also at $0$.
Taking $k_1=2$, $k_2=3$ separates all pairs of nonnegative degrees. Both
endpoint operators are diagonalizable, so
\begin{equation}\label{eq:loopdegrees}
 \mH^{r+s}(\cB_P,\mathscr C^{r,s})\cong (\DF_m^{W_P})^{r,s}
\end{equation}
as $G$-modules.

\smallskip\noindent\emph{The reflection of the first degree.}
Write $\mathscr F=\bigoplus_{j,b}\mathscr F^j_{2b}$ for the algebra of
forms, with $\mathscr F^j_{2b}=(\pi_*\Omega_{\Ntilde_P}^j)_{2b}$.
We claim that
\begin{equation}\label{eq:bundlepair}
 (\mathscr F^j_{2b})^*\otimes\omega_{\cB_P}
                   \cong\mathscr C^{N_P+b-j,b}.
\end{equation}
The algebras $\mathscr C$ and $\mathscr F$ contain the same exterior algebra
$\mathscr E=\bigoplus_k\Omega_{\cB_P}^k[k]$ generated by the $\eta_i$. On the cotangent side let $p_i$ be fiber coordinates for the
covector $\sum_i p_i\,dq_i$ and put $\zeta_i=d_1p_i$. The extra
generators over $\mathscr E$ are $p_i,\zeta_i$ on one side and
$\theta_i,\sigma_i$ on the other. In the tensor product over
$\mathscr E$ the element
\[
    d_1\left(\sum_i p_i\theta_i\right)
           =\sum_i(\zeta_i\theta_i+p_i\sigma_i)
\]
is independent of coordinates, since $\sum_i p_i\theta_i$ is the
tautological contraction. It is an even coevaluation for the
relative generators. Its $b$-th power divided by $b!$ pairs the
relative degree-$b$ monomials perfectly. Indeed each monomial in
the even $p_i$ and the distinct odd $\zeta_i$ has the complementary
dual monomial with the same exponents in $\sigma_i,\theta_i$, up to
an invertible factorial and a sign. The sum of the two first degrees
in this coevaluation is $b$. To pass from the $\mathscr E$-dual to
the $\OO_{\cB_P}$-dual tensored with $\omega_{\cB_P}$, use multiplication into the
top exterior power in $\eta$. This adds $N_P$ to the sum of the first
degrees and proves \eqref{eq:bundlepair}.

The symplectic form of weight $2$ identifies $j$-vectors of weight
$-i-j$ with $j$-forms of weight $j-i=2b$. The projection $\pi$ is
affine, so Serre duality on $\cB_P$ and \eqref{eq:bundlepair} give
\[
  (\zl_P^{a,b})^*
    \cong \mH^{N_P-i}(\cB_P,\mathscr C^{N_P+b-j,b})
    = \mH^{N_P-a+b}(\cB_P,\mathscr C^{N_P-a,b}).
\]
Now \eqref{eq:loopdegrees} gives the first isomorphism. Taking
$G$-invariants in its dual and using \eqref{eq:cartan} and apolarity
gives the second. Summing the first over $(a,b)$ and applying
the $G$-module isomorphism in Theorem~\ref{thm:whole} proves the last assertion.
\end{proof}

For the character calculation, choose a $G$-module isomorphism
$\phi_\lambda:\zl_{[\lambda]}\xrightarrow{\cong}\zl_P$ and set
$\zl_{[\lambda]}^{a,b}=\phi_\lambda^{-1}(\zl_P^{a,b})$. Then
\[
 (\zl_{[\lambda]}^G)^{a,b}\cong(\zl_P^G)^{a,b}
              \cong(\DHarm_m^{W_\lambda})^{N_P-a,b}.
\]
For $\lambda=0$ we have $P=B$ and $\zl_0\cong\zl_B$, with the
reflection $(a,b)\mapsto(\binom m2-a,b)$ of \cite[Thm.~1.1(ii)]{HLQ}. The $G$-character of each piece is independent of
$\phi_\lambda$. This arbitrary choice need not respect multiplication, even on
invariants. To obtain a multiplicative bigrading on invariants,
choose $\phi_\lambda$ there to be $\mathscr T_P\Phi_P$, where
$\mathscr T_P$ is the contraction in Theorem~\ref{thm:main}(iii),
defined in \eqref{eq:toddoperator}. This composite takes multiplication
to $\wedge$. Extend it by a $G$-module isomorphism on the nontrivial
isotypic components. In contrast, $\Phi_P$ alone transports the
product to $\star_P$, which need not preserve the second degree.

\subsection{Logarithmic Cartan coordinates}
The interpolation argument above determines the bigraded character.
For the product we need a specific algebra map on the invariant
fiber. Taking logarithms makes the two covering actions homogeneous.

\begin{lem}\label{lem:logcartan}
There is a bigraded algebra isomorphism
\[
 \DC_m^{W_P}\xrightarrow{\sim}
 \mH^0\RG(L^2\cB_P,\OO)^G .
\]
If $Q$ is a homogeneous $W_P$-invariant polynomial, the image of
$Q(\uy)$ is the class $Q(c_1,\ldots,c_m)$ in the second copy of
Hodge cohomology, with $c_i$ the Chern roots of the flag quotients.
Here we orient the circles using the holonomies of the quotient lines.
\end{lem}
\begin{proof}
First take full flags. By Corollary~\ref{cor:loops} and
\eqref{eq:cartan} we have an algebra isomorphism before matching
gradings. On the determinant chart its generators are $g_i-1,h_i-1$,
where $g_i,h_i$ are the two holonomies on the $i$th line.
Replace them by $\log g_i,\log h_i$. Indeed the augmentation ideal
of $\DC_m$ is nilpotent, and the substitutions $z\mapsto\log(1+z)$
and $z\mapsto\exp(z)-1$ in each coordinate are inverse automorphisms
of the completed polynomial ring preserving the ideal of positive
invariants. This follows from equivariance and preservation of the
origin, degree by degree. They therefore descend to the finite quotient.
The covering of degrees $(k_1,k_2)$ scales the new generators by
$k_1,k_2$ respectively. The joint eigenspaces in
Section~\ref{sec:cotgrade} give the asserted bigrading.

Here is the identification with the Atiyah class. On a single circle,
the degree-$k$ cover acts by $k^j$ on $\mH^j(\cB,\Omega^j_{\cB})$
and multiplies the logarithm of line holonomy by $k$. Taking $k=2$
shows that the logarithm is determined by its component in
$\mH^1(\cB,\Omega^1_{\cB})$. To compute it, trivialize the line on an
open cover and use the trivializations to compare its two pullbacks
on the first infinitesimal neighborhood of the diagonal. On an overlap
with transition function $u_{ij}$ the logarithm of their ratio satisfies
\[
 \log\!\left(\frac{u_{ij}(q')}{u_{ij}(q)}\right)\equiv
 \frac{u_{ij}(q')-u_{ij}(q)}{u_{ij}(q)}
 \pmod{\mathcal I^2},
\]
where $\mathcal I$ is the diagonal ideal. Under the degree-one HKR
identification $\mathcal I/\mathcal I^2\simeq\Omega^1_{\cB}$,
$f(q')-f(q)$ maps to $df$. Thus the comparisons give the
\v Cech cocycle $(d\log u_{ij})$, representing the Atiyah class
of the line, hence its first Chern class in our convention.
Restriction of double loops to the second circle pulls this cocycle
back by replacing $dq_i$ with $\theta_i=d_2q_i$. Reversing the
orientation negates each root and leaves even degrees unchanged.

For a partial flag the individual $c_i$ are formal Chern roots
within each Levi block. Only symmetric expressions within each
block are needed on $\cB_P$.
Finally pullback to full flags identifies the partial-flag algebra
with the $W_P$-invariants by Theorem~\ref{thm:transfer} and the
base change in Corollary~\ref{cor:loops}. The logarithmic substitution
commutes with this action. The splitting principle now gives the
claim for $P$.
\end{proof}

\subsection{The transposes of the polarizations}\label{sec:polarize}

Let $Z=L\cB_P$. Over $Z$, the second HKR presentation gives
$\OO_{LZ}=\Sym_{\OO_Z}(\mathbb L_Z[1])$ after pushforward along
evaluation. Here the derived version of affine HKR follows by
resolving an affine algebra by simplicial polynomial algebras.
Both tensoring with the circle and the free algebra on the shifted
cotangent complex commute with geometric realization (for the latter
use the universal property of derivations). The natural polynomial
HKR equivalence in characteristic zero therefore descends and
glues on the affine opens of $Z$. We call a derivation over $\OO_Z$ constant in the
second variables if it is the extension of a map
$\mathbb L_Z[1]\to\OO_Z$. In particular it lowers the second
symmetric degree by one. All these maps are understood in the
derived category of quasi-coherent modules.

\begin{lem}\label{lem:polarize}
Under the identification of Lemma~\ref{lem:logcartan}, the derivation
\[
 V_r=\sum_i x_i^r\partial_{y_i}\quad(1\le r<m)
\]
on $\DC_m^{W_P}$ is induced by a $G$-equivariant derivation over
$\OO_Z$ constant in the second variables.
\end{lem}
\begin{proof}
The displayed derivation preserves the coinvariant ideal since it is
$W$-equivariant and sends positive-degree invariants to positive-degree
invariants or zero. We construct its lift before taking global sections.

Mapping a circle into the presentation of $\cB_P$ in
Lemma~\ref{lem:bracket} gives
\[
 Z=[\mathbf P/\mathbf P]\times^{\mathrm R}_{[\mathbf G/\mathbf G]}
            \mathrm{pt},
\]
with conjugation quotients and the framed identity as base point.
For $H=\mathbf P,\mathbf G$ define on $[H/H]$ the family
\[
 a_\epsilon(g)=1+\epsilon p_r(g),\qquad
 p_r(g)=\left(\sum_{j=1}^{m-1}\frac{(-1)^{j+1}}j(g-1)^j\right)^r,
 \qquad \epsilon^2=0 .
\]
It is an automorphism of the identity functor over the dual numbers.
Equivalently, this is an equivariant map from $H$ to its stabilizer
group scheme over $H$, reducing to the identity section.
Indeed $p_r(g)$ lies in $\operatorname{Lie}H$, commutes with $g$ and
transforms by conjugation. The rules agree under the inclusion of
groups and $a_\epsilon(1)=1$. Write $\iota$ for the map of conjugation
quotients. Over a derived test scheme an object of the pullback is
a pair $(z,\gamma)$ with $\gamma:\iota(z)\simeq 1$. To lift
$a_\epsilon(z)$ we need a homotopy
\[
 \gamma\circ\iota(a_\epsilon(z))
   \simeq a_\epsilon(1)\circ\gamma=\gamma .
\]
This is the naturality square of the ambient transformation evaluated
on $\gamma$. In particular it is coherent under change of the test
scheme and of the path. The same polynomial on all three groups
$\mathbf B\subseteq\mathbf P\subseteq\mathbf G$ gives compatibility
with refinement and change of frame.

An automorphism of the identity on $Z$ gives a section of $LZ\to Z$.
Our section reduces to the constant loop modulo $\epsilon$. Restrict
its pullback to the linear generators $\mathbb L_Z[1]$ and take the
coefficient of $\epsilon$. Extend this map to the symmetric algebra
by summing over the factors in each symmetric power. This gives the
desired constant derivation. Only the linear part of the section is
used, so no compatibility of HKR with loop concatenation is needed.

More explicitly, let $s_\epsilon$ be this section and write
$s_\epsilon^*(d_2f)=\epsilon\,b_r(f)$ for $f\in\OO_Z$.
In the coordinates of Section~\ref{sec:cotgrade} the resulting
degree-zero derivation $\partial^{(r)}$ satisfies
\[
 \partial^{(r)}q_i=\partial^{(r)}\eta_i=0,\qquad
 \partial^{(r)}\theta_i=b_r(q_i),\qquad
 \partial^{(r)}\sigma_i=-b_r(\eta_i).
\]
The last sign follows from $\sigma_i=-d_2\eta_i$.
For example, if $q'_j=f_j(q)$, then
$\eta'_j=\sum_i(\partial_i f_j)\eta_i$. Applying $-b_r$ to this
identity gives both the linear and the Hessian terms in the
transformation of $\partial^{(r)}\sigma'_j$. These formulas
describe the map on the shifted cotangent complex, with coefficients
in $\OO_Z$ understood in a resolution. In particular they do not
require a strict local vector field on the ordinary flag variety.

For full flags let $g_i$ be the first holonomy on the $i$th line.
The second line holonomy on the section is $1+\epsilon p_r(g_i)$.
Its logarithm is $\epsilon p_r(g_i)$. Since $y_i$ has second degree
one, the derivation therefore sends it to $p_r(g_i)=x_i^r$.
Indeed $\prod_j(t-x_j)=t^m$ in $\DC_m[t]$, so $x_i^m=0$.
Thus $(g_i-1)^m=(\exp(x_i)-1)^m=0$ and truncating the logarithm
at $j=m-1$ leaves its value unchanged. The derivation kills $x_i$
since it is relative to the first loop. These values determine the action
on the invariant algebra
for full flags by Lemma~\ref{lem:logcartan}. Pullback from partial
flags is injective there by Theorem~\ref{thm:transfer} and
Corollary~\ref{cor:loops}, proving the claim.
\end{proof}

\begin{proof}[Construction of $F_P$ in Theorem~\ref{thm:main}(ii)]
Use the relative pairing \eqref{eq:bundlepair}, Serre duality, the
dual of Lemma~\ref{lem:logcartan} and apolarity to define $F_P$.
The grading calculation in Proposition~\ref{prop:bigraded} applies
to this particular choice. We show that each generator of
$\mathcal A_P$ acts through $F_P$ by exterior multiplication.

In the pairing \eqref{eq:bundlepair} we use total Koszul signs.
Over $\mathscr E$ (the pushforward of $\OO_Z$ to $\cB_P$) the generators $\eta,\zeta,p$ of the form
algebra $\mathscr F$ have internal degrees $-1,1,2$, respectively,
so a form of degree $j$ and weight $2b$ has internal degree $2b-j$.
Its contribution in total degree zero has sheaf degree $i=j-2b$.
To convert ordinary cup followed by wedge into the totalized product
multiply sheaf degree $i$ by $(-1)^{\binom i2}$. Indeed the cross
sign is $(-1)^{ji'}=(-1)^{ii'}$. We include this conversion in $F_P$.

Completing the tensor product by symmetric degree, we write
the relative coevaluation as
\[
 K=\exp\left(\sum_i\zeta_i\theta_i+p_i\sigma_i\right)
 \quad\text{in }\mathscr F\,\widehat\otimes_{\mathscr E}\mathscr C .
\]
For a constant derivation $V$ of total degree zero the identity
\[
 (1\otimes V)K=(\xi_V\otimes 1)K,\qquad
 \xi_V=(1\otimes V)\left(\sum_i\zeta_i\theta_i+p_i\sigma_i\right)
\]
follows by differentiating the exponential. The element $\xi_V$
belongs to the first factor because $V$ takes relative generators
to $\mathscr E$. This is an identity of maps of symmetric powers:
the sum over the factors cancels the factorial in the coevaluation.
It therefore applies also to a derived map
$\mathbb L_Z[1]\to\OO_Z$, and is intrinsic by the coordinate
independence in \eqref{eq:bundlepair}. In other words, the transpose
of $V$ is multiplication by the relative linear form $\xi_V$.
Multiplication by a first-circle class is self-transpose by balancing
over $\mathscr E$. More explicitly, write $\langle-,-\rangle_{\mathscr E}$ for the
relative pairing. For total-degree-zero classes the resulting identity is
\[
 \operatorname{Tr}_{Z}\langle \xi_V u,c\rangle_{\mathscr E}
   =\operatorname{Tr}_{Z}\langle u,Vc\rangle_{\mathscr E},
\]
where $\operatorname{Tr}_Z$ projects to the top exterior power in
$\eta$ and integrates over $\cB_P$ as in Lemma~\ref{lem:pairing}.
Restriction to $G$-invariants preserves perfectness by reductivity.

Under apolarity the transposes of $Q(\ux)$ for $Q$ invariant under
$W_P$ and of $V_r$ are $Q(\partial_{\ux})$ and $E_r$, respectively.
Lemma~\ref{lem:polarize} thus gives the assertion for all generators.
In particular, if $\xi_r$ denotes the class associated to the
lift of $V_r$, then $F_P(\xi_r\wedge z)=E_r F_P(z)$ for all
$z\in\zl_P^G$. Here $\xi_r$ is read in ordinary exterior coordinates
after undoing the sign conversion. Its bidegree is $(r,1)$ whenever
it is nonzero, by the degrees of $E_r$ and $F_P$.

The line of polynomial bidegree $(N_P,0)$ is spanned by $\Delta_P$ by
Proposition~\ref{prop:cyclic}. Normalize the trace so that
$F_P(1)=\Delta_P$. Transport the regular action of $(\zl_P^G,\wedge)$
along $F_P$. Its image contains $\mathcal A_P$ by the adjunctions
just proved, and evaluation at $\Delta_P$ is $F_P$ itself.
Lemma~\ref{lem:recognition} finishes the proof.
\end{proof}

\subsection{Composition of loops on the invariant fiber}

Put $Z=L\cB_P\simeq\Lo_P$. Write
$C_Z=\HH^0(\Perf(Z))$. We first realize $\mathcal A_P$ in the
action of $C_Z^G$ on invariant harmonics. Lemma~\ref{lem:recognition}
then identifies the product on $C_Z^G$.

Let $\operatorname{diag}:Z\to Z\times Z$ be the diagonal and put
$\mathscr U=\operatorname{diag}^*\operatorname{diag}_*\OO_Z$, using derived functors.
Thus $\mathscr U$ is the algebra of functions on $LZ$ over $Z$.
Put $M=\mH^0\RG(Z,\mathscr U)$.
For $u\in C_Z$ consider the action
\[
 R_u=\mH^0\RG(Z,\operatorname{diag}^*u):M\to M .
\]
To define $R_u$ we regard $u$ as an endomorphism of the identity
kernel. Indeed $Z$ has affine diagonal and a perfect generator by
Theorem~\ref{thm:loc}. The kernel equivalence
\cite[Thm.~1.2(2)]{BFN} for colimit-preserving endofunctors of
quasi-coherent complexes identifies the identity with $\operatorname{diag}_*\OO_Z$.
Passing from perfect objects to their ind-completion therefore gives
\[
 \HH^\bullet(\Perf(Z))=\operatorname{Ext}^\bullet_{Z\times Z}
      (\operatorname{diag}_*\OO_Z,\operatorname{diag}_*\OO_Z).
\]
In particular $R_1=1$ and $R_{uv}=R_uR_v$. This action needs no
choice of a pairing on $M$.

\begin{lem}\label{lem:rotation}
On $M^G=\DC_m^{W_P}$ in the coordinates of
Lemma~\ref{lem:logcartan}, the image of $C_Z^G$ contains
multiplication by every $Q(\ux)$ with $Q$ invariant under $W_P$,
and the operators $V_r=\sum_i x_i^r\partial_{y_i}$, $1\le r<m$.
\end{lem}
\begin{proof}
A degree-zero function on $Z$ acts by multiplication on the diagonal
kernel and hence by its pullback on $M$. This gives $Q(\ux)$ by the
first-circle version of Lemma~\ref{lem:logcartan}.

For $V_r$ we use translation by the section $a_\epsilon$ of
Lemma~\ref{lem:polarize}. We give the base-change argument to
specify which action on loops occurs. An automorphism $a$ of the
identity of $Z$ determines a homotopy $(1,a)$ of the diagonal,
acting on its second leg only. Use the resulting automorphism of
the object $(Z,\operatorname{diag})$ over $Z\times Z$ and pull back functions
to obtain an automorphism of $\operatorname{diag}_*\OO_Z$. Choose the orientation
of the homotopy to postcompose the second path with $a$.

In fact, for an affine test map $S\to Z$, base change along
$S\to Z\xrightarrow{\operatorname{diag}} Z\times Z$ computes functions on
$S\times_{Z\times Z}^{\mathrm R} Z$ because $\operatorname{diag}$ is affine.
Over an object $z$ from $S$ the pullback records $z'$ and two paths
$p,q:z\to z'$. Using $p$ to identify $z'$ with $z$ gives the loop
$p^{-1}q$. The homotopy on the right-hand diagonal acts by
\[
 (p,q)\longmapsto(p,a_{z'}q),\qquad
 p^{-1}q\longmapsto p^{-1}a_{z'}q=a_zp^{-1}q .
\]
Naturality supplies the last identification, functorially in $S$.
The induced operator on functions is thus pullback by translation.
Acting on both paths would cancel the translation.

For $a_\epsilon$ the kernel automorphism is the identity modulo
$\epsilon$, hence has the form $1+\epsilon u_r$ for $u_r\in C_Z^G$.
Here scalar extension by the finite free dual numbers commutes
with endomorphisms by extension--restriction adjunction. The
construction is equivariant and compatible with refining flags.
On full flags translation fixes $g_i$ and sends the second line
holonomy $h_i$ to $h_i(1+\epsilon p_r(g_i))$. In logarithmic coordinates
this fixes $x_i$ and sends $y_i$ to $y_i+\epsilon x_i^r$.
Taking the coefficient of $\epsilon$ gives $V_r$ on the generators,
hence on all invariant functions for full flags. Pullback from
partial flags is injective on these functions. This explains why
the operation in Lemma~\ref{lem:polarize} and the present one agree
on $M^G$ even though we have used only the linear part of the section
there and actual loop composition here.
\end{proof}

\begin{prop}\label{prop:qcyclic}
There is a unital algebra isomorphism
$C_Z^G\cong(\DHarm_m^{W_P},\circ_P)$.
\end{prop}
\begin{proof}
Transpose the action on $M^G$ under apolarity. Since $C_Z^G$ is
commutative this is a unital action on $\DHarm_m^{W_P}$.
Lemma~\ref{lem:rotation} puts $Q(\partial_{\ux})$ and $E_r$ in its
image. The dimensions agree by Lemma~\ref{lem:pairing}, the chain
identification in Proposition~\ref{prop:trace} and reductivity.
Apply Lemma~\ref{lem:recognition}.
\end{proof}

\section{The quantum center and the Todd correction}\label{sec:qproduct}
We first adjust the torus-equivariant algebra isomorphism of
Theorem~\ref{thm:loc} to intertwine the two $G$-actions on
$C_Z=\HH^0(\Perf(Z))$, where $Z=L\cB_P$. This gives an operator
presentation of the invariant center. We then compute the Todd
correction on the smooth cotangent bundle and use it to obtain
the comparison with $\star_P$ in Theorem~\ref{thm:main}(i).

\subsection{The degree-zero part of the outer derivations}

We will compare two actions on the same algebra. We first bound
the size of a semisimple Lie algebra acting through Hochschild
degree one. The grading in the next lemma is induced by dilation
of the \emph{first} loop, the automorphism of $Z$ scaling its
odd generators. It is independent of any choice of grading on the
quantum block.

\begin{lem}\label{lem:outerbound}
The Lie algebra $\HH^1(\Perf(Z))$ has a finite nonnegative grading.
If $\dim {\cB_P}>0$, its degree-zero part admits a $G$-module isomorphism
\[
             \HH^1(\Perf(Z))_0\cong\C\oplus\s_m
\]
and hence has dimension $m^2$. If ${\cB_P}$ is a point, $\HH^1(\Perf(Z))=0$.
\end{lem}
\begin{proof}
By diagonal adjunction the cochain complex is
$\RHom_Z(\mathscr U,\OO_Z)$.
The relative duality in \eqref{eq:bundlepair} identifies the
$\mathscr E$-dual of the second symmetric degree $b$ with the forms
$\mathscr F^j_{2b}$ in internal degree $2b-j$. More explicitly, the
first-loop weights of $\eta,\theta,\sigma$ are $1,0,1$, so the dual
generators $\zeta,p$ have weights $0,-1$ by the coevaluation.
A monomial in $\eta,\zeta,p$ with multiplicities $u,v,w$ has
$j=u+v$, $b=v+w$ and first weight $u-w=j-b$. Hence the part of
$\HH^1$ of weight $a$ is
\[
 \bigoplus_{j-b=a}\mH^{1+j-2b}({\cB_P},\mathscr F^j_{2b}).
\]
Here we dualize over $\mathscr E$ before global sections.
Each symmetric degree is finite locally free as a graded
$\mathscr E$-module and the internal differential is zero.
Derived global sections preserve the product obtained on dualizing
the sum, and
$j\le 2N_P$ and $1+j-2b\ge0$ leave only finitely many terms here.
Dilation is induced by automorphisms of $Z$, so the Gerstenhaber
bracket adds weights.

For $b=0$ we have $a=j\ge0$, and for $b>0$ we have $a\ge b-1$.
Weight zero therefore consists of $\mH^1({\cB_P},\OO_{\cB_P})=0$ and
$\mH^0({\cB_P},\mathscr F^1_2)$. The relative cotangent sequence of
$T^*{\cB_P}$ in weight two gives
\[
 0\longrightarrow \Omega_{\cB_P}^1\otimes T_{\cB_P}
 \longrightarrow\mathscr F^1_2\longrightarrow T_{\cB_P}\longrightarrow0.
\]
For a point the assertion is immediate. Suppose $\dim {\cB_P}>0$.
The sequence splits $G$-equivariantly on global sections. Indeed, to a
vector field $v$ on ${\cB_P}$ associate the fiber-linear function
$\ell_v(x,p)=p(v_x)$ on $T^*{\cB_P}$. Its differential $d\ell_v$ has weight
two and maps to $v$, since its value on a vertical tangent vector
$\dot p$ is $\dot p(v_x)$. This construction is natural under the
action of $G$. Thus
\[
 \HH^1(\Perf(Z))_0\cong
 \mH^0({\cB_P},\End T_{\cB_P})\oplus\mH^0({\cB_P},T_{\cB_P})
\]
as $G$-modules. We show that these summands are the scalar
endomorphisms and the infinitesimal action of $\s_m$, respectively.

Project to each Grassmannian occurring in the flag. Its tangent
bundle has global sections $\s_m$ by Borel--Weil--Bott applied to
$\Hom(S,Q)$ for the universal subbundle and quotient. The projections
have connected flag fibers and the incidence embedding is closed,
so a vector field is a tuple of traceless matrices $A_d$. For
$U_d\subset U_e$ the tangent condition gives
$(A_d-A_e)U_d\subset U_e$. Intersecting over all $U_e$ containing
$U_d$ shows that $A_d-A_e$ preserves every $d$-plane and is scalar,
hence zero. The simultaneous action gives all remaining tuples.

An endomorphism of $T_{\cB_P}$ induces a linear map $\Psi$ on $\s_m$ preserving
the kernel of evaluation at every flag. The intersection of the
stabilizers of the coordinate flags of the prescribed type is the
diagonal Cartan, in any basis. Thus $[\Psi(H),H]=0$ for regular
semisimple $H$ and hence for all $H$. Polarization gives
$[\Psi(H),H^\prime]=[H,\Psi(H^\prime)]$. Taking $H$ diagonal and $H^\prime$ a matrix unit
$e_{ij}$ shows that $\Psi(e_{ij})=c_{ij}e_{ij}+K_{ij}$ with $K_{ij}$
diagonal and $\alpha_{ij}\circ \Psi=c_{ij}\alpha_{ij}$ on the Cartan,
where $\alpha_{ij}(H)=H_{ii}-H_{jj}$. For three distinct indices use
$\alpha_{ik}=\alpha_{ij}+\alpha_{jk}$ and independence of the two
summands to obtain $c_{ik}=c_{ij}=c_{jk}$. Opposite roots have
the same scalar, which also handles $m=2$. Subtract this common
multiple of the identity.
Now $\Psi$ takes values in the Cartan, and polarization on distinct
matrix units forces $\alpha_{kl}(K_{ij})=0$ for $(k,l)\ne(i,j)$.
The missing equation follows from $[\Psi(e_{ij}),e_{ij}]=0$. Thus
$\Psi=0$ after subtraction. Global generation of $T_{\cB_P}$ proves the
assertion about endomorphisms and completes the proof.
\end{proof}

\subsection{Conjugating the two actions on the center}

\begin{prop}\label{prop:qconj}
There exists a $G$-equivariant algebra isomorphism
$\zl_{[\lambda]}\xrightarrow{\cong} C_Z$.
It can be obtained from the $T_0$-equivariant center isomorphism of
Theorem~\ref{thm:loc} by postcomposition with a $T_0$-equivariant
algebra automorphism of $C_Z$.
\end{prop}
\begin{proof}
\emph{The common Lie algebra of derivations.}
Realize $C_Z$ as the center of the ordinary algebra $B_P$ using
the linearized generator. Let $\mathfrak d$ be the image of
$\HH^1(B_P)$ in $\operatorname{Der}(C_Z)$ by the Gerstenhaber
bracket. For an ordinary algebra this is precisely the image of
derivations acting on the center, since inner derivations vanish
there. Conjugating endofunctors by the dg Morita equivalence gives a
monoidal equivalence of endofunctor categories. It identifies the
$E_2$-algebras of endomorphisms of their units, hence the
Gerstenhaber brackets on cohomology. In particular $\mathfrak d$ is a Lie
quotient of the algebra in Lemma~\ref{lem:outerbound}. In $\HH^1(\Perf(Z))$ the
strictly positive weights form a nilpotent ideal: an iterated bracket
of $k$ positive-weight elements has weight at least $k$. Its
image lies in the solvable radical of $\mathfrak d$, so
\[
 \dim(\mathfrak d/\operatorname{rad}\mathfrak d)\le m^2
\]
where $\operatorname{rad}$ denotes the solvable radical.
Only the dimension of the weight-zero space from
Lemma~\ref{lem:outerbound} enters this bound. Its decomposition is
an isomorphism of $G$-modules and requires no identification of the
bracket on the summands.

Transport the quantum action by the $T_0$-equivariant isomorphism
of Theorem~\ref{thm:loc}. Write $\rho_{\rm q},\rho_{\rm geom}:\g\to
\operatorname{Der}(C_Z)$ for the resulting quantum and geometric
infinitesimal actions. Thus $\rho_{\rm q}|_{\h}=\rho_{\rm geom}|_{\h}$. The
linearization of the generator gives $\rho_{\rm geom}(\g)\subseteq\mathfrak d$.

\smallskip\noindent\emph{Lifting the quantum generators.}
To show $\rho_{\rm q}(\g)\subseteq\mathfrak d$, it suffices to lift the
individual Chevalley generators to derivations of the block algebra.
Here $\mathsf{E}_i,\mathsf{F}_i$ denote quantum Chevalley generators.
For $\Xi =\mathsf{E}_i^{(\ell)}$ or $\mathsf{F}_i^{(\ell)}$ the commutator $[\Xi ,-]$
preserves the small quantum group. Indeed in the divided-power
coproduct the two extreme terms reduce to $\Xi \otimes1+1\otimes \Xi $
since $K_i^\ell=1$, and in every other term both factors belong to
the small quantum group. In the identity
$\Xi u=\sum(\operatorname{ad}\Xi _{(1)})(u)\Xi _{(2)}$ the adjoint action
preserves the small quantum group by normality. Subtracting $u\Xi $
therefore gives the assertion. On the center these commutators give the action of the
Chevalley generators recalled in Section~\ref{sec:intro}.
Derivations kill central idempotents
and restrict to the block. Each therefore defines a class in
$\HH^1(\ul_{[\lambda]})$ whose bracket on the center is the given
infinitesimal action. The dg equivalence \eqref{eq:localization}
preserves this bracket and induces the very map used to transport
the action. Hence $\rho_{\rm q}(\g)\subseteq\mathfrak d$.

\smallskip\noindent\emph{Conjugacy with the torus fixed.}
If one action vanishes then so does the other, since their restrictions
to $\h$ agree and $\g$ is simple. Otherwise both maps are injective.
Write $\varpi:\mathfrak d\to\mathfrak d/\operatorname{rad}\mathfrak d$
for the quotient. Both images meet the solvable radical trivially.
The semisimple quotient has dimension at most $\dim\g+1$, so each
projected copy of $\g$ fills it. Indeed a codimension-one inclusion
would split as a $\g$-module with a trivial one-dimensional complement.
This complement would be central, contradicting semisimplicity.

Apply Levi--Malcev conjugacy in the finite-dimensional Lie algebra
$\mathfrak d\subseteq\operatorname{Der}_{\C}(C_Z)$. Its two Levi
subalgebras are conjugate by a product of $\exp(\operatorname{ad}\partial)$
with $\partial$ in its nilradical. On $C_Z$ take the corresponding product
$U$ of $\exp(\partial)$. Indeed the iterated Leibniz rule gives
$\exp(\partial)(xy)=\exp(\partial)(x)\exp(\partial)(y)$, and $\exp(-\partial)$ is the inverse.
These series converge in finite dimension. Conjugation by $\exp(\partial)$
acts on derivations by $\exp(\operatorname{ad}\partial)$, so
$\operatorname{Ad}_U\rho_{\rm q}(\g)=\rho_{\rm geom}(\g)$.
Since $[\partial,\mathfrak d]\subseteq\operatorname{rad}\mathfrak d$,
this conjugation induces the identity on the semisimple quotient.
We check the torus grading for the product $U$. For $h\in\h$ we have
\[
 \varpi(\operatorname{Ad}_U\rho_{\rm q}(h))
       =\varpi(\rho_{\rm q}(h))=\varpi(\rho_{\rm geom}(h)).
\]
Both arguments of $\varpi$ lie in $\rho_{\rm geom}(\g)$, where it is injective.
Thus $\operatorname{Ad}_U\rho_{\rm geom}(h)=\rho_{\rm geom}(h)$.
As $T_0$ is connected, $U$ preserves every $T_0$-weight space.

Finally $\sigma=(\rho_{\rm geom})^{-1}\operatorname{Ad}_U\rho_{\rm q}$ is an automorphism
of $\s_m$ fixing $\h$ pointwise. It scales each simple root vector
$e_i$ by $c_i\in\C^\times$ and $f_i$ by $c_i^{-1}$ by the bracket
relation. Choose $t\in T_0$ with $\alpha_i(t)=c_i$ by prescribing
successive diagonal ratios and rescaling to determinant one. Then
$\sigma=\operatorname{Ad}_t$. Composing $U$ with the geometric action
of $t^{-1}$ matches the two infinitesimal actions pointwise, hence
the two group actions by connectedness of $G$.

We now fix the convention for the conjugations in Theorem~\ref{thm:main}. In the product defining $U$
we replace each factor by its unipotent part. Indeed, the Jordan
factors of an algebra automorphism are algebra automorphisms, since
$\operatorname{Aut}(C_Z)$ is a closed subgroup of $\mathrm{GL}(C_Z)$.
The action of $\exp(\operatorname{ad}\partial)$ on $\mathfrak d$
is unipotent because $\partial$ lies in the nilradical. By functoriality of
Jordan decomposition in the normalizer of $\mathfrak d$, the
semisimple part of $\exp(\partial)$ therefore centralizes $\mathfrak d$.
By Lie's theorem the nilradical acts triangularly in a common basis
of $C_Z$. The chosen unipotent factors are all upper unitriangular
in that basis. For any two such choices $U_1,U_2$, the product
$U_2U_1^{-1}$ is therefore unipotent and normalizes
$\rho_{\rm geom}(\g)$. It restricts to a unipotent automorphism of
$C_Z^G$. The final torus adjustment acts trivially there.
Thus, for fixed localization, varying the unipotent conjugation
changes the comparison on invariants by a unipotent algebra
automorphism of $C_Z^G$.
\end{proof}

Restrict the isomorphism of Proposition~\ref{prop:qconj} to
$G$-invariants and compose with the isomorphism of
Proposition~\ref{prop:qcyclic} to obtain
\[
 Q_P\colon(\zl_{[\lambda]}^G,\cdot)
 \xrightarrow{\sim}(\DHarm_m^{W_P},\circ_P).
\]

The adjustment of the $G$-action takes place on centers. This argument does not construct
a $G$-equivariant Morita functor. When the two actions on the center
are trivial, the original algebra isomorphism already suffices.

\subsection{The parabolic Todd correction}

What changes in passing from the full flag variety to a partial flag
variety is already visible in the square of the Poisson bivector.
We compute it on the smooth cotangent bundle $\Ntilde_P=T^*\cB_P$.
Hemelsoet points out the role of the parabolic Todd class immediately
after \cite[Cor.~1.6]{Hem} and studies the subalgebra generated by
vertical classes and the Poisson bivector in \cite[\S3.2]{Hem}.

Write $I$ for the additive Hochschild--Kostant--Rosenberg map in the
direction
\[
 I:\HH^k(\Ntilde_P)\xrightarrow{\cong}
     \bigoplus_{i+j=k} \mH^i(\Ntilde_P,\textstyle\bigwedge^j T_{\Ntilde_P}).
\]
Use the antisymmetrization and cup signs of
\cite[\S4.2.2, (4.1)]{CVdB} together. On the diagonal summands
$j\equiv i\bmod 2$ we write the polyvector side in ordinary
cup--wedge coordinates, using the conversion $(-1)^{\binom i2}$
of Section~\ref{sec:polarize} when passing to total complexes.
Write $I_{\rm HKR}=I^{-1}$ in these coordinates. In the direction from polyvectors to
Hochschild cohomology the multiplicative map of
\cite[Cor.~1.5, (1.3)]{CVdB} is
\[
 I_{\rm HKR}\circ\iota_{\operatorname{Td}(T_{\Ntilde_P})^{1/2}} .
\]
Its inverse, in our direction, is $\mathscr T_P\circ I$, where
\begin{equation}\label{eq:toddoperator}
 \mathscr T_P=\iota_{\pi^*\Theta_P},\qquad
 \pi^*\Theta_P=\operatorname{Td}(T_{\Ntilde_P})^{-1/2},\qquad
 \Theta_P=\bigl(\operatorname{Td}(T_{\cB_P})
                    \operatorname{Td}(\Omega_{\cB_P})\bigr)^{-1/2}.
\end{equation}
We take the square root with constant term one in ordinary Hodge
cohomology. For clarity, the degree-$e$ component of an ordinary
Hodge class acquires the factor $(-1)^{\binom e2}$ under totalization.
For even $e$ this is exactly the ratio of the conversion factors in
sheaf degrees $i+e$ and $i$. Thus contraction by the even Todd
components retains its ordinary formula in our coordinates. We use left contraction, so
$\iota_{\alpha\wedge\beta}=\iota_\alpha\iota_\beta$
as in \cite[\S4.2.4]{CVdB}. Both $I$ and $\mathscr T_P$ respect fiber weights
by \cite[Thm.~1.2 and Prop.~1.4]{Hem}.
Under $I$ the subalgebra $\bigoplus_{k\ge0}\HH^k(\Ntilde_P)_{-k}$
maps onto $\zl_P$. In these additive coordinates the Hochschild cup
product on $\zl_P$ is
\begin{equation}\label{eq:toddstar}
 u\star_P w=\mathscr T_P^{-1}(\mathscr T_P\,u\wedge \mathscr T_P\,w),
\end{equation}
where $\wedge$ denotes cup product with exterior multiplication.

\begin{prop}\label{prop:todd}
Let $p:\cB\to \cB_P$ be the projection and $\Phi_L^+$ the positive roots
of the standard Levi of $P$. Regard roots as first Chern classes on
$\cB$. For $f(z)=2\sinh(z/2)/z$ we have
\begin{equation}\label{eq:toddroots}
 p^*\Theta_P
   =\prod_{\alpha\in\Phi^+\setminus\Phi_L^+}f(\alpha)
   =\prod_{\alpha\in\Phi_L^+} f(\alpha)^{-1}.
\end{equation}
Write $\Theta_{P,d}\in \mH^d(\cB_P,\Omega_{\cB_P}^d)$ for its component on $\cB_P$.
Only even $d$ occur, and
\[
 \Theta_{P,2}=\tfrac1{12}\operatorname{ch}_2(T_{\cB_P}).
\]
In type A this component is nonzero for every $B\subsetneq P\subsetneq G$.
For $P=B$ and $P=G$ one has $\Theta_P=1$.
\end{prop}

\begin{proof}
The tangent sequence of the vector bundle $\pi$ is
\[
 0\longrightarrow\pi^*\Omega_{\cB_P}\longrightarrow T_{\Ntilde_P}
    \longrightarrow\pi^*T_{\cB_P}\longrightarrow0.
\]
This gives the Todd class identity in \eqref{eq:toddoperator}, cf.\ the proof of \cite[Lemma~3.3]{Hem}.
A Chern root $z$ of $T_{\cB_P}$ pairs with $-z$ in the sequence, contributing
\[
 \left(\frac{z}{1-e^{-z}}\,\frac{-z}{1-e^z}\right)^{-1/2}
       = f(z)=1+\frac{z^2}{24}+O(z^4).
\]
The filtration of $p^*T_{\cB_P}$ by root lines gives the first product
in \eqref{eq:toddroots}, since $f$ is even. The product over all
positive roots is $W$-invariant. By Borel's presentation
$\mH^\bullet(\cB,\C)\cong \Sym(\h^*)/(\Sym(\h^*)^W_+)$, every
positive-degree term of that product vanishes. This proves the
second equality. Pullback by $p$ is injective, and the expansion of
$f$ gives the asserted Chern character.

For the nonvanishing, put $c_i=c_1(G\times^B\C_{\varepsilon_i})$
on $\cB$, indexing the quotient lines by the diagonal characters.
The common sign convention for the $c_i$ in \cite[\S2]{HLQ} does not
affect their squared differences. For Levi blocks $I_1,\ldots,I_r$,
\begin{equation}\label{eq:toddquadratic}
 p^*\Theta_{P,2}
   =-\frac1{24}\sum_{a=1}^r
       \sum_{\substack{i<j\\ i,j\in I_a}}(c_i-c_j)^2.
\end{equation}
For an intermediate parabolic the quadratic form on the right is
nonzero on $\sum_i c_i=0$, since some block has size at least two.
Its radical contains the traceless block-constant vectors, a space
of dimension $r-1>0$. The only quadratic relation on this hyperplane
is a multiple of the nondegenerate form $\sum_i c_i^2$. Thus
\eqref{eq:toddquadratic} survives in the coinvariant ring.
\end{proof}

Contraction with $\pi^*\Theta_{P,2d}$ takes $(i,j)$ to
$(i+2d,j-2d)$ and preserves the fiber weight. In our indexing it maps
$\zl_P^{a,b}$ to $\zl_P^{a,b-2d}$. Thus $\mathscr T_P$ is
$G$-equivariant and triangular in the second degree, with identity
on the associated graded. This explains why the correction is invisible
in the character calculation.

\subsection{The differential operator on harmonics}

\begin{prop}
For every homogeneous $W_P$-invariant polynomial $Q$ in $m$ variables of even degree
$e$, the same choice of $F_P$ satisfies
\[
 F_P\,\iota_{\pi^*Q(c)}=Q(\partial_{\uy})F_P.
\]
In particular it intertwines $\mathscr T_P$ and $\mathscr D_P$.
\end{prop}
\begin{proof}
Use the sign convention of \eqref{eq:toddoperator} on both sides
of the pairing in Section~\ref{sec:polarize}. Since $e$ is even,
the two conversion factors cancel.

Under symplectic identification, contraction by a base one-form
$dq_i$ becomes, up to a common sign, left differentiation with
respect to $\zeta_i=d_1p_i$. The sign drops out for even $e$.
For the coevaluation $K$ used to construct $F_P$ in
Theorem~\ref{thm:main}(ii), left differentiation gives $\partial_{\zeta_i}K=\theta_i K$ and
\[
 \partial_{\zeta_{i_1}}\cdots\partial_{\zeta_{i_e}}K
      =\theta_{i_1}\cdots\theta_{i_e}K .
\]
Indeed moving the next odd derivative past the existing factors
and restoring their order give the same sign twice. For even $e$
the multiplier passes to the second tensor factor without a sign.
Thus applying contraction to the first factor of the coevaluation
is the same as multiplying the second by the corresponding second-circle
form. These forms transform as base differentials, so the identity
glues. Multiplication into the top exterior power in $\eta$ is
unaffected. Taking cup products with a degree-$e$ cocycle and the
Serre trace therefore identifies the transpose of contraction with
multiplication by $Q(c)$ in the second circle. In particular the
dual degree changes from $(r,s)$ to $(r,s+e)$.

By Lemma~\ref{lem:logcartan} this is multiplication by $Q(\uy)$.
Its transpose under apolarity is $Q(\partial_{\uy})$, also on
invariants since the pairing is perfect there by averaging.
Applying this to each homogeneous part of \eqref{eq:toddroots}
proves the intertwining identity of Theorem~\ref{thm:main}(iii).
Constant-coefficient derivatives commute with the harmonic equations,
and the Levi product is $W_P$-invariant. The series terminate on
each polynomial and the inverse uses the reciprocal series.

For $f,g\in\DHarm_m^{W_P}$ write
$f\star_P g=F_P(F_P^{-1}f\star_P F_P^{-1}g)$. Applying $F_P$ to
\eqref{eq:toddstar} and using Theorem~\ref{thm:main}(ii) gives
\[
 f\star_P g=\mathscr D_P^{-1}
       \bigl((\mathscr D_P f)\circ_P(\mathscr D_P g)\bigr).
\]
This proves Theorem~\ref{thm:main}(iii).
\end{proof}

\begin{proof}[Proof of Theorem~\ref{thm:main}(i)]
By part~{\rm(ii)}, $F_P^{-1}Q_P$ identifies multiplication on the
invariant block center with $\wedge$. By \eqref{eq:toddstar},
$\mathscr T_P^{-1}$ carries $\wedge$ to $\star_P$. Hence
\[
 \Phi_P=\mathscr T_P^{-1}F_P^{-1}Q_P
 \colon(\zl_{[\lambda]}^G,\cdot)\xrightarrow{\sim}(\zl_P^G,\star_P).
\]
In particular $F_P\Phi_P=\mathscr D_P^{-1}Q_P$. For fixed localization
the unipotent ambiguity in Proposition~\ref{prop:qconj} is transported
by conjugation to a unipotent algebra automorphism of
$(\zl_P^G,\star_P)$.
\end{proof}

For a regular block $P=B$ the Levi has no positive roots. Equivalently,
the entire positive-degree part of the product over all positive roots in
\eqref{eq:toddroots} is killed by the coinvariant relations.
Thus $\mathscr T_B=\mathscr D_B=1$ on the respective spaces.

\paragraph{An operator presentation of the corrected product.}
Since $\Delta_P$ is independent of $\uy$, it is fixed by
$\mathscr D_P$ and its inverse. For
$\widetilde{\mathcal A}_P=\mathscr D_P^{-1}\mathcal A_P\mathscr D_P$
we therefore have
\[
 (\widetilde\psi\Delta_P)\star_P(\widetilde\phi\Delta_P)
   =(\widetilde\psi\widetilde\phi)\Delta_P,\qquad
 \widetilde\psi,\widetilde\phi\in\widetilde{\mathcal A}_P .
\]
For example, put $d_P(z)=\prod_{\alpha\in\Phi_L^+}
(\alpha(z)/2)/\sinh(\alpha(z)/2)$. Conjugation fixes the operators
in $\C[\partial_{\ux}]^{W_P}$ and replaces $E_r$ by
\[
 \mathscr D_P^{-1}E_r\mathscr D_P
  = E_r-\sum_i(\partial_{z_i}\log d_P)(\partial_{\uy})\,
                            \partial_{x_i}^{\,r}.
\]
Indeed $[d_P(\partial_{\uy}),y_i]=(\partial_{z_i}d_P)(\partial_{\uy})$.
All series act finitely on each polynomial.

\subsection{The Poisson bivector}
In cotangent coordinates write
$\tau=\sum_i\partial_{q_i}\wedge\partial_{p_i}\in\zl_P^{1,1}$
and $\tau^\sharp(\alpha)=\iota_\alpha\tau$. For
$\gamma\in \mH^d(\cB_P,\Omega_{\cB_P}^d)$ put
\[
 v(\gamma)=(\textstyle\bigwedge^d\tau^\sharp)(\pi^*\gamma)
            \in\zl_P^{d,0}.
\]
These are vertical polyvectors. Restriction to the zero section
followed by projection onto $\bigwedge^d\Omega_{\cB_P}^1$ in the splitting
$T_{\Ntilde_P}|_{\cB_P}\cong T_{\cB_P}\oplus\Omega_{\cB_P}^1$ recovers $\gamma$.

\begin{prop}\label{prop:toddpoisson}
The operator $\mathscr T_P$ fixes all $v(\gamma)$ and fixes $\tau$.
For ordinary exterior powers one has
\begin{equation}\label{eq:toddpowers}
 \mathscr T_P(\tau^{\wedge s})=
   \sum_{0\le 2d\le s}\frac{s!}{(s-2d)!}\,
     v(\Theta_{P,2d})\wedge\tau^{\wedge(s-2d)}.
\end{equation}
In particular
\begin{equation}\label{eq:toddsquare}
 \tau\star_P\tau
    =\tau\wedge\tau-\tfrac16\,v\bigl(\operatorname{ch}_2(T_{\cB_P})\bigr).
\end{equation}
The two squares differ for every intermediate parabolic in type A.
Consequently $F_P$ itself fails to preserve products from
$(\zl_P^G,\star_P)$ to $(\DHarm_m^{W_P},\circ_P)$ in these cases.
\end{prop}

\begin{proof}
A one-form $\alpha$ pulled back from $\cB_P$ annihilates vertical vectors
and satisfies
$\iota_\alpha(\tau^{\wedge s})
=s\,\tau^\sharp(\alpha)\wedge\tau^{\wedge(s-1)}$.
Each subsequent contraction must hit a fresh copy of $\tau$.
With our order of contraction, the resulting vertical vectors occur
in the order of the one-forms. This proves \eqref{eq:toddpowers}
by linearity. In particular, a two-form can contract the two different
copies in $\tau\wedge\tau$ although it kills $\tau$.
For $\mathscr T_P^{-1}$ the same calculation uses $\Theta_P^{-1}$, whose
degree-two component is $-\Theta_{P,2}$. Now apply
\eqref{eq:toddstar} and Proposition~\ref{prop:todd}.
\end{proof}

For the subalgebra considered in \cite[Cor.~2.13]{LQ} and \cite[Prop.~3.5]{Hem},
even contractions commute with multiplication by vertical
classes, so $\mathscr T_P$ and its inverse preserve the span of
$v(\gamma)\wedge\tau^{\wedge s}$. See \cite[\S4]{LQerr}
for the presentation of this subalgebra and Example~\ref{ex:toddprojective}
for the projective-space calculation.

\paragraph{Comparison with the derived fiber.}
The cotangent triangle for $e:\Lo_P\simeq L\cB_P\to\cB_P$
gives $[\mathbb T_{\Lo_P}]=[e^*T_{\cB_P}]+[e^*T_{\cB_P}[-1]]=0$
in ordinary $K$-theory. Its virtual Todd class is one. The factor
in \eqref{eq:toddoperator} belongs to the smooth bundle $\Ntilde_P$.

\section{Normality and triviality of the action on the full center}\label{sec:whole}
The $G$-module isomorphism in Theorem~\ref{thm:whole} identifies the dual
center with $\DF_m^{W_\lambda}$. We now determine which part of
this space measures the failure of normality. This gives the
criterion in Theorem~\ref{thm:whole} and reduces the large-Levi
case to a single family of partial flags.

\subsection{The normalization defect}
Let $\mathscr Q_m=A/A_{\re}$, viewed as a graded $R$-module with commuting
$G$- and $W$-actions. Its fiber at the zero pair detects all the
irreducible $W$-representations occurring in $\mathscr Q_m$.

\begin{prop}\label{prop:defect}
There is a natural isomorphism of bigraded $G\times W$-modules
\[
 \mathscr Q_m\otimes_R\C\cong\DF_m/\DF_m^G.
\]
An irreducible $W$-module occurs in $\mathscr Q_m$ if and only if it occurs in
$\DF_m/\DF_m^G$, with possibly different multiplicities.
In particular, for any subgroup $H\subseteq W$,
\[
 (\mathscr Q_m)^H=0\quad\Longleftrightarrow\quad(\DF_m/\DF_m^G)^H=0.
\]
\end{prop}
\begin{proof}
The image of $A_{\re}=\C[\Xiso_m]\subset A$ in $\DF_m$ equals $\DF_m^G$,
because $A_{\re}$ is generated by the matrix and Cartan coordinates and
\eqref{eq:cartan} is onto. Right exactness of tensor product gives
the first assertion. Both $A_{\re}$ and $A$ are finite graded
$R$-modules by finiteness of the Weyl quotient and of normalization.
For each partition $\nu$ of $m$ let $e_\nu\in\C[W]$ be the central
idempotent for the Specht module $S^\nu$. Since $W$ fixes $R$
pointwise, $e_\nu \mathscr Q_m$ is a graded $R$-summand and
\[
 (e_\nu \mathscr Q_m)\otimes_R\C\cong e_\nu(\mathscr Q_m\otimes_R\C).
\]
Graded Nakayama for the total degree shows that this fiber vanishes
exactly when $e_\nu \mathscr Q_m=0$. The same argument with the averaging
idempotent of $H$ proves the last assertion.
\end{proof}

\begin{proof}[Completion of the proof of Theorem~\ref{thm:whole}]
By the $G$-module isomorphism, $G$ acts trivially on the block
center precisely when all of $\DF_m^{W_\lambda}$ is $G$-fixed.
Proposition~\ref{prop:defect} and averaging give
\begin{equation}\label{eq:obstruction}
 \DF_m^{W_\lambda}/\bigl(\DF_m^G\bigr)^{W_\lambda}
         \cong (A^{W_\lambda}/A_{\re}^{W_\lambda})\otimes_R\C .
\end{equation}
By the same proposition, this space vanishes precisely when
$A_{\re}^{W_\lambda}=A^{W_\lambda}$.
The ring $A^{W_\lambda}$ is integrally closed, finite over $A_{\re}^{W_\lambda}$, and has the
same fraction field, since invariant fractions can be written over
invariant denominators by multiplying over $W_\lambda$. Thus it is the
normalization of $A_{\re}^{W_\lambda}$. The dimension assertion follows from
Theorem~\ref{thm:main}.
\end{proof}

\begin{cor}\label{cor:mono}
If the action is trivial for a stabilizer $W_\lambda$, it is trivial for any
stabilizer containing a conjugate of $W_\lambda$. At fixed $m$ it is trivial
for every singular block if and only if
$\DF_m/\DF_m^G$ is a sum of copies of the sign representation of $W$,
possibly zero.
\end{cor}
\begin{proof}
The obstruction space in \eqref{eq:obstruction} is
$(\DF_m/\DF_m^G)^{W_\lambda}$. Every nonidentity Young subgroup contains a
transposition, and the subgroup generated by a single transposition
occurs as a stabilizer.
If its fixed space vanishes, the transposition acts as $-1$. The same
then holds for all transpositions, which generate $W$.
\end{proof}

\begin{prop}\label{prop:lower}
Let $W_\lambda$ be a Young subgroup with $r$ parts.
If $\Xiso_m/W_\lambda$ is normal, then
$\Xiso_r$ is normal, with $\Xiso_1\cong \mathrm{pt}$. In particular the assertions that all singular
centers are $G$-trivial in all sizes and that all principal centers are
$G$-trivial in all sizes are equivalent.
\end{prop}
\begin{proof}
By \eqref{eq:assumption-on-ell}, $\ell>m$, so every Young subgroup
occurs as $W_\lambda$ by choosing distinct residues for the different parts of $\overline{\lambda+\rho}$. Splitting off the traces gives
$\mathbf X_m\cong\Xiso_m\times\mathbb{A}^2$ with trivial $W_\lambda$-action
on the second factor, so $\mathbf X_m/W_\lambda$ is normal.
The cases $r=1,m$ are immediate.

Choose one label from each part and call the resulting set $I$.
Let $U_I$ be the open locus in $\mathbf X_m$ where each $x_j$ for
$j\notin I$ differs from every other first eigenvalue. Equalities
within $I$ are allowed. An element of $W_\lambda$ fixing a point of
$U_I$ fixes every label outside $I$, hence also the one remaining
label in each part. Thus $U_I$ lies in the free locus. The entire
free locus is $W_\lambda$-stable and is a finite \'etale torsor over
its open image in the normal quotient. It is therefore normal, as
is its open subset $U_I$.

The open $U_I$ is isomorphic to the corresponding open subset of
\[
 \mathbf G\times^{\GL_r\times(\bG)^{m-r}}
   \left(\mathbf X_r\times(\mathbb{A}^2)^{m-r}\right).
\]
Indeed, the first matrix splits the ambient space into the summand for
the labels in $I$ and the individual remaining eigenlines. The spectral
projectors are regular on this open by the Chinese remainder identity
for pairwise coprime factors
$\prod_{i\in I}(z-x_i)$ and $z-x_j$ for $j\notin I$. The second matrix
preserves the decomposition. Restriction and direct sum define
mutually inverse morphisms, as may be checked on closed points
because the sources are reduced varieties over $\C$ and the targets
are separated.

Pull back to the frame bundle and project to $\mathbf X_r$.
This is a smooth surjection from a normal scheme. Surjectivity holds
because we can always choose distinct extra first eigenvalues outside
a prescribed finite set. Normality descends through its
faithfully flat local ring maps \cite[Tag~033G]{Stacks}, and then
along the affine-plane projection which removes the two traces.
For the stated equivalence, use a transposition in size $m+1$ to get
normality in size $m$. The converse follows by taking finite quotients
of a normal variety and using Theorem~\ref{thm:whole}.
\end{proof}

\paragraph{Support of the remaining defect.}
Suppose $\Xiso_m/\langle(12)\rangle$ is normal. The remaining normalization
defect $A/A_{\re}$ has only sign type by Corollary~\ref{cor:mono}
and Proposition~\ref{prop:defect}. In that case
the defect is annihilated by every $x_i-x_j$ and $y_i-y_j$. Indeed, a
sign representative exists by averaging, and multiplying it by either
difference gives an $(ij)$-invariant element of $A$, hence an element
of $A_{\re}$. Thus on the support of the defect all $x_i$ coincide
and all $y_i$ coincide. Both sums vanish in $\s_m$, so the common
values are zero. The support lies over pairs of commuting nilpotent
matrices. Proposition~\ref{prop:lower} explains why the
single-wall question in unbounded size already encompasses the
principal-block problem.

\subsection{Triviality for blocks with a large Levi factor}
The following uniform bound uses no computer input. It includes
the principal block for $2\le m\le4$.

\begin{thm}\label{thm:large}
If some $m_k\ge m-3$, then the action of $G$ on $\zl_{[\lambda]}$ is trivial.
Consequently, the entire block center admits the algebra presentation
\[
 \zl_{[\lambda]}\cong(\DHarm_m^{W_\lambda},\circ_P)
       \cong\mathcal A_P/\operatorname{Ann}_{\mathcal A_P}(\Delta_P).
\]
\end{thm}

For $m\ge4$, Corollary~\ref{cor:mono} reduces the proof to the subgroup
$\W_{m-3}$ fixing three letters. We order the Levi parts so that
the corresponding partial flag variety projects to $\mathbb P(V)$,
where $V=\C^m$, with fiber $\operatorname{Fl}(1,2;(V/L)^*)$ over a
line $L$. On this fiber we bound the weights in terms of the difference
between the internal loop degree and the sheaf cohomology degree.
On the base we use Borel--Weil--Bott to show that this bound allows
only the trivial representation in total degree zero.

\subsection{The bundles to be tested}
For the rest of this section we order flags by increasing subspace dimension
and use the upper triangular Borel of $\GL_n$. Conjugation by the
longest permutation reverses the list of Levi block sizes from
Sections~\ref{sec:intro}--\ref{sec:qproduct} and replaces $W_P$ by
a conjugate.

For a smooth projective variety $Z$ put
\[
 \cF_Z(u,h,v)=
 \Omega_Z^u\otimes\Omega_Z^h\otimes\Sym^v\Omega_Z^1,\qquad
 \mathrm{wt}(u,h,v)=u+h+2v .
\]
All three indices are nonnegative. The integer $\mathrm{wt}$ records
a cohomological shift.

\begin{lem}\label{lem:pieces}
As a representation of a reductive group acting on $Z$, the space
$\mH^0\RG(L^2Z,\OO)$ has a finite filtration whose factors are
subquotients of
\begin{equation}\label{eq:pieces}
       \mH^{u+h+2v}(Z,\cF_Z(u,h,v)).
\end{equation}
\end{lem}
\begin{proof}
Let $a:LZ\to Z$ be evaluation. Apply the loop HKR to $LZ$ and filter
$\Sym(\mathbb L_{LZ}[1])$ using the cotangent triangle with outer terms
$a^*\Omega_Z^1$ and $\mathbb L_{LZ/Z}\cong a^*\Omega_Z^1[1]$.
Here $\mathbb L$ denotes the cotangent complex. Pushing down along
$a$ adds the factor $\bigoplus_u\Omega_Z^u[u]$. The resulting graded
terms are $\cF_Z(u,h,v)[u+h+2v]$. For any fixed cohomological
degree, only finitely many shifts contribute, by the cohomological
dimension of $Z$. Equivalently, one can work separately in each
symmetric degree of the second loop. The assertion follows from the
filtration spectral sequence.
\end{proof}

We recall the Borel--Weil--Bott convention used below \cite{Bott}.
For a homogeneous bundle on a Grassmannian with irreducible Levi fiber,
take $\mu$ to be the highest weight of the \emph{dual} fiber. Set
$\nu=\mu+(n-1,n-2,\ldots,0)$. Repeated entries give zero cohomology.
Otherwise sort $\nu$ in decreasing order and subtract $(n-1,\ldots,0)$.
Above and below refer to positions in this sorted list, which has
no ties before subtraction.
The resulting weight is the highest weight of the dual of the
cohomology in degree equal to the number of inversions. We attach the
output entries to their original positions. If $t_a$ counts entries
from the right block above the left entry $a$, and $s_j$ counts left
entries below the right entry $j$, the entries so attached are
\begin{equation}\label{eq:sort}
                 L_a=\mu_a+t_a,\qquad R_j=\mu_j-s_j.
\end{equation}
They are weakly decreasing in the order of the sorted $\nu$.
In particular, the left and right sums of crossing counts both equal
the cohomology degree.

\subsection{An estimate on two-step flags}
Write $F_n=\operatorname{Fl}(1,2;\C^n)$, with $n\ge3$.

\begin{lem}\label{lem:flagbound}
If $\mH^l(F_n,\cF_{F_n}(u,h,v))$ is nonzero, put
$\kappa=u+h+2v-l$. Then $\kappa\ge0$, and every coordinate of every weight of
this cohomology is at most $\kappa$. Scalar matrices act trivially.
\end{lem}

\begin{proof}
Project to $\operatorname{Gr}(2,n)$. Filter both exterior powers and
the symmetric power by the relative cotangent sequence. Denote the
base indices in a graded piece by $u_0,h_0,v_0$ and the relative ones
by $u',h',v'$, with corresponding sums $u,h,v$. Since the relative
cotangent bundle has rank one, $u',h'\in\{0,1\}$. We compute the
relative cohomology before estimating the base weights, to retain
the cancellations on the fibers. On a projective line the relative
tensor is the $\delta$-th power of its canonical bundle, where
$\delta=u'+h'+v'$. For $\delta=0$ the only cohomology is the
trivial representation in degree zero. For $\delta\ge1$ only
degree $i'=1$ occurs. For a two-plane $U$,
Serre duality gives
\[
 \mH^1(\mathbb P(U),\omega_{\mathbb P(U)}^\delta)
      \cong \Sym^{2\delta-2}U\otimes(\det U)^{1-\delta},
\]
of highest weight $(\delta-1,1-\delta)$. Thus with $i'=0$ in the first case,
\[
 \kappa'=u'+h'+2v'-i'\ge0 ,
\]
and each weight of the dual relative coefficient is $(a,-a)$ with
$|a|\le \kappa'$. These coefficients define homogeneous bundles on the
Grassmannian. The unipotent radical of the parabolic acts trivially
on the two-plane and on the quotient, so Levi decomposition suffices.

Consider a nonzero term of total cohomological degree $l=i+i'$ in
Leray for a graded piece. In the dual of the fiber of the base tensor
a tangent weight is $-\varepsilon_a+\varepsilon_j$ for $a=1,2$ and $3\le j\le n$.
Any Levi highest weight occurring is in particular a weight. Hence
for some arrays $A_{aj}\in\{0,1,2\}$ and $C_{aj}\in\Z_{\ge0}$ with
$\sum A_{aj}=u_0+h_0$ and $\sum C_{aj}=v_0$ it has the form
\[
 \mu_a=-\sum_j(A_{aj}+C_{aj})+\xi_a,\qquad
 \mu_j=\sum_{a=1}^2(A_{aj}+C_{aj}),\qquad
 \xi_1+\xi_2=0,\quad |\xi_a|\le \kappa'.
\]
The bound $2$ comes from the two exterior factors. Since
$\kappa=\kappa'+u_0+h_0+2v_0-i$, equation~\eqref{eq:sort} gives
\begin{equation}\label{eq:leftsum}
 L_1+L_2=i-u_0-h_0-v_0=\kappa'+v_0-\kappa .
\end{equation}
We claim $L_1\le \kappa'+v_0$. Otherwise $t_1>\sum_j A_{1j}$, so some
right entry $j$ above the first left entry has $A_{1j}=0$. For it
$s_j=2$, giving
\[
           R_j=A_{2j}+C_{1j}+C_{2j}-2\le v_0<L_1 .
\]
This contradicts the ordering. Equation~\eqref{eq:leftsum} now gives
$L_2\ge-\kappa$. If the smallest entry is on the right it has $s_j=0$,
hence $R_j\ge0$. All entries sum to zero. In the latter case they
are therefore all zero and $L_2\ge-\kappa$ again implies $\kappa\ge0$.
If the smallest entry is on the left, $0\ge L_2\ge-\kappa$ directly.
In either case all entries of the dual highest weight are at least
$-\kappa$. It follows that every coordinate of every weight of the actual
cohomology is at most $\kappa$, by the highest weight bound and Weyl
symmetry. The estimate passes to subquotients. The scalar action is
trivial already on the variety and its natural bundles.
\end{proof}

\begin{proof}[Proof of Theorem~\ref{thm:large}]
Suppose first that $m\ge4$. By Corollary~\ref{cor:mono} it suffices
to treat a single copy of $\W_{m-3}$ fixing the other three letters.
By Theorem~\ref{thm:transfer} and Corollary~\ref{cor:loops}, conjugate
stabilizers give isomorphic $G$-modules via the corresponding permutation
of the ordered spectrum. We may therefore choose the ordering
$(1,m-3,1,1)$ in the subspace convention. Let $V=\C^m$. The corresponding
flag variety admits a projection
\[
  \cB_P\cong \operatorname{Fl}(1,m-2,m-1;V)\longrightarrow\mathbb P(V).
\]
Over a line $L$ the fiber is $\operatorname{Fl}(1,2;(V/L)^*)$ by taking
annihilators. This dual is the reason for the chosen ordering of parts.

Apply the relative cotangent filtration to the bundles of
Lemma~\ref{lem:pieces}. Let the base indices be $u_0,h_0,v_0$, the
fiber indices $u',h',v'$, and the fiber cohomology degree $l$. Put
$\kappa=u'+h'+2v'-l$. By Lemma~\ref{lem:flagbound}, $\kappa\ge0$. The
\emph{dual} of the resulting coefficient for $\GL(V/L)$ has all
weight coordinates at most $\kappa$, and they sum to zero. Indeed the
contragredient action on $(V/L)^*$ negates the weights in the lemma,
and dualizing the coefficient negates them again. The unipotent
radical acts trivially on $V/L$.

To contribute to \eqref{eq:pieces}, the base cohomology degree must be
$i=u_0+h_0+2v_0+\kappa$. Repeat the sorting calculation on $\mathbb P(V)$.
Now there is just one left entry. Write
\[
  \mu_1=-u_0-h_0-v_0,\qquad
  \mu_j=A_j+C_j+\xi_j\quad (j>1),
\]
where $\sum A_j=u_0+h_0$, $0\le A_j\le2$, $\sum C_j=v_0$,
$C_j\ge0$, $\xi_j\le \kappa$ and $\sum \xi_j=0$. Then $L_1=i+\mu_1=v_0+\kappa$.
If $L_1>0$ there are $i>\sum A_j$ entries above the left entry, so
one has $A_j=0$. This gives
$R_j=C_j+\xi_j-1\le v_0+\kappa-1<L_1$, an impossibility. Thus
$v_0=\kappa=0$, and all $\xi_j$ vanish. Every entry above the left one must
have $A_j\ge1$. Since their number is $\sum A_j$, each of them has
$A_j=1$ and every remaining $A_j$ vanishes. The sorted output is zero.
All surviving representations in the degree of \eqref{eq:pieces} are trivial.
Reductivity, Lemma~\ref{lem:pieces} and Proposition~\ref{prop:trace}
give the assertion. For $m=3$ the full flag variety is $F_3$.
Lemma~\ref{lem:flagbound} at $\kappa=0$ forces all coordinates
to vanish since each is nonpositive and their sum is zero.
For $m=2$ the full flag variety is $\mathbb P^1$. Only $\mH^0(\OO)$
and copies of $\mH^1(\omega)$ can then occur in \eqref{eq:pieces}. Apply
Corollary~\ref{cor:mono} in both cases.
\end{proof}

\begin{cor}
For $m\ge4$, every Specht constituent $S^\nu$ of $A/A_{\re}$ or
$\DF_m/\DF_m^G$ satisfies $\nu_1\le m-4$.
\end{cor}
\begin{proof}
By Theorem~\ref{thm:large} and Theorem~\ref{thm:whole},
$A^{\W_{m-3}}=A_{\re}^{\W_{m-3}}$. Thus $A/A_{\re}$ has no
$\W_{m-3}$-fixed vectors. By successive branching, $S^\nu$ has such
vectors precisely when one can remove three boxes to leave a single
row of length $m-3$, equivalently when $\nu_1\ge m-3$.
Proposition~\ref{prop:defect} gives the same bound on the fiber.
\end{proof}

\subsection{Examples}
\begin{ex}\label{ex:toddprojective}
For $\cB_P\cong\mathbb P^{m-1}$ let $h=c_1(\OO_{\cB_P}(1))$. The Euler sequence gives
$\Theta_P=f(h)^m$ modulo $h^m$, where $f(z)=2\sinh(z/2)/z$. For $\mathbb P^2$ this reads
\[
 \Theta_P=1+\tfrac18h^2,\qquad
 \mathscr T_P(\tau\wedge\tau)=\tau\wedge\tau+\tfrac14v(h^2),\qquad
 \tau\star_P\tau=\tau\wedge\tau-\tfrac14v(h^2).
\]
Here $\tau\wedge\tau\in\zl_P^{2,2}$ and the correction lies in $\zl_P^{2,0}$.

For general $m$, put $N_P=m-1$ and let $i$ index the singleton block. Then
\[
 \DC_m^{\W_{m-1}}\cong\C[x_i,y_i]/(x_i,y_i)^{m}.
\]
Indeed the polarized power sums on the remaining letters reduce
to negatives of singleton monomials. They generate the invariants
in those letters by the orbit-sum argument of
Proposition~\ref{prop:cartan}, and invariant representatives exist
by averaging. The characteristic polynomial of the scalars
$s x_j+t y_j$ reduces to $z^m$ in $\DC_m[s,t][z]$, whence
$(sx_i+ty_i)^m=0$. Taking coefficients gives the relations, and
\eqref{eq:dimension} gives equality of dimensions.

Let $e_{r,s}$ be dual to $x_i^ry_i^s$ under apolarity and
$c=\langle x_i^{N_P},\Delta_P\rangle$, so that $\Delta_P=c\,e_{N_P,0}$.
Put
\[
 w_{d,s}=\partial_{x_i}^d E_1^s\Delta_P
        =c\,s!\,e_{N_P-d-s,s}\qquad(d+s\le N_P).
\]
Indeed the transposes on the truncated polynomial ring are
multiplication by $x_i$ and $x_i\partial_{y_i}$. Thus $w_{0,0}=\Delta_P$ and
$w_{d,s}\circ_P w_{d',s'}=w_{d+d',s+s'}$, with out-of-range terms zero.
For the Todd operator use $\Theta_P=f(h)^m$, where $h$ corresponds
to $\pm y_i$ on the second circle. The transpose of multiplication by
$y_i^{2k}$ sends $w_{d,s}$ to $s!/(s-2k)!\,w_{d+2k,s-2k}$ for
$s\ge2k$ and to zero otherwise. In particular on $\mathbb P^2$,
\[
 w_{0,1}\star_P w_{0,1}=w_{0,2}-\tfrac14w_{2,0}.
\]

By Theorem~\ref{thm:large} this describes the entire quantum block center.
It is isomorphic to
$\C[t,u]/(t,u)^m$ via $t\mapsto w_{1,0}$ and $u\mapsto w_{0,1}$,
using the product $\circ_P$. This also presents the invariant
geometric algebra with either product. Indeed the classes $v(h^d)\wedge\tau^{\wedge s}$
for $d+s<m$ have distinct bidegrees and are nonzero by the
$\s_2$-strings of \cite[Thm.~2.11]{LQ}. They vanish for $d+s\ge m$.
The dimension count gives the presentation for $\wedge$, and
$\mathscr T_P^{-1}$ fixes both generators and carries it to $\star_P$.
See also \cite[\S4]{LQerr} and \cite[Cor.~3.6]{Hem}.
The monomial basis and Proposition~\ref{prop:bigraded} give
$\dim\zl_P^{m-1-r,s}=1$ for $r,s\ge0$ and $r+s<m$, with all
other bidegrees zero.
\end{ex}

For $\W_{m-2}\times\W_2$ the dimension is
$\binom{m+1}{3}\binom{m+1}{2}/(m+1)$. The next table compares the
number of simples with the dimension of the full center in cases
covered by Theorem~\ref{thm:large}.

\begin{center}
\begin{tabular}{@{}clrr@{}}
\toprule
$m$&Levi sizes&$|W/W_\lambda|$&$\dim\zl_{[\lambda]}$\\
\midrule
$3$&$(2,1)$&$3$&$6$\\
$4$&$(2,1,1)$&$12$&$50$\\
$4$&$(2,2)$&$6$&$20$\\
$4$&$(3,1)$&$4$&$10$\\
$5$&$(2,1,1,1)$&$60$&$540$\\
$6$&$(3,1,1,1)$&$120$&$1715$\\
$9$&$(6,1,1,1)$&$504$&$21\,000$\\
\bottomrule
\end{tabular}
\end{center}
For instance, in size nine the last row gives
$\binom{10}{6}10^2=21\,000$ for the whole center, independently of
normality of $\Xiso_9$.

Appendix~\ref{sec:certificates} explains the separate computations
for the principal block in sizes $6,7,8$ and their consequence for
all other blocks of those sizes.

\appendix
\section{Proof of singular localization}\label{app:loc}
We prove Theorem~\ref{thm:loc} for the representative fixed in
Section~\ref{sec:ajs}. Here $\modf \Lambda$ denotes finitely generated left $\Lambda$-modules
and $\db$ denotes the bounded derived category.
We also give the bounded coherent version of the equivalence.

\begin{prop}\label{prop:bounded}
The equivalence \eqref{eq:localization} constructed below extends to
\begin{equation}\label{eq:boundedloc}
 \db(\modf\ul_{[\lambda]})\xrightarrow{\sim}\operatorname{DGCoh}(\Lo_P),
\end{equation}
where the right side consists of dg modules with bounded coherent
cohomology.
\end{prop}

Translation supplies an integral model $D_J$ of the block.
On the geometric side we specialize a tilting algebra at the origin.
We denote the specialization over the base ring $\mathcal R$ of
Section~\ref{sec:flat} by $B_P^{\rm int}$ and its fibers by $B_{P,k}$.
Thus $B_{P,\C}$ is the algebra $B_P$ of Theorem~\ref{thm:loc}.
We compare the two models in large positive characteristic and
then return to characteristic zero, keeping track of the torus
weights on the centers.

\subsection{Translation of the integral generator}
For weight-graded modules we use the affine group $W_d=W\ltimes d\Y$
with action $(w,d\nu)\cdot\eta=w(\eta+\rho)-\rho+d\nu$.
Under \eqref{eq:assumption-on-ell} use $(d,\eta)=(\ell,\lambda)$
in the quantum case and $(p,\mu_J)$
in characteristic $p$, where $p>m$ and $\mu_J=-\sum_{i\in J}\varpi_i$
for the fundamental weights $\varpi_i$.
Reduction $\xi\mapsto\xi\bmod d\X$ sends $W_d\cdot\eta$ onto
the corresponding finite dot orbit. Since $d\X\cap \Y=d\Y$ when
$(d,m)=1$, two lifts in this affine orbit of the same restricted parameter
differ by a shift in $d\Y$. This accounts for the change from the
extended affine group to the affine group below.

Theorem~16.18 of Andersen--Jantzen--Soergel \cite{AJS} compares
\emph{regular} blocks. In Remark~2 following Proposition~16.15
they explain how translation gives graded forms of projectives on
a good singular orbit. We apply this translation to the entire
regular family before forming its endomorphism algebra. To see that
this works over a common base, we keep track of two gradings. The
weight shift $[\nu]$ gives the grading of the algebra, while the
polynomial shift $\langle r\rangle$ will be used to check base change.

\begin{prop}\label{prop:ajs}
There is a $\Y$-graded algebra $D_J$, finite as a $\Z$-module,
with the following properties.
\begin{enumerate}
\item For every $q$ and $\ell$ satisfying \eqref{eq:assumption-on-ell}
and every $\lambda$ in \eqref{eq:facet} with facet $J$,
$D_J\otimes_{\Z}\C$ is Morita equivalent to $\ul_{[\lambda]}$.
In particular the Morita class is independent of $\ell$ for fixed $J$.
\item For $k=\overline{\mathbb F}_p$ and all sufficiently large primes $p$,
$D_J\otimes_{\Z} k$ is Morita equivalent to the block of the
restricted enveloping algebra $u(\g_k)$ at
$\mu_J$.
\item On the centers these equivalences identify degree $\nu$ with
weight $d\nu$ in the original weight grading of the finite algebra,
where $d=\ell$ or $d=p$, respectively.
\end{enumerate}
\end{prop}

\begin{proof}
We translate the regular family before taking endomorphisms.
The two base changes have different justifications. Reduction of
integral morphisms to the field uses graded multiplicities in
Step~4. Specialization of the deformation variables to zero uses
projectivity in Step~5.

\smallskip\noindent\textbf{Step 1. The fields and the facet.}
We use the following choices for the two cases of \cite[\S\S1.2--1.3, 16.1]{AJS}.
\[
 (k,d,\eta)=
 \begin{cases}
   (\overline{\mathbb F}_p,p,\mu_J) &\text{in Case 1},\\
   (\mathbb Q(q),\ell,\lambda) &\text{in Case 2}.
 \end{cases}
\]
In Case 1 we take $p>m$. In Case 2 the letter $p$ of \cite{AJS} denotes the multiplicative
order of the root of unity. Section~1.3 requires this integer to be
prime to the nonzero Cartan entries, and \S16.1 requires odd order
at least the Coxeter number, with an extra condition in type $G_2$.
In type A, \eqref{eq:assumption-on-ell} implies these conditions
even for composite $\ell$.
The index of connection is $m$, prime to $d$ in both cases. The
weight category $\mathcal C_k$ of \cite[\S2.4]{AJS} specializes to
$G_1T_0$-modules in Case 1 and to weight-graded modules with $K_i^\ell=1$
in Case 2. In the ambient finite algebra of \cite[\S1.3]{AJS}
the $K_i^\ell$ are commuting central involutions. Hence the central
idempotent
\[
 e_+=\prod_{i=1}^{m-1}\frac{1+K_i^\ell}{2}
     =\frac{1}{2^{m-1}}\prod_{i=1}^{m-1}(1+K_i^\ell)
\]
selects their simultaneous $+1$-eigenspace. On weight $\xi$ the
element $K_i$ acts by $q^{\langle\xi,\alpha_i^\vee\rangle}$, so
$e_+$ acts as the identity on all our specialized weight modules.

Use the regular weight $0$ in the first alcove. In Case 1,
$\mu_J+\rho=\sum_{i\notin J}\varpi_i$ and
$\langle\mu_J+\rho,\theta^\vee\rangle=m-1-|J|<p$.
Thus in either case the roots whose coroot pairing with $\eta+\rho$
is divisible by $d$ form exactly the subsystem generated by $\{\alpha_i\mid i\in J\}$.
In particular $\Gamma=W_d\cdot\eta$ is a good orbit in the sense
of \cite[\S13.3]{AJS}. Identify $W_{\rm a}=W\ltimes \Y$
with $W_d$ by scaling translations by $d$. Under this identification
the projection from $\Omega^{\rm aff}=W_d\cdot0$ to $\Gamma$ is
\[
 W_{\rm a}\longrightarrow W_{\rm a}/W_J,\qquad
 \xi=w\cdot0\longmapsto \xi_\Gamma=w\cdot\eta.
\]

\smallskip\noindent\textbf{Step 2. A projective generator.}
With the choices of wall crossings fixed once and for all, take
$Q_k=\bigoplus_{w\in W}Q^{(w)}(k)$ from \cite[\S16.12]{AJS}.
Each summand is obtained by translating a special baby Verma module
out of a vertex and then crossing a fixed sequence of walls. It is
projective by \cite[\S16.5]{AJS} and contains the projective cover
of $L_k(w\cdot0)$ by Lemma~16.14 there. Lift the map from the cover
to this simple module through $Z_k(w\cdot0)\twoheadrightarrow
L_k(w\cdot0)$. The lift is surjective since the baby Verma module has
simple head.

Translation $T_J$ from $\Omega^{\rm aff}$ to $\Gamma$ is tensor product with
a simple module with extremal weight $\eta$, followed by projection
to $\Gamma$. It is exact, commutes with base change and has an exact
right adjoint \cite[\S\S7.5--7.7]{AJS}. Since the source weight has
trivial stabilizer, the filtration in Lemma~7.5 there has a single
factor, giving $T_J Z_k(w\cdot0)\cong Z_k(w\cdot\eta)$.
Consequently $M_k=T_JQ_k$ is projective and maps onto every
$L_k(w\cdot\eta)$. After forgetting the grading these exhaust the
simples of the required block, and all constituents of $M_k$ belong
to it \cite[\S\S18.20--18.21, including Remark~2]{AJS}. Projectivity survives forgetting
the grading. Indeed, choosing homogeneous generators gives a graded
surjection from a sum of left ideals of the finite algebra cut out by
toral weight idempotents, with the generators placed in the indicated
weights. The surjection splits in $\mathcal C_k$ and the ideals are
projective without the grading. Thus $M_k$ is a projective generator.

\smallskip\noindent\textbf{Step 3. The integral category.}
In \cite[\S14.3, p.~184]{AJS} the lattice $\Z R$ is the root
lattice $\Y$. Thus the deformation ring before localization is
\[
 S=\Sym_{\Z}(\Y)\cong\Z[h_{\alpha_1},\ldots,h_{\alpha_{m-1}}].
\]
The linear generator $h_\alpha$ is the image of $\alpha$ in $S$,
with $\deg h_\alpha=2$ in the grading of \cite[\S15.1]{AJS}.
In type A, $\alpha_i\mapsto\alpha_i^\vee$ identifies the root and
coroot lattices integrally. Write $S^\emptyset$ for the localization
inverting all positive roots, $S^\beta$ for the one omitting $\beta$,
and $S_k=S\otimes_{\Z} k$.
The local deformation ring $A(k)$ of \cite[\S\S14.1, 14.4(2)]{AJS} is the
completion of $S_k$ at the origin, with $h_{\alpha_i}$ mapping to
$H_{\alpha_i}$ in Case 1 and to $\log K_{\alpha_i}$ in Case 2.

An object in $\cK(W_{\rm a}/W_J,S)$ has finitely supported stalks
over $S^\emptyset$ and, for each positive root $\beta$, edge
submodules over $S^\beta$ in the sums of the incident stalks
(a single stalk at a fixed vertex). Morphisms are stalk maps
preserving the edge submodules. In this notation put
\[
 \cQ=\bigoplus_{w\in W}\cQ^{(w)}(S),\qquad
 \cM=\mathcal T_J\cQ,\qquad
 U_\nu=\Hom_{\cK(W_{\rm a}/W_J,S)}(\cM[\nu],\cM)
       \quad(\nu\in \Y).
\]
Here $\cQ^{(w)}(S)$ is the combinatorial counterpart of $Q^{(w)}(k)$.
The translation $\mathcal T_J$ sums the stalks over each fiber of
$W_{\rm a}\to W_{\rm a}/W_J$. In the edge formulas
\cite[\S14.14(1)--(3)]{AJS} the rescalings depend only on the
alcove and the facet by \cite[\S16.2]{AJS}. Indeed, in coordinates
$x=(\xi+\rho)/d$ the affine walls have equations
$\langle x,\alpha^\vee\rangle=n$ for $n\in\Z$. For $\xi=w\cdot0$,
the point $x$ lies in the alcove indexed by $w$, and
$(\xi_\Gamma+\rho)/d$ lies in the relative interior of its face of
type $J$. The walls through this face and the side of each wall
containing $x$ thus depend only on $w,J$. The root labels and the
condition $s_\beta\alpha<0$ are unchanged, so both products in
\cite[\S13.4(1)]{AJS} are independent of $d$ and of the point in the
facet. Thus the same object $\cM$ works over all fields.
Translation commutes with extension of
scalars and with $[\nu]$, the shift of the indexing set by the
translation $\nu$, corresponding on weights to $[d\nu]$
\cite[\S\S14.12--14.14]{AJS}.

For the regular family the stalks are finite free over $S^\emptyset$,
the edge submodules span their incident stalks over $S^\emptyset$,
and the quotients of the incident stalks by the edge submodules have
no integer torsion \cite[Prop.~16.5(a,b) and its proof]{AJS}.
These assertions persist after $\mathcal T_J$. Indeed, the new
stalks, edge modules and edge quotients are respectively finite direct
sums of the old ones \cite[Lemma~14.15]{AJS}. The spanning condition
says precisely that each edge quotient vanishes upon inverting
$h_\beta$ \cite[\S\S14.16--14.17]{AJS}. Lemma~14.7 there now makes
$U_\nu$ finite and torsion free over $S$. The auxiliary grading on
morphisms \cite[\S15.2]{AJS} therefore has finite free abelian
groups in each degree, since the polynomial generators have positive
degrees and $U_\nu$ has finitely many homogeneous generators.

\smallskip\noindent\textbf{Step 4. Reduction of morphisms.}
We adapt the graded argument of \cite[Thm.~16.7]{AJS} to the
translated family. Write $\cM_k$ for the combinatorial object obtained by extension to
$S_k$. We claim that
\begin{equation}\label{eq:bc1}
 U_\nu\otimes_S S_k
 \xrightarrow{\ \cong\ }
 \Hom_{\cK(\Gamma,S_k)}(\cM_k[\nu],\cM_k).
\end{equation}
For the flat extension in Case 2 this is \cite[\S14.8(4)]{AJS}.
In Case 1 the stalk freeness and torsion condition of Step 3 are
exactly the hypotheses of \cite[Lemma~14.9]{AJS}, giving injectivity.
We establish equality of dimensions in every polynomial degree.

Recall that a homogeneous filtration of a graded $S_k$-form of
$\mathbb V_{\Omega^{\rm aff}}(F)$ is permissible if, after completion, its terms come
from submodules $F_i\subset F$ with $F/F_i$ flat over $A(k)$
\cite[\S15.9]{AJS}. Here $\mathbb V_{\Omega^{\rm aff}}$ is the combinatorial functor
on flat deformations. The regular family has permissible standard
and costandard filtrations. For each $w\in W_{\rm a}$ and $r\in\Z$
the multiplicities of
$\mathcal Z_{w\cdot0}\langle r\rangle$ and
$\mathcal Z'_{w\cdot0}\langle r\rangle$ in the respective filtrations
are independent of $k$. This is the induction in the proof of
\cite[Lemma~16.6]{AJS}. Lemma~15.17 there supplies the factors for
translation out of the special vertex, and Lemma~15.18 gives the
recursion at each wall crossing. Shifting by $[\nu]$ simply
translates the labels.

The last translation preserves permissibility by
\cite[\S15.15, Remark~1]{AJS}. Indeed, after completion the
translated terms correspond to $T_J F_i$ by \S14.14(6) there.
Exactness gives quotients $T_J(F/F_i)$, flat since they are direct
summands of tensor products of $F/F_i$ with a finite-dimensional
$k$-space. For a factor at $\xi=w\cdot0$ the precise rules are
\cite[Lemma~15.16]{AJS}
\[
 \begin{aligned}
 \mathcal Z_\xi\langle r\rangle
   &\longmapsto
     \mathcal Z_{\xi_\Gamma}\langle r+2o(\xi,\Gamma)+N_\Gamma\rangle,\\
 \mathcal Z'_\xi\langle r\rangle
   &\longmapsto
     \mathcal Z'_{\xi_\Gamma}\langle r+N_\Gamma\rangle .
 \end{aligned}
\]
Here $N_\Gamma$ counts the affine reflection hyperplanes through
$\xi_\Gamma$, and $o(\xi,\Gamma)$ counts those on whose positive
side $\xi$ lies, orienting by the positive root.
Both counts depend only on $w,J$ \cite[\S\S15.13, 16.2]{AJS}.

List the resulting standard factors of the source in \eqref{eq:bc1}
as $(\gamma_i,a_i)$ and the costandard factors of the target as
$(\delta_j,b_j)$, recording the label and the polynomial shift
with repetitions. Proposition~15.10(1) of \cite{AJS} identifies the
right hand side, as a graded module, with
\[
       \bigoplus_{\gamma_i=\delta_j} S_k\langle b_j-a_i\rangle .
\]
This has the same Hilbert function in both cases. The same holds
for the left hand side by degreewise freeness over $\Z$. Comparing
with Case 2 proves surjectivity in Case 1.

\smallskip\noindent\textbf{Step 5. Specialization at the origin.}
There is a second isomorphism
\begin{equation}\label{eq:bc2}
 \Hom_{\cK(\Gamma,S_k)}(\cM_k[\nu],\cM_k)\otimes_{S_k} k
 \xrightarrow{\ \cong\ }
 \Hom_{\mathcal C_k}(M_k[d\nu],M_k).
\end{equation}
In fact $\cM_k$ is a graded $S_k$-form of
$\mathbb V_\Gamma(M_{A(k)})$, where $M_{A(k)}$ is the same construction
by translations over $A(k)$ \cite[\S\S15.15, 16.5]{AJS}.
These projectives are flat over $A(k)$ by \cite[Lemma~2.7(c)]{AJS}.
Flat base change to $A(k)$ in \S14.8(4) and full faithfulness in
\S9.4 therefore identify the completed Hom with the Hom between
the deformed projectives. Here $A(k)$ is flat over the Noetherian base of
\S9, being its completion at the augmentation maximal ideal
\cite[\S14.1]{AJS}, and the restrictions of Lemma~9.1 on root
lengths are automatic in type A. Finally, the projective source
allows arbitrary base change by \cite[Prop.~3.3]{AJS}. Applying the
augmentation $h_{\alpha_i}\mapsto0$ gives \eqref{eq:bc2}.

\smallskip\noindent\textbf{Step 6. The algebra and its grading.}
Only finitely many $U_\nu$ can be nonzero, since the two supports
must meet. For $f\in U_\nu$ and $g\in U_\gamma$ use the product
$f\circ g[\nu]$ and set
\[
 D_J=\left(\left(\bigoplus_{\nu\in \Y}U_\nu\right)
              \otimes_{S}\Z\right)^{\opp},
 \qquad S\longrightarrow\Z,\quad h_{\alpha_i}\longmapsto0.
\]
This algebra is finite over $\Z$ by Step 3. Degreewise freeness
before augmentation is all that was used in Step 4. For the later
comparison choose a positive integer $N_{\rm loc}$ and take
$D_J\otimes_{\Z}\Z[1/N_{\rm loc}]$, which is finite free
once $N_{\rm loc}$ is divisible by the finitely many torsion primes of $D_J$.

The identifications in \eqref{eq:bc1} and \eqref{eq:bc2} respect
shifted composition. Indeed $\mathbb V_\Gamma$ commutes with shifts
\cite[\S14.12]{AJS}, so we use the translates of a single
identification of the completed object. By \cite[\S4.2(6)--(8),
\S14.13(4)]{AJS} the direct sum of the right hand sides of
\eqref{eq:bc2} is the ordinary endomorphism algebra of $M_k$.
To see why the root lattice suffices, decompose an endomorphism
into homogeneous maps. Each weight difference belongs to $d\X$
by the toral action and to $\Y$ since all weights lie in
one root-lattice coset. Their intersection is $d\Y$.

We obtain $D_J\otimes_{\Z} k\cong\End(M_k)^{\opp}$. Step 2 gives
the Morita equivalences, extending scalars to $\C$ in Case 2.
With $(M_k[d\nu])_\xi=(M_k)_{\xi-d\nu}$ a map from the shifted
module raises weights by $d\nu$. The isomorphism of centers takes
a central element to its action on $M_k$, giving precisely the
weight comparison in the proposition.
\end{proof}

\subsection{A flat tilting algebra}\label{sec:flat}
Put $P=P_J$ for the facet chosen above.
Work over $\mathcal R=\Z[1/N_{\rm loc}]$, with $m!\mid N_{\rm loc}$, enlarging $N_{\rm loc}$ when
needed. All groups, flags and associated bundles have their split models
over this ring. The trace form identifies $\g$ with its dual. Write
$\OO(\g)=\mathcal R[\g]$, let $\fgm$ be the ideal of the origin, and
write $f:\gtilde_P\to\g$ for the projection. The affine coordinate ring
$\OO(\g)$ is distinct from the deformation ring $S$ in
the translation argument above. We use the numbering of arXiv:1001.2562v7
for \cite{BM} and of arXiv:math/0602075v2 for \cite{BMR}.

Let $\pi_P:\gtilde\to\gtilde_P$ forget refinements of the partial flag. In the
notation of \cite[\S3, pp.~38--41]{BM}, $\gtilde_P$ parametrizes
a parabolic of the given type together with an element of its Lie
algebra.
Their base ring is $\Z[1/m!]$ by \cite[\S0.1]{BM}. We first apply
their theorems with the identity base change of $\g$, followed by
localization of the coefficient ring. The base changes to $\g_k$ are
also exact in their sense since both incidence schemes are flat over
$\mathcal R$.

Let $\mathfrak a_0$ be the fundamental alcove and let $\mathfrak a_P$ be the relative
interior of its closed face cut out by $J$. This is a $P$-alcove in the
terminology of \cite[\S3]{BM}. By \cite[Thms.~1.5.1(b) and
1.8.2(c,d)]{BM} one can choose a $G\times\bG$-equivariant
tilting bundle $\cE_B$ for the exotic $t$-structure of $\mathfrak a_0$ on $\gtilde$.
Theorem~3.0.2(a,b) of \cite{BM} says that for $\mathfrak a_P\subset\overline{\mathfrak a_0}$
the functors $\mathrm R\pi_{P*}$ and $\mathrm L\pi_P^*\cong\pi_P^!$ are
$t$-exact for the indicated pair of structures, and that
$\cE_P=\mathrm R\pi_{P*}\cE_B$ is a locally free projective generator
of the parabolic heart. The equivalent tilting assertion is stated
explicitly as $(\bullet_S)$ in the proof on p.~41. In particular we
have a tilting bundle on the entire $\gtilde_P$ before taking any fiber.
Put
\begin{equation}
 C_P=\End_{\gtilde_P}(\cE_P)^{\opp}, \qquad
 B_P^{\rm int}=C_P/\fgm C_P .
\end{equation}
We take all endomorphisms. The linearization induces actions by
algebra automorphisms.

\paragraph{Pullback detects vanishing.}
The map $\pi_P$ is proper and generically finite of degree $|W_P|$.
We record the calculation needed for the heart comparison below.
With $L$ the Levi quotient of $P$ and $\mathfrak l=\operatorname{Lie}L$,
the map $\fp\to\mathfrak l\to\mathfrak l/\!/L\cong\h/W_P$ is $P$-invariant.
It gives a global map $\gtilde_P\to\h/W_P$ by the characteristic polynomials
on the successive subquotients of the partial flag. The ordered
eigenvalues on the refined quotient lines give a factorization
\[
 \gtilde\xrightarrow{\ r\ } \gtilde_P\times_{\h/W_P}\h
       \xrightarrow{\ s\ } \gtilde_P .
\]
In a local frame of the flag, the first map is the pullback along
$\fp\to\mathfrak l$ of the simultaneous resolution
$\widetilde{\mathfrak l}\to\mathfrak l\times_{\h/W_P}\h$, with the
flag chart as an extra factor. Indeed a refinement is exactly a full
invariant flag in each Levi block. Over $\C$ the latter target is
normal and the resolution has trivial canonical bundle
\cite[\S2.1, following Lemma~2.1.3, and Prop.~3.1.1(i,iii)]{Gin}.
Grauert--Riemenschneider vanishing and normality therefore give
$\OO\cong\mathrm Rr_*\OO_{\gtilde}$ after flat pullback to the charts.
This assertion descends to $\mathbb Q$ by faithful flatness and holds
over $\mathcal R$ after enlarging $N_{\rm loc}$, since the cone of the unit has
bounded coherent cohomology and vanishes on the generic fiber.

Finally $\mathcal R[\h]$ is free over $\mathcal R[\h]^{W_P}$ of rank
$|W_P|$. In each block one adjoins the ordered roots of the universal
monic polynomial successively, dividing out the linear factor after
each adjunction. The degrees are $m_k,m_k-1,\ldots,1$. The coefficient
ring is the ring of separately symmetric polynomials, and the total
trace relation is a base change on that ring. Consequently
\begin{equation}\label{eq:levifree}
 \mathrm R\pi_{P*}\OO_{\gtilde}
 \cong \OO_{\gtilde_P}\otimes_{\mathcal R[\h]^{W_P}}\mathcal R[\h]
 \cong \OO_{\gtilde_P}^{\oplus |W_P|}
 \quad\text{as modules}.
\end{equation}
The last isomorphism uses a single global polynomial basis. This
calculation commutes with passage to the fields under consideration
by Tor-independent base change. By the projection formula
$\mathrm R\pi_{P*}\mathrm L\pi_P^*F\cong F^{\oplus |W_P|}$, so
$\mathrm L\pi_P^*$ is conservative.

\begin{lem}\label{lem:flat}
The algebra $C_P$ is finite projective over $\OO(\g)$. In particular
$B_P^{\rm int}$ is finite projective over $\mathcal R$. On the derived zero fiber,
with $i:\Lo_P\to \gtilde_P$, one has
\[
 \RHom_{\Lo_P}(\mathrm Li^*\cE_P,\mathrm Li^*\cE_P)^{\opp}
                  \cong C_P\otL_{\OO(\g)}\mathcal R\cong B_P^{\rm int} .
\]
\end{lem}

\begin{proof}
The stabilizer sequence \eqref{eq:bundle} over $\mathcal R$
gives $\det\fp_{\cB_P}\cong \det(\g)\otimes\omega_{\cB_P}$. The canonical bundle of
$\gtilde_P$ is therefore pulled back from $\det(\g^*)$. Since source
and target are smooth of the same relative dimension over $\mathcal R$,
\[
 f^!\OO_{\g}\cong\omega_{\gtilde_P/\mathcal R}\otimes
                  f^*\omega_{\g/\mathcal R}^{-1}\cong\OO_{\gtilde_P}.
\]
The trace pairing on
$\mathcal E\mathrm{nd}(\cE_P)$ and Grothendieck duality give
\[
                     \RHom_{\OO(\g)}(C_P,\OO(\g))\cong C_P
\]
as complexes of $\OO(\g)$-modules. Here the absence of higher
self-extensions is the tilting property, and properness gives finiteness.
A finite module over the regular ring $\OO(\g)$ has finite projective
dimension. Localizing and using a minimal free resolution shows that
vanishing of all positive Ext into $\OO(\g)$ forces projective dimension
zero. The projection formula with the Koszul resolution of $\mathcal R$
over $\OO(\g)$ proves the last assertion, compatibly with composition.
\end{proof}

For every field $k$ over $\mathcal R$, the base changes of the bundles
and algebras above agree with the constructions over $k$. Indeed
$\gtilde,\gtilde_P$ and $\g$ are flat over $\mathcal R$, so the base change
squares for $\pi_P$ and $f$ are Tor-independent. Apply derived base
change first to $\cE_B$ and then to $\mathcal E\mathrm{nd}(\cE_P)$. Flatness
in Lemma~\ref{lem:flat} gives
$C_P\otimes_{\mathcal R} k\cong \End_{\gtilde_{P,k}}(\cE_{P,k})^{\opp}$.

\begin{lem}\label{lem:tilting}
Over $\C$, the bundle $E=\mathrm Li^*\cE_P$ generates $\Perf(\Lo_P)$.
The functor $\RHom(E,-)$ yields equivalences
\[
 \Perf(\Lo_P)\xrightarrow{\sim}\Perf(B_{P,\C}),\qquad
 \operatorname{DGCoh}(\Lo_P)\xrightarrow{\sim}\db(\modf B_{P,\C}).
\]
\end{lem}

\begin{proof}
The bundle $E$ is compact. If $\RHom(E,F)=0$, adjunction
gives $\RHom(\cE_P,i_*F)=0$. The tilting generator on $\gtilde_P$ detects
vanishing in the quasi-coherent derived category \cite[\S1.4.3]{BM},
and the affine map $i$ has conservative pushforward. Thus $E$ is a
compact generator. The first assertion follows by derived Morita theory
and Lemma~\ref{lem:flat}. For the bounded statement note that restriction
of scalars from $B_{P,\C}$ to $C_{P,\C}$ corresponds to $i_*$ by the
same adjunction. Both forgetful functors detect bounded coherent
cohomology. On the algebra side the action on cohomology factors
through the finite quotient $B_{P,\C}$, so the same finite generating
set works over either algebra. On the geometric side the classical truncation of $i$ is
the zero section, a closed immersion. Now apply the bounded tilting
equivalence on $\gtilde_P$.
\end{proof}

\subsection{The modular comparison}
By Proposition~\ref{prop:ajs} and the tilting construction, for $k=\overline{\mathbb F}_p$ and $p$ sufficiently large the
comparison factors through a single modular block.
\[
 D_J\otimes k
 \ \overset{\rm Morita}{\sim}\ u(\g_k)_{[\mu_J]}
 \ \overset{\rm Morita}{\sim}\ B_{P,k}.
\]
The middle algebra denotes the restricted block at $\mu_J$.
Lemma~\ref{lem:spread} then gives a Morita equivalence over $\C$ that
preserves the prescribed gradings on centers.

Throughout this subsection $k=\overline{\mathbb F}_p$ with $p$ sufficiently
large, $U_k=U(\g_k)$, and $k[\g_k^{*(1)}]$ is the Frobenius center.
We use the split $\mathbb F_p$-models to identify a Frobenius twist
with the corresponding $k$-scheme. On characters the pullback along
$\operatorname{Fr}:T_{0,k}\to T_{0,k}^{(1)}$ is multiplication by $p$.

\begin{lem}\label{lem:hearts}
Suppose a conservative triangulated functor to a category with a
fixed $t$-structure is $t$-exact for two bounded $t$-structures on
its source. Then the two structures coincide.
\end{lem}
\begin{proof}
For either structure, an object lies in the nonpositive part precisely
when its image does. Indeed, the functor commutes with cohomology
objects and detects the vanishing of each positive cohomology object.
Negative indices give the same test for the nonnegative part.
\end{proof}

\begin{prop}\label{prop:mod}
For all sufficiently large primes $p$, $B_{P,k}$ is Morita equivalent
to the block of $u(\g_k)$ at $\mu_J$. The resulting map of centers identifies
weight $\nu$ on the geometric side with weight $p\nu$ for the ordinary
adjoint torus on the restricted enveloping algebra.
\end{prop}

\begin{proof}
We first localize with generalized central characters. Pullback to the
full flag variety then identifies the two hearts, in which we impose
the exact Frobenius character. Finally we compare the actions on centers.

\smallskip\noindent\textbf{Step 1. Supported localization.}
The hypotheses of \cite[\S1.1.3]{BMR} hold for $\SL_m$ and $p>m$ by
simple connectedness and nondegeneracy of the trace pairing. Take
$\chi=0$ and $\xi=\operatorname{Lie}(\mu_J)$, the differential of
the character. Since $\mu_J+\rho=\sum_{i\notin J}\varpi_i$ has
highest-coroot pairing at most $m-1<p$, the dot stabilizers of
$\mu_J$ and $\xi$ are both $W_J$. Thus $\xi$ is $P$-regular and
$P$-unramified by \cite[Lemma~1.5.2(b,d)]{BMR}. Its Artin--Schreier
image is zero and $(\mu_J+\rho)/p$ belongs to $\mathfrak a_P$.

Write $\mathrm D_P=\db(\Coh_{\cB_{P,k}^{(1)}}(\gtilde_{P,k}^{(1)}))$ for the
category with set-theoretic support on the zero section. The annihilator
of the nilradical of $\fp_k$ is $\fp_k$ under the trace pairing, so
$\widetilde{\g}^{\,*}_{P,k}$ in \cite{BMR} identifies with $\gtilde_{P,k}$.
The first line of \cite[Thm.~1.5.1(c), (10)]{BMR} gives
\[
 \gamma_P:\mathrm D_P\xrightarrow{\sim}
       \db\bigl((\modf U_k)_{(\xi,0)}\bigr),
\]
where the subscript indicates generalized Harish--Chandra and
generalized Frobenius characters. Here and below we choose the
compatible splitting bundles of \cite[Rem.~1.3.5]{BMR}.
The functor is linear over $k[\g_k^{*(1)}]$ by
\cite[\S1.5.3(b,c)]{BMR}, since both global sections and tensoring
with the splitting bundle respect this central action.

\smallskip\noindent\textbf{Step 2. Detecting the heart.}
Denote by $\gamma_B$ the corresponding functor at the regular
parameter $0$. On $\mathcal D_B$, its inverse image of the standard
$t$-structure is the exotic one defined by $\cE_{B,k}^{(1)}$.
This is \cite[\S1.6.2, (6), and Thm.~1.6.3]{BM}, with $e=0$
and $\rho/p\in \mathfrak a_0$. The standard splitting there is obtained from the
same splitting at $-\rho$ as in \cite[Rem.~1.3.5]{BMR}.
By \cite[Lemma~2.2.5]{BMR}, applied to $B\subset P$ and
$0,\mu_J$, we have
\[
 \gamma_B\,\mathrm L(\pi_{P,k}^{(1)})^*
       \ \cong\ T^0_{\mu_J}\,\gamma_P .
\]
Translation out of the facet is exact, being tensor product with a
finite dimensional module followed by block projection. Thus pullback
is $t$-exact for the structures transported by $\gamma_P,\gamma_B$.

For the tilting structures, exactness of the same pullback follows from
\cite[Thm.~3.0.2(a)]{BM}. More explicitly, writing $\pi_P$ for the
twisted map, adjunction gives
\[
 \RHom(\cE_{P,k}^{(1)},F)
       \cong \RHom(\cE_{B,k}^{(1)},\mathrm L\pi_P^*F),
\]
since $\pi_P^!\cong\mathrm L\pi_P^*$ by the canonical bundle calculation
in Lemma~\ref{lem:flat} applied to both flags. These structures
restrict to the supported categories. Indeed the base-linear tilting
equivalence and its inverse commute with localization away from the
origin. On the module side support is equivalent to every cohomology
module being killed by a power of $\fgm$, a condition preserved by
truncation. Now \eqref{eq:levifree} makes pullback conservative.
The two structures on $\mathcal D_B$ agree by the regular case.
Lemma~\ref{lem:hearts} therefore identifies the two structures on
$\mathrm D_P$.

\smallskip\noindent\textbf{Step 3. The exact Frobenius character.}
We have obtained an equivalence of abelian categories linear over the
Frobenius center. In each heart take the full subcategory on which
$\fgm$ acts by zero. On the tilting side this gives finite modules
over $C_{P,k}^{(1)}/\fgm C_{P,k}^{(1)}=B_{P,k}^{(1)}$. On the
enveloping side this imposes the relations $x^p-x^{[p]}=0$ while
retaining the generalized Harish--Chandra character. This gives the
claimed Morita equivalence under the split identification.

\smallskip\noindent\textbf{Step 4. Equivariance on centers.}
For $t\in T_0(k)$, conjugation by $t$ on the algebra of crystalline
differential operators covers the action of $\operatorname{Fr}(t)$
on the twisted geometry. The maps of centers and derived global
sections are natural for these actions. To check the splitting choice,
let $\mathfrak n_0\subset \zl(U_k)$ denote the maximal ideal of the pair
$(\operatorname{Lie}(-\rho),0)$. Here the hat denotes
$\mathfrak n_0$-adic completion. Put
\[
 R_0=\widehat{\zl(U_k)_{\mathfrak n_0}} .
\]
By \cite[Prop.~1.2.3(d) and Rem.~1.3.5]{BMR} the splitting at $-\rho$
is pulled back from a splitting module $M_0$ for
$U_k\otimes_{\zl(U_k)}R_0$. The point is fixed by $t$. After identifying
the translated Azumaya algebra by conjugation, the module of
intertwiners between $M_0$ and its translate is invertible over $R_0$
by Morita theory. Since $R_0$ is local, every rank-one projective is
free. Thus the two splitting modules are isomorphic. The remaining
twist by the line of the $P$-character $\mu_J+\rho$ is homogeneous
and therefore linearized.

It follows that for each $t$ the two composites of localization and
translation by the torus element are naturally isomorphic. The tilting
functor uses a linearized bundle. Naturally isomorphic equivalences
induce identical maps on endomorphisms of the identity in the exact
character subcategories, so no coherent choice of the intertwiners is
needed on centers. Equality on $T_0(k)$ determines the rational torus
action over the algebraically closed field $k$. Pullback by Frobenius
now gives the factor $p$.
\end{proof}

\subsection{Returning to characteristic zero}\label{sec:return}
We give the descent argument to specify exactly what is transported.

\begin{lem}\label{lem:spread}
Let $\Lambda_1,\Lambda_2$ be finite free algebras over $\Z[1/N_{\rm loc}]$. Suppose that over $\overline{\mathbb F}_p$ for
infinitely many $p$ they are Morita equivalent. Then they are Morita
equivalent over $\C$. If the centers have gradings by a fixed lattice
and the given Morita equivalences preserve these gradings on centers,
the characteristic-zero equivalence can be chosen to do so as well,
provided the gradings are defined over the base and specialize to the
ones in question.
\end{lem}

\begin{proof}
Localize further so the centers are free and commute with base change.
This is possible since the center is the kernel of the matrix of
commutators with a basis. For $r=\operatorname{rank}\Lambda_2$, a Morita
equivalence over an algebraically closed field is represented by a full
idempotent $e\in M_r(\Lambda_1)$ and an isomorphism
$\Lambda_2\xrightarrow{\cong} eM_r(\Lambda_1)e$. To see the uniform bound, write the corresponding
left projective generator as $\bigoplus P_i^{a_i}$ with the $P_i$
pairwise nonisomorphic and indecomposable. Its endomorphism algebra
modulo radical has dimension $\sum_i a_i^2$, so $\sum_i a_i\le\sum_i a_i^2\le r$. Each
$P_i$ occurs in the regular module. Our generator is therefore a
summand of $\Lambda_1^r$. Taking opposite endomorphisms gives the indicated
corner.

We realize the data by a finite union of locally closed schemes
of finite type over $\Z[1/N_{\rm loc}]$. Require
$e^2=e$, require the span of the $aeb$ for matrix basis elements $a,b$
to contain $1$, and impose the multiplication and unit equations for a
map into the corner. Injectivity and equality of its rank with the rank
of $x\mapsto exe$ give the isomorphism condition. On centers the corner
map is $z\mapsto (zI_r)e$. Matching the two homogeneous subspaces for
each of the finitely many weights is again a rank condition. By
Chevalley's theorem the image in $\Spec\Z[1/N_{\rm loc}]$ is constructible.
A constructible subset missing the generic point contains only
finitely many closed points. Our hypothesis thus gives a nonempty
generic fiber, which has a point over $\overline{\mathbb Q}$ and hence
over $\C$.
\end{proof}

\begin{proof}[Proof of Theorem~\ref{thm:loc} and Proposition~\ref{prop:bounded}]
The $G$-linearized bundle $E=\mathrm Li^*\cE_P$ has the required
properties by Lemmas~\ref{lem:flat} and \ref{lem:tilting}.
Apply Lemma~\ref{lem:spread} to $D_J$ and $B_P^{\rm int}$, which become free
after enlarging $N_{\rm loc}$. Propositions~\ref{prop:ajs} and \ref{prop:mod}
give the required equivalences at large $p$. The root-lattice degree
$\nu$ on $D_J$ and the geometric torus weight $\nu$ on $B_P^{\rm int}$ both give
weight $p\nu$ on the restricted center. We index both gradings by $\X$,
extending the $\Y$-grading by zero outside $\Y$. This proves the
graded condition on centers. Over $\C$ we now compose the resulting
Morita equivalence with Proposition~\ref{prop:ajs} and
Lemma~\ref{lem:tilting}.

For clarity we verify the weight normalization on the quantum side.
A homogeneous central element of root degree $\beta$ commutes with
every $K_i$, so $\langle\beta,\alpha_i^\vee\rangle\in\ell\Z$ for all $i$.
Thus $\beta\in\ell\X\cap\Y=\ell\Y$ since $[\X:\Y]=m$ is coprime
to $\ell$ by \eqref{eq:assumption-on-ell}. Write $\beta=\ell\nu$
with $\nu\in\Y$. The adjoint
toral divided binomial $\left[\begin{smallmatrix}K_i;0\\ \ell\end{smallmatrix}\right]$
acts on a homogeneous element by the specialization of
$\left[\begin{smallmatrix}\langle\beta,\alpha_i^\vee\rangle\\\ell
\end{smallmatrix}\right]_v$. This follows from the toral weight formula
before specialization, on homogeneous products of root generators.
For $a=\langle\nu,\alpha_i^\vee\rangle$ the value is
\[
 \left.\left(\frac{[\ell a]_v}{[\ell]_v}
     \prod_{j=1}^{\ell-1}\frac{[\ell a-j]_v}{[\ell-j]_v}\right)
       \right|_{v=q}=a .
\]
The first quotient is evaluated by cancellation. This divided binomial
maps to the simple coroot under quantum Frobenius \cite{Lus}.
Consequently the quantum Frobenius weight is precisely $\nu$.

The ordinary Morita bimodules act by derived tensor product.
The tilting equivalence of Lemma~\ref{lem:tilting} is realized by
derived Hom from $E$ and its inverse by derived tensor product with
$E$. These functors on the standard dg enhancements give the asserted
dg Morita equivalence. The bounded assertion follows from the second
part of Lemma~\ref{lem:tilting}.

Finally $\HH^0(\Perf(B_{P,\C}))\cong \zl(B_{P,\C})$ by ordinary Morita
invariance of Hochschild cohomology, and the linearization of $E$ gives
the geometric action under Lemma~\ref{lem:tilting}. The weight
calculation above therefore identifies the induced map on centers
as a $T_0$-equivariant algebra isomorphism.
\end{proof}

\section{Computer-assisted verification for \texorpdfstring{$m=6,7,8$}{m = 6, 7, 8}}\label{sec:certificates}
The calculations in \cite{Atlas} concern the principal block in sizes
$m=6,7,8$. Corollary~\ref{cor:mono} then applies to every block.
Write $\cB_n$ for the full flag variety of $\C^n$. With $\mathscr C^{r,s}$
as in Section~\ref{sec:products}, write $\mathsf M$ for the groups
denoted by $E$ in \cite{Atlas} and put
\[
 \mathsf M_n^k(r,s)=\mH^{r+s-k}(\cB_n,\mathscr C^{r,s}),\qquad
 \mathsf M_n^k=\bigoplus_{r,s\geq 0}\mathsf M_n^k(r,s).
\]
The induction in \cite{Atlas} uses the filtration for projection to
the first line, the duality taking a flag to its flag of annihilators,
and the comparison with Hochschild homology. For the latter, the
loop description in Proposition~\ref{prop:trace} and the grading in
Section~\ref{sec:products} give
\[
  \mathsf M_n^k\cong\HH_k(\Perf(L\cB_n)).
\]
Indeed $\mathscr C^{r,s}$ occurs in cohomological degree $-r-s$,
and Hochschild homology in degree $k$ uses cohomological degree $-k$.
The right side vanishes for $k<0$ by Theorem~\ref{thm:loc} and
Morita invariance, since the tilting algebra is concentrated in degree
zero. For $k=0$ it is dual to the principal block center by
Proposition~\ref{prop:trace}. At each smaller size $n\ge2$ one may choose
$q_n$ of order $\ell_n$ satisfying \eqref{eq:assumption-on-ell}
with $m$ replaced by $n$, since the bundles are independent of this choice.
For example, one can take $\ell_n=2n+1$.

The programs assume these geometric facts and the description of
homogeneous bundle cohomology by Bernstein--Gelfand--Gelfand (BGG)
multiplicity complexes. Using the Pieri rule and Borel--Weil--Bott,
the induction lists the possible highest weights. To exclude every
nontrivial highest weight in $\mathsf M_m^0$, it suffices in these sizes to verify a
finite list of vanishings of highest weight multiplicities in $\mathsf M_n^2(r,s)$
for smaller $n$. For $m=6$ there are two cases on $\cB_4$, and for $m=7$
eleven more on $\cB_5$. For $m=8$ the complete calculation in \cite{Atlas}
verifies $68$ additional cases on $\cB_6$, counted up to interchange
of $r,s$. A case specifies a bidegree and a highest weight label
$\nu$, denoting the constituent $L_\nu^*$, where $L_\nu$ is the irreducible module of
highest weight $\nu$ in the Atlas convention.
In decreasing sum-zero coordinates the labels and their bidegree counts are
\[
\begin{array}{c|c|c|c}
 \nu &(2,0,0,0,0,-2)&(2,1,0,0,-1,-2)&(2,1,1,-1,-1,-2)\\ \hline
 \#\{(r,s):r\le s\}&34&20&14
\end{array}.
\]
All $68$ cases therefore have $\nu_1=2$.

In a complex $U\xrightarrow{d_-}V\xrightarrow{d_+}W'$ a certificate
for exactness at $V$ consists of lower bounds for the two ranks
whose sum is $\dim V$. A minor nonzero modulo a prime gives such
a lower bound over $\mathbb Q$. In $33$ of the $68$ cases the
calculation uses minors of both maps. In the other $35$ it uses a
minor of $d_-$ and computes $\operatorname{rank}d_+$ from the
dimensions and the separately proved exactness in higher degrees.

For clarity, the latter calculation uses only earlier stages of the
induction \cite[\S2 of the size-eight report]{Atlas}. Put $d=r+s-2$
and let $C^\bullet$ be the multiplicity complex on $\cB_6$.
For $j>d$ the Hochschild index $r+s-j$ is at most one. In degree
one the size-six bound gives $\nu_1\le1$, excluding all three labels.
Degree zero is excluded by size-six triviality and negative indices
vanish as above. Thus the complex is exact in degrees $j>d$, giving
\[
 \operatorname{rank}_{\mathbb Q}d_+
    =\sum_{j=d+1}^{15}(-1)^{j-d-1}\dim C^j .
\]
This calculation uses no degree-two vanishing for the three labels.

The short verification for $m=8$ checks the saved case list, rank
sums, file hashes and the resulting set of possible weights. It does
not recompute determinants. The complete verifier
\texttt{verify\_sl8\_complete\_v10.py} recomputes the minor checks
using the five matrix archives. The revision, source, archives and
checksums are linked in \cite{Atlas}.

\bibliographystyle{amsalpha}
\begingroup
\footnotesize
\let\originalbibliography\thebibliography
\renewcommand{\thebibliography}[1]{%
  \originalbibliography{#1}%
  \phantomsection\addcontentsline{toc}{section}{\refname}%
  \setlength{\itemsep}{2pt plus .5pt minus .5pt}%
  \setlength{\parsep}{0pt}}
\bibliography{singular_block_centers}

@book{AJS,
  author  = {Andersen, H. H. and Jantzen, J. C. and Soergel, W.},
  title   = {Representations of quantum groups at a {$p$}-th root of unity and
             of semisimple groups in characteristic {$p$}: independence of {$p$}},
  series  = {Ast{\'e}risque},
  publisher = {Soci{\'e}t{\'e} Math{\'e}matique de France},
  volume  = {220},
  year    = {1994},
  url     = {https://smf.emath.fr/system/files/filepdf/AST_1994__220__1_0.pdf},
  note    = {\href{https://smf.emath.fr/system/files/filepdf/AST_1994__220__1_0.pdf}{SMF}}
}

@article{BFN,
  author        = {Ben-Zvi, D. and Francis, J. and Nadler, D.},
  title         = {Integral transforms and {Drinfeld} centers in derived algebraic geometry},
  journal       = {J. Amer. Math. Soc.},
  volume        = {23},
  year          = {2010},
  pages         = {909--966},
  doi           = {10.1090/S0894-0347-10-00669-7},
  archivePrefix = {arXiv},
  eprint        = {0805.0157},
  note          = {\href{https://arxiv.org/abs/0805.0157}{arXiv:0805.0157}}
}

@article{BN,
  author        = {Ben-Zvi, D. and Nadler, D.},
  title         = {Loop spaces and connections},
  journal       = {J. Topol.},
  volume        = {5},
  year          = {2012},
  pages         = {377--430},
  doi           = {10.1112/jtopol/jts007},
  archivePrefix = {arXiv},
  eprint        = {1002.3636},
  note          = {\href{https://arxiv.org/abs/1002.3636v2}{arXiv:1002.3636v2}}
}

@article{BBASV,
  author        = {Bezrukavnikov, R. and Boixeda Alvarez, P. and Shan, P. and Vasserot, E.},
  title         = {A geometric realization of the centre of the small quantum group},
  journal       = {J. Inst. Math. Jussieu},
  volume        = {26},
  number        = {1},
  year          = {2027},
  pages         = {71--136},
  doi           = {10.1017/S1474748026102011},
  archivePrefix = {arXiv},
  eprint        = {2205.05951},
  note          = {\href{https://doi.org/10.1017/S1474748026102011}{published online 27 October 2026}, \href{https://arxiv.org/abs/2205.05951v2}{arXiv:2205.05951v2}}
}

@incollection{BL,
  author        = {Bezrukavnikov, R. and Lachowska, A.},
  title         = {The small quantum group and the {Springer} resolution},
  booktitle     = {Quantum groups},
  series        = {Contemp. Math.},
  volume        = {433},
  publisher     = {Amer. Math. Soc., Providence, RI},
  year          = {2007},
  pages         = {89--101},
  doi           = {10.1090/conm/433/08322},
  archivePrefix = {arXiv},
  eprint        = {math/0609819},
  note          = {\href{https://arxiv.org/abs/math/0609819v2}{arXiv:math/0609819v2}}
}

@article{BM,
  author        = {Bezrukavnikov, R. and Mirkovi{\'c}, I.},
  title         = {Representations of semisimple {Lie} algebras in prime characteristic
                   and the noncommutative {Springer} resolution},
  journal       = {Ann. of Math. (2)},
  volume        = {178},
  year          = {2013},
  pages         = {835--919},
  doi           = {10.4007/annals.2013.178.3.2},
  archivePrefix = {arXiv},
  eprint        = {1001.2562},
  note          = {with an appendix by E.~Sommers, \href{https://arxiv.org/abs/1001.2562v7}{arXiv:1001.2562v7}}
}

@article{BMR,
  author        = {Bezrukavnikov, R. and Mirkovi{\'c}, I. and Rumynin, D.},
  title         = {Singular localization and intertwining functors for reductive {Lie}
                   algebras in prime characteristic},
  journal       = {Nagoya Math. J.},
  volume        = {184},
  year          = {2006},
  pages         = {1--55},
  doi           = {10.1017/S0027763000009302},
  archivePrefix = {arXiv},
  eprint        = {math/0602075},
  note          = {\href{https://arxiv.org/abs/math/0602075v2}{arXiv:math/0602075v2}}
}

@article{Bott,
  author  = {Bott, R.},
  title   = {Homogeneous vector bundles},
  journal = {Ann. of Math. (2)},
  volume  = {66},
  year    = {1957},
  pages   = {203--248}
}

@article{CVdB,
  author  = {Calaque, D. and Van den Bergh, M.},
  title   = {Hochschild cohomology and {Atiyah} classes},
  journal = {Adv. Math.},
  volume  = {224},
  year    = {2010},
  pages   = {1839--1889},
  doi     = {10.1016/j.aim.2010.01.012},
  note    = {\href{https://arxiv.org/abs/0708.2725v4}{arXiv:0708.2725v4}}
}

@article{Gin,
  author        = {Ginzburg, V.},
  title         = {Isospectral commuting variety, the {Harish-Chandra} {$D$}-module,
                   and principal nilpotent pairs},
  journal       = {Duke Math. J.},
  volume        = {161},
  year          = {2012},
  pages         = {2023--2111},
  doi           = {10.1215/00127094-1699392},
  archivePrefix = {arXiv},
  eprint        = {1108.5367},
  note          = {\href{https://arxiv.org/abs/1108.5367v2}{arXiv:1108.5367v2}}
}

@article{Hai,
  author        = {Haiman, M.},
  title         = {Vanishing theorems and character formulas for the {Hilbert}
                   scheme of points in the plane},
  journal       = {Invent. Math.},
  volume        = {149},
  year          = {2002},
  pages         = {371--407},
  doi           = {10.1007/s002220200219},
  archivePrefix = {arXiv},
  eprint        = {math/0201148},
  note          = {\href{https://arxiv.org/abs/math/0201148v1}{arXiv:math/0201148v1}}
}

@misc{Hem,
  author        = {Hemelsoet, N.},
  title         = {Twisted equivariant {HKR} theorem for torus action
                   and the small quantum group},
  year          = {2022},
  archivePrefix = {arXiv},
  eprint        = {2210.02111v1},
  note          = {\href{https://arxiv.org/abs/2210.02111v1}{arXiv:2210.02111v1}}
}

@misc{HKL,
  author        = {Hemelsoet, N. and Kivinen, O. and Lachowska, A.},
  title         = {On the affine {Springer} fibers inside the invariant center
                   of the small quantum group},
  year          = {2022},
  archivePrefix = {arXiv},
  eprint        = {2205.09700},
  note          = {To appear in \emph{Representation Theory}, \href{https://arxiv.org/abs/2205.09700v3}{arXiv:2205.09700v3}}
}

@misc{Atlas,
  author = {Hemelsoet, N. and Lachowska, A. and Qi, Y.},
  title  = {Small {Quantum Group Center Atlas}},
  year   = {2026},
  url    = {https://github.com/you-qi2121/small-quantum-group-center/tree/98d57d858357f337fd6203cf0fed5b64bf74141f},
  note   = {\href{https://github.com/you-qi2121/small-quantum-group-center/tree/98d57d858357f337fd6203cf0fed5b64bf74141f}{Revision \texttt{98d57d8}}.
            \href{https://github.com/you-qi2121/small-quantum-group-center/blob/98d57d858357f337fd6203cf0fed5b64bf74141f/packages/flag_induction/FLAG_INDUCTION_THEORY_AUDIT.md}{Flag induction},
            verification for
            \href{https://github.com/you-qi2121/small-quantum-group-center/blob/98d57d858357f337fd6203cf0fed5b64bf74141f/packages/sl6/README.md}{$m=6$},
            \href{https://github.com/you-qi2121/small-quantum-group-center/blob/98d57d858357f337fd6203cf0fed5b64bf74141f/packages/sl7/README.md}{$m=7$} and
            \href{https://github.com/you-qi2121/small-quantum-group-center/blob/98d57d858357f337fd6203cf0fed5b64bf74141f/packages/sl8/README.md}{$m=8$}.
            For $m=8$, see the
            \href{https://github.com/you-qi2121/small-quantum-group-center/blob/98d57d858357f337fd6203cf0fed5b64bf74141f/data/verification/sl8/SL8_FINAL_REPORT.md}{rank calculations},
            \href{https://github.com/you-qi2121/small-quantum-group-center/blob/98d57d858357f337fd6203cf0fed5b64bf74141f/downloads/sl8-proof-source.zip}{source and minor witnesses},
            \href{https://github.com/you-qi2121/small-quantum-group-center/releases/tag/sl8-complete-2026-12-13}{matrix archives} and
            \href{https://github.com/you-qi2121/small-quantum-group-center/blob/98d57d858357f337fd6203cf0fed5b64bf74141f/data/verification/sl8/MATRIX_ARCHIVES.json}{checksums}}
}

@article{HV,
  author  = {Hemelsoet, N. and Voorhaar, R.},
  title   = {On certain {Hochschild} cohomology groups for the small quantum group},
  journal = {J. Algebra},
  volume  = {608},
  year    = {2022},
  pages   = {77--105},
  doi     = {10.1016/j.jalgebra.2022.04.034},
  archivePrefix = {arXiv},
  eprint  = {2104.05113},
  note    = {\href{https://arxiv.org/abs/2104.05113v1}{arXiv:2104.05113v1}}
}

@misc{HLQ,
  author        = {Hemelsoet, N. and Lachowska, A. and Qi, Y.},
  title         = {On the principal block center of {$\mathsf{u}_q(\mathfrak{sl}_m)$}
                   and diagonal coinvariants},
  year          = {2026},
  archivePrefix = {arXiv},
  eprint        = {2612.22500},
  primaryClass  = {math.QA},
  doi           = {10.48550/arXiv.2612.22500},
  url           = {https://arxiv.org/abs/2612.22500},
  note          = {\href{https://arxiv.org/abs/2612.22500}{arXiv:2612.22500}}
}

@article{LQone,
  author  = {Lachowska, A. and Qi, Y.},
  title   = {The center of small quantum groups {I}: the principal block in type {A}},
  journal = {Int. Math. Res. Not. IMRN},
  number  = {20},
  year    = {2018},
  pages   = {6349--6405},
  doi     = {10.1093/imrn/rnx062},
  archivePrefix = {arXiv},
  eprint  = {1604.07380},
  note    = {\href{https://arxiv.org/abs/1604.07380}{arXiv:1604.07380}}
}

@article{LQderived,
  author  = {Lachowska, A. and Qi, Y.},
  title   = {Remarks on the derived center of small quantum groups},
  journal = {Selecta Math. (N.S.)},
  volume  = {27},
  year    = {2021},
  pages   = {Paper No.~68},
  doi     = {10.1007/s00029-021-00686-7},
  archivePrefix = {arXiv},
  eprint  = {1912.08783},
  note    = {\href{https://arxiv.org/abs/1912.08783}{arXiv:1912.08783}}
}

@article{LQ,
  author        = {Lachowska, A. and Qi, Y.},
  title         = {The center of small quantum groups {II}: singular blocks},
  doi           = {10.1112/plms.12193},
  journal       = {Proc. Lond. Math. Soc. (3)},
  volume        = {118},
  year          = {2019},
  pages         = {513--544},
  number        = {3},
  archivePrefix = {arXiv},
  eprint        = {1703.02457},
  note          = {\href{https://arxiv.org/abs/1703.02457v3}{arXiv:1703.02457v3}}
}

@book{Lus,
  author    = {Lusztig, G.},
  title     = {Introduction to quantum groups},
  series    = {Progress in Mathematics},
  volume    = {110},
  publisher = {Birkh{\"a}user},
  year      = {1993}
}

@misc{SY,
  author        = {Sempliner, J. and Yang, X.},
  title         = {On the normality of the commuting scheme},
  year          = {2026},
  archivePrefix = {arXiv},
  eprint        = {2609.27360},
  note          = {\href{https://arxiv.org/abs/2609.27360v1}{arXiv:2609.27360v1}}
}

@misc{Stacks,
  author = {{Stacks Project Authors}},
  title  = {The {Stacks Project}},
  url           = {https://stacks.math.columbia.edu/},
  note          = {\href{https://stacks.math.columbia.edu/tag/0AU3}{Tag~0AU3} (A duality theory),
                   \href{https://stacks.math.columbia.edu/tag/033G}{Tag~033G} (faithfully flat descent of normality)}
}

@article{Ric,
  author = {Richardson, R. W.},
  title = {Commuting varieties of semisimple {Lie} algebras and algebraic groups},
  journal = {Compositio Math.},
  volume = {38},
  number = {3},
  year = {1979},
  pages = {311--327},
  note = {\href{https://numdam.org/item/CM_1979__38_3_311_0/}{NUMDAM}}
}

@misc{Cha,
  author = {Charbonnel, J.-Y.},
  title = {Projective dimension and commuting variety of a reductive {Lie} algebra},
  year = {2020},
  archivePrefix = {arXiv},
  eprint = {2006.12942v2},
  note = {Revised April 2025, \href{https://arxiv.org/abs/2006.12942v2}{arXiv:2006.12942v2}}
}

@misc{SXY,
  author = {Sheshmani, A. and Xia, X. and Yuan, B.},
  title = {On the normality of commuting scheme for general linear {Lie} algebra},
  year = {2025},
  archivePrefix = {arXiv},
  eprint = {2505.13013v1},
  note = {\href{https://arxiv.org/abs/2505.13013v1}{arXiv:2505.13013v1}}
}

@article{HaiPF,
  author = {Haiman, M. D.},
  title = {Conjectures on the quotient ring by diagonal invariants},
  journal = {J. Algebraic Combin.},
  volume = {3},
  year = {1994},
  pages = {17--76},
  doi = {10.1023/A:1022450120589},
  note = {\href{https://doi.org/10.1023/A:1022450120589}{doi:10.1023/A:1022450120589}}
}

@misc{LQerr,
 author = {Lachowska, A. and Qi, Y.},
 title = {Erratum to \textquotedblleft{The} center of small quantum groups {II}: singular blocks\textquotedblright},
 year = {2026}, note = {Companion manuscript}
}
\endgroup

\vspace{0.25in}

\noindent N.~H.: { \sl \small Department of Mathematics, \'{E}cole Polytechnique F\'{e}d\'{e}rale de Lausanne,  SB MATH TAN, MA C3 535 (B\^atiment MA), Station 8, CH-1015 Lausanne, Switzerland} \newline \noindent {\tt \small email: \href{mailto:nicolas.hemelsoet@gmail.com}{nicolas.hemelsoet@gmail.com}}

\vspace{0.1in}

\noindent A.~L.: { \sl \small Department of Mathematics, \'{E}cole Polytechnique F\'{e}d\'{e}rale de Lausanne,  SB MATH TAN, MA B3 445 (B\^atiment MA), Station 8, CH-1015 Lausanne, Switzerland} \newline \noindent {\tt \small email: \href{mailto:anna.lachowska@epfl.ch}{anna.lachowska@epfl.ch}}

\vspace{0.1in}

\noindent Y.~Q.: { \sl \small Department of Mathematics, University of Virginia, Charlottesville, VA 22904, USA} \newline \noindent {\tt \small email: \href{mailto:you.qi@virginia.edu}{you.qi@virginia.edu}}
\end{document}